\documentclass[11pt]{article}
\usepackage[T1]{fontenc} %
\usepackage[utf8]{inputenc}

\usepackage[margin=1in]{geometry}
\usepackage{tgpagella}
\usepackage{mathpazo}
\let\palatinosum\sum %

\usepackage{setspace}
\makeatletter
\DeclareOldFontCommand{\rm}{\normalfont\rmfamily}{\mathrm}
\makeatother

\usepackage{microtype} %
\usepackage{xcolor}
\usepackage{color}
\definecolor{niceRed}{RGB}{190,38,38}
\definecolor{niceYellow}{HTML}{f5b400}
\definecolor{blueGrotto}{HTML}{059DC0}
\definecolor{royalBlue}{HTML}{057DCD}
\definecolor{navyBlue}{HTML}{0B579C}
\definecolor{limeGreen}{HTML}{81B622}
\definecolor{nicePurple}{HTML}{9c27b0}
\definecolor{lightRoyalBlue}{HTML}{def2ff}  
\definecolor{gold}{HTML}{ffa300}
\definecolor{orange}{HTML}{db880b}

\newcommand{\white}[1]{\textcolor{white}{#1}}

\usepackage{color-edits} 
\addauthor[Constantine]{cc}{teal}
\addauthor[Alkis]{ak}{blue}
\addauthor[Alex]{ako}{orange}
\usepackage{hyperref}
\hypersetup{
  colorlinks = true, 
  urlcolor = {blueGrotto},
  linkcolor = {royalBlue},
  citecolor = {navyBlue}
}
\usepackage[
  backref=true,
  backend=biber,
  natbib=true,
  style=alphabetic,
  sorting=alphabeticlabel,
  sortcites=true,
  minbibnames=3,
  maxbibnames=999,
  mincitenames=4,
  maxcitenames=4,
  minalphanames=4,
  maxalphanames=4
]{biblatex}

\DeclareSortingTemplate{alphabeticlabel}{
  \sort[final]{%
    \field{labelalpha} %
  }
  \sort{%
    \field{year}   %
  }
  \sort{%
    \field{title}  %
  }
}

\AtBeginRefsection{\GenRefcontextData{sorting=ynt}}
\AtEveryCite{\localrefcontext[sorting=ynt]}
\usepackage{booktabs} 
\usepackage{multicol} 
\usepackage{multirow} 
\usepackage{longtable}

\usepackage{subfigure}
\usepackage{graphicx}
\usepackage{float} 
\usepackage{tikz}
\usepackage{pgfplots}
\pgfplotsset{compat=1.17}
\usepgfplotslibrary{fillbetween}

\usepackage{physics} %
\usepackage{amsmath}
\usepackage{amsthm}
\usepackage{bbm}
\usepackage{blkarray}
\usepackage{mathtools}
\usepackage{nicefrac}
\usepackage{dsfont}
\usepackage{pifont} %
\usepackage[linesnumbered,noend,ruled]{algorithm2e}
\SetArgSty{textnormal}
\usepackage[capitalise,noabbrev,nameinlink,sort]{cleveref} %
\usepackage{derivative}

\usepackage{typed-checklist}
\usepackage{enumerate} 
\usepackage[inline]{enumitem} 
\usepackage{tcolorbox}
\usepackage[framemethod=TikZ]{mdframed}
\mdfsetup{%
backgroundcolor=yellow!00, , %
roundcorner=4pt,
skipabove=15pt,
skipbelow=5pt,
linewidth=1pt}
\usepackage{changepage} %

\usepackage{mathrsfs} %
\usepackage{soul} %

\theoremstyle{plain} 
\newtheorem{theorem}{Theorem}[section]
\newtheorem{corollary}[theorem]{Corollary}

\newtheorem{lemma}[theorem]{Lemma}
\newtheorem{fact}[theorem]{Fact}

\newtheorem{inftheorem}[theorem]{Informal Theorem}

\newtheorem{definition}{Definition}

\newtheorem*{definition*}{Definition}

\theoremstyle{definition} 

\newtheorem{remark}[theorem]{Remark}

\theoremstyle{remark}

\AfterEndEnvironment{definition}{\noindent\ignorespaces}
\AfterEndEnvironment{infdefinition}{\noindent\ignorespaces}
\AfterEndEnvironment{assumption}{\noindent\ignorespaces}
\AfterEndEnvironment{assumptionMain}{\noindent\ignorespaces}
\AfterEndEnvironment{problem}{\noindent\ignorespaces}
\AfterEndEnvironment{lemma}{\noindent\ignorespaces}
\AfterEndEnvironment{theorem}{\noindent\ignorespaces}
\AfterEndEnvironment{proposition}{\noindent\ignorespaces}
\AfterEndEnvironment{fact}{\noindent\ignorespaces}
\AfterEndEnvironment{question}{\noindent\ignorespaces}
\AfterEndEnvironment{corollary}{\noindent\ignorespaces}
\AfterEndEnvironment{model}{\noindent\ignorespaces}
\AfterEndEnvironment{remark}{\noindent\ignorespaces}
\AfterEndEnvironment{proof}{\noindent\ignorespaces}
\AfterEndEnvironment{fact}{\noindent\ignorespaces}
\AfterEndEnvironment{minftheorem}{\noindent\ignorespaces}
\AfterEndEnvironment{inftheorem}{\noindent\ignorespaces}
\AfterEndEnvironment{maintheorem}{\noindent\ignorespaces}
\AfterEndEnvironment{restatable}{\noindent\ignorespaces}
\AfterEndEnvironment{infassumption}
{\noindent\ignorespaces}
\AfterEndEnvironment{infcorollary}{\noindent\ignorespaces}

\crefname{section}{Section}{Sections}
\crefname{theorem}{Theorem}{Theorems}
\crefname{lemma}{Lemma}{Lemmas}
\crefname{problem}{Problem}{Problems}
\crefname{program}{Program}{Programs}
\crefname{definition}{Definition}{Definitions}
\crefname{conjecture}{Conjecture}{Conjectures}
\crefname{corollary}{Corollary}{Corollaries}
\crefname{construction}{Construction}{Constructions}
\crefname{conjecture}{Conjecture}{Conjectures}
\crefname{claim}{Claim}{Claims}
\crefname{observation}{Observation}{Observations}
\crefname{proposition}{Proposition}{Propositions}
\crefname{fact}{Fact}{Facts}
\crefname{question}{Question}{Questions}
\crefname{problem}{Problem}{Problems}
\crefname{remark}{Remark}{Remarks}
\crefname{example}{Example}{Examples}
\crefname{equation}{Equation}{Equations}
\crefname{appendix}{Appendix}{Appendices}
\crefname{algorithm}{Algorithm}{Algorithms}
\crefname{model}{Model}{Models}
\crefname{figure}{Figure}{Figures}
\crefname{infassumption}{Informal Assumption}{Informal Assumptions}
\crefname{inftheorem}{Informal Theorem}{Informal Theorems}
\crefname{infdefinition}{Informal Definition}{Informal Definitions}
\crefname{minftheorem}{Main Informal Theorem}{Main Informal Theorems}
\crefname{maintheorem}{Main Theorem}{Main Theorems}
\crefname{assumption}{Assumption}{Assumptions}
\crefname{assumptionMain}{Assumption}{Assumptions}
\crefname{step}{Step}{Steps}
\crefname{result}{Result}{Results}
\crefname{event}{Event}{Events}
\crefname{none}{}{}

\newlist{asmpenum}{enumerate}{1} %
\setlist[asmpenum]{label={\arabic*.},ref=\theassumption.{\arabic*}}
\crefname{asmpenumi}{Assumption}{Assumptions}

\newcounter{informalalgorithm}
\newcounter{savedalgocf}
\crefname{informalalgorithm}{Informal Algorithm}{Informal Algorithms}
\Crefname{informalalgorithm}{Informal Algorithm}{Informal Algorithms}
\makeatletter
\newenvironment{informalalgorithm}[1][h]{%
    \setcounter{savedalgocf}{\value{algocf}}%
    \setcounter{algocf}{\value{informalalgorithm}}%
    \crefalias{algocf}{informalalgorithm}%
    \SetAlgoRefName{informal.\arabic{algocf}}%
    \let\algocf@captionref\relax
    \begin{algorithm}[#1]%
}{%
    \end{algorithm}%
    \stepcounter{informalalgorithm}%
    \setcounter{algocf}{\value{savedalgocf}}%
}
\makeatother

\usepackage{etoolbox}

\BeforeBeginEnvironment{subenvironment}{\white{.}\\ \vspace{-10mm}}
\AfterEndEnvironment{subenvironment}{\vspace{4mm}}

\makeatletter
\newcommand{\tagnum}[2]{%
    \refstepcounter{equation}%
    \tag{#1) \ (\theequation}%
    \protected@write \@auxout {}{%
        \string \newlabel {#2}{{\theequation}{\thepage}{}{equation.\theequation}{}}%
    }%
}
\makeatother

\makeatletter
\renewcommand{\eqref}[1]{\textup{\eqrefform@{\ref{#1}}}}
\let\eqrefform@\tagform@

\newcommand{\changetag}[1]{%
  \renewcommand\tagform@[1]{\maketag@@@{(\ignorespaces#1\unskip\@@italiccorr)}}%
}
\makeatother

\newcommand{\quadtext}[1]{\quad\text{#1}\quad}
\newcommand{\qquadtext}[1]{\qquad\text{#1}\qquad}
 
\newcommand{\quadand}{\quadtext{and}}
\newcommand{\qquadand}{\qquadtext{and}}

\def\abs#1{\left| #1 \right|}

\newcommand{\given}{\;\middle|\;}

\newcommand{\inbrace}[1]{\left\{#1\right\}}

\newcommand{\inparen}[1]{\left(#1\right)}
\newcommand{\insquare}[1]{\left[#1\right]}
\newcommand{\inangle}[1]{\left\langle#1\right\rangle}

\newcommand{\ceil}[1]{\left\lceil#1\right\rceil}

\let\norm\relax
\newcommand{\norm}[1]{\ensuremath{\left\lVert #1 \right\rVert}}

\newcommand{\N}{\mathbb{N}}
\newcommand{\R}{\mathbb{R}}

\newcommand{\E}{\operatornamewithlimits{\mathbb{E}}} 
\newcommand{\Ex}{\E}
\newcommand{\Exp}{\Ex}
\newcommand{\cov}{\ensuremath{\operatornamewithlimits{\rm Cov}}}
\renewcommand{\var}{\ensuremath{\operatornamewithlimits{\rm Var}}}
\newcommand\ind{\mathds{1}}

\newcommand{\nfrac}[2]{\nicefrac{#1}{#2}}

\newcommand{\poly}{\mathrm{poly}}

\newcommand{\iid}{i.i.d.}
\newcommand{\unif}{{\rm Unif}}

\let\op\relax
\newcommand{\op}{\mathrm{op}}

\newcommand{\eps}{\varepsilon}
\renewcommand{\epsilon}{\varepsilon}
\makeatletter
\newcommand*{\tran}{{\mathpalette\@tran{}}}
\newcommand*{\@tran}[2]{\raisebox{\depth}{$\m@th#1\intercal$}}
\makeatother

\mathchardef\NABLA"272
\newcommand*{\Nabla}{\boldsymbol\NABLA}
\let\nabla\Nabla

\renewcommand{\hat}{\widehat}
\newcommand{\wh}[1]{\widehat{#1}}

\newcommand{\hb}{\wh{b}}

\newcommand{\hm}{\wh{m}}
\newcommand{\hq}{\wh{q}}

\newcommand{\hQ}{\wh{Q}}
\newcommand{\hmu}{\wh{\mu}}
\newcommand{\hnu}{\wh{\nu}}
\newcommand{\hbeta}{\wh{\beta}}

\newcommand{\hSigma}{\wh{\Sigma}}

\renewcommand{\bar}{\overline}

\newcommand{\wt}[1]{\widetilde{#1}}

\newcommand{\tK}{\wt{K}}
\newcommand{\tU}{\wt{U}}
\newcommand{\tW}{\wt{W}}
\newcommand{\tX}{\wt{X}}
\newcommand{\tY}{\wt{Y}}

\newcommand{\tmu}{\wt{\mu}}
\newcommand{\tnu}{\wt{\nu}}

\newcommand{\customcal}[1]{\euscr{#1}}
\newcommand{\cA}{\customcal{A}}

\newcommand{\cC}{\customcal{C}}
\newcommand{\cD}{\customcal{D}}

\newcommand{\cG}{\customcal{G}}

\newcommand{\cL}{\customcal{L}}

\newcommand{\cN}{\customcal{N}}

\newcommand{\cP}{\customcal{P}} 
\newcommand{\cQ}{\customcal{Q}} 
\newcommand{\cR}{\customcal{R}} 

\newcommand{\cT}{\customcal{T}} 
\newcommand{\cU}{\customcal{U}}

\DeclareMathAlphabet{\mathdutchcal}{U}{dutchcal}{m}{n}
\SetMathAlphabet{\mathdutchcal}{bold}{U}{dutchcal}{b}{n}
\DeclareMathAlphabet{\mathdutchbcal}{U}{dutchcal}{b}{n}

\DeclareMathAlphabet\urwscr{U}{urwchancal}{b}{n}%
\DeclareMathAlphabet\rsfscr{U}{rsfso}{m}{n}
\DeclareMathAlphabet\euscr{U}{eus}{m}{n}
\DeclareFontEncoding{LS2}{}{}
\DeclareFontSubstitution{LS2}{stix}{m}{n}
\DeclareMathAlphabet\stixcal{LS2}{stixcal}{m} {n}

\renewcommand{\paragraph}[1]{\medskip \noindent\textbf{#1}~}

\newcommand{\ie}{\textit{i.e.}}
\newcommand{\eg}{\textit{e.g.}}

\renewcommand{\hat}{\widehat}

\usepackage{array}
\newcolumntype{L}[1]{>{\raggedright\let\newline\\\arraybackslash\hspace{0pt}}m{#1}}
\newcolumntype{C}[1]{>{\centering\let\newline\\\arraybackslash\hspace{0pt}}m{#1}}
\newcolumntype{R}[1]{>{\raggedleft\let\newline\\\arraybackslash\hspace{0pt}}m{#1}}

\let\mathscr\relax %
\usepackage[XCharter,vvarbb]{newtx}
\let\sum\palatinosum

\newcommand{\indep}{\perp\!\!\!\!\!\!\perp}

\newcommand{\tv}{\mathrm{TV}}
\newcommand{\1}{\mathbf{1}}

\newcommand{\arctanh}{\operatorname{arctanh}}

\usepackage{standalone}

\newcommand{\diag}{\operatorname{diag}}

\title{Statistical Obstructions and Algorithms\\ in Learning with Partial Missingness}

\author{
Constantine Caramanis\\
UT Austin\\
\small \texttt{\textcolor{magenta}{constantine@utexas.edu}}
\and
Alkis Kalavasis\\
Harvard University\\
\small \texttt{\textcolor{magenta}{alvertos\_kalavasis@seas.harvard.edu}}
\and 
Alexandros Kouridakis\\
UT Austin\\
\small \texttt{\textcolor{magenta}{alexkouridakis@utexas.edu}}
}

\date{}

\begin{document}
\maketitle

\begin{abstract}
We consider parameter estimation tasks when high-dimensional observations have missing coordinates. 
We focus on the realizable contamination model, where an $\varepsilon$-fraction of the observations are subject to an arbitrary (and unknown) missing not at random mechanism, while the rest are missing completely at random. 
Prior work has focused on the important case where the missing patterns are \emph{all-or-nothing} (\ie, each datapoint is either entirely missing or completely observed), leaving partial missing patterns largely unexplored. We study learning under partial realizable contamination, where each coordinate of a sample may be missing individually, showing novel statistical and computational phenomena that stand in stark contrast to the all-or-nothing case. 

For Gaussian mean estimation in $L_2$ norm with accuracy $\alpha$, we identify an information-theoretic transition at $\alpha = \Theta(\varepsilon)$. When $\alpha < c \varepsilon$, any estimator requires $\exp(\Omega(d \varepsilon^2/\alpha^2))$ samples even for identity covariance. 
However, when $\varepsilon$ is smaller than an absolute constant and $\alpha > C \varepsilon$, there is a polynomial-time algorithm using $\widetilde{O}(d/\varepsilon^2)$ samples that achieves error $O(\varepsilon)$. 
We also show that when $\varepsilon \geq 1/6$, every fixed target accuracy requires exponentially many samples in $d$ in the worst case. 

For linear regression with partially masked sub-Gaussian covariates, we prove the same exponential sample lower bound when $\alpha < c \varepsilon$. 
However, at error $\alpha = \Theta(\sqrt{\varepsilon})$, we give a polynomial-time algorithm using $\widetilde{O}(d/\varepsilon)$ samples.
Finally, using $O(d/\varepsilon^2)$ samples, we provide an exponential-time estimator at accuracy $O(\varepsilon\log(1/\varepsilon))$.
\end{abstract}

\section{Introduction}
Inference from high-dimensional missing data is a fundamental practical problem in both machine learning and statistical analyses in scientific applications. Even the most benign models of missing data, namely the \emph{missing completely at random} (MCAR) model, have been extremely challenging for practitioners and have provided exciting theoretical results in high-dimensional statistics (see, \eg, \cite{loh2011high,lounici2014high,cai2016minimax,goel2019learning,wang2019rate,zhu2022high,tony2019high} for a small sample of this line of work). 

A central concern with the MCAR model is the assumption that the missingness mechanism is completely independent from the sample generating process. To this end, statisticians have 
proposed the \emph{missing not at random} (MNAR) model of missingness, where the masking can depend arbitrarily on the observed sample. Natural instantiations of this case are the areas of truncated/censored statistics \cite{Galton1897,PearsonLee1908,daskalakis2018efficient}.\footnote{In this setting, there is a truncation set $S$ and the sample $x$ is observed only if $x \in S$.} However, it quickly became evident that the MNAR model is extremely pessimistic leading to non-identifiability issues or very strong parametric assumptions for positive results. Hence, 
recent work in statistics, inspired by the fields of robust statistics and sensitivity analysis \cite{huber1992robust,diakonikolas2023algorithmic,robins2000sensitivity,rosenbaum1987sensitivity,tan2006distributional}, provides an interpolation between MCAR and MNAR, that aims at achieving a best-of-both worlds model. A recent framework in this direction is the \emph{realizable contamination} model of \citet*{ma2024estimation}.

This leads us to the topic of the current work, which is the problem of parameter estimation from high-dimensional data when individual coordinates of each sample might be missing according to the $\eps$-\emph{realizable contamination} model of \cite{ma2024estimation}. Under this model, we have sample access to some distribution $\cP$ supported on $\R^d$ but instead of observing clean samples $X \sim \cP$, only a subset of the coordinates of $X$ is revealed to us. The missingness mechanism satisfies the following Huber-style condition \cite{huber1992robust}: with probability $1 - \eps$, the subset of coordinates that are missing is \emph{independent} of the sample $X$, otherwise with probability $\eps$ it can depend \emph{arbitrarily} on the realization of $X$. In the language of missing data, this describes a mechanism where, with probability $1-\eps$, coordinates are \emph{missing completely at random} (MCAR), while with probability $\eps$ coordinates are \emph{missing not at random} (MNAR). The realizable contamination model thus provides a framework to interpolate between these two extremes and is closely related to classical notions of sensitivity analysis in causal inference \cite{rosenbaum1987sensitivity,zhao2019sensitivity,tan2006distributional}. 

More precisely, we introduce a symbol $\star$ to denote a missing coordinate, and the samples we actually observe are members of $(\R \cup \inbrace{\star})^d \eqcolon \R_\star^d$. Observed samples are generated by first drawing $X \sim \cP$ and then, conditioned on $X$, drawing a subset $S \subseteq [d]$ of \emph{observed} coordinates from a distribution $K(\cdot \mid X)$. The observed sample $X^\star$ is then defined as
\[
    X^\star_i \coloneq \begin{dcases}
        X_i\;, & i \in S \\
        \star\;, & i \not\in S
    \end{dcases} \;.
\]
We will refer to the distribution $K(\cdot \mid X)$ as a \emph{missingness} or \emph{masking kernel}. Our focus will be on the setting where $K(\cdot \mid X)$ is an \emph{$\eps$-admissible masking kernel}, defined as follows.

\begin{definition}[Realizable contamination \cite{ma2024estimation}]\label{def:model}
    Let $\eps \in (0,1]$. A family of distributions $K(\cdot \mid x)$ on the subsets of $[d]$, indexed measurably by $x \in \R^d$, is an \emph{$\eps$-admissible masking kernel} if there exist a distribution $\pi$ on $2^{[d]}$ and, for every $x \in \R^d$, a distribution $\eta(\cdot \mid x)$ on $2^{[d]}$ such that
    \begin{equation}\label{eq:admissible}
        K(S \mid x) = 
            (1-\eps) \, \pi(S)
            + \eps \, \eta(S\mid x) \qquad
        \text{for all } S \subseteq[d] \text{ and } x \in \R^d.
    \end{equation}
    We refer to $\pi$ as the \emph{MCAR component} and $\eta$ as the \emph{MNAR component} of the masking kernel $K$.
\end{definition}

Prior works \cite{ma2024estimation,verchand2026missing,diakonikolas2026realizable,cherief2025parametric} have aimed at understanding whether any meaningful information can be inferred about the data-generating distribution $\cP$ under this missingness mechanism. 
The seminal paper of \citet*{ma2024estimation} showed that, when the missingness mechanism $K(\cdot \mid X)$ only places mass on $\emptyset$ and $[d]$ (\ie, when each sample is either entirely missing or entirely observed) and $\cP$ is a Gaussian $\cN(\theta, \Sigma)$ with unknown mean and known covariance, consistent estimation of the mean to error $\alpha$ is possible given $n \gtrsim d^{36/31} \lor e^{\Theta(1/\alpha^2)}$ samples. 
Their results for realizable contamination in more than one dimension are restricted to this \emph{all-or-nothing} setting; \cite{ma2024estimation} only consider general missingness patterns in the broader setting of \emph{arbitrary} contamination, in which the MNAR component of the mixture is replaced by an arbitrary distribution over partially observed points. 
They show that consistent estimation is impossible in this setting, and obtain nearly minimax optimal rates for distributions with a given covariance under arbitrary contamination.

In a follow-up work, \citet*{verchand2026missing} proved that, when $\cP = \cN(\theta, \sigma^2 I_d)$ for known $\sigma > 0$, then the sample complexity for mean estimation can be improved to $n \asymp d e^{\Theta(1/\alpha^2)}$, and in fact this dependence is information-theoretically necessary. 
For the same problem, they give an algorithm that, for $\eps$ a small enough constant, draws $d^{O(1/\alpha^2)}$ samples, runs in sample-polynomial time, and achieves error $\alpha$ -- in the regime below this sample size, the problem becomes intractable in the Statistical Query model.
The authors also prove that, when $\cP = \cN(0, \Sigma)$, then estimating the covariance matrix to error $\alpha$ in operator norm has a similar information-computational gap. %
Finally, they show that linear regression with all-or-nothing missingness does not have such a gap, and there is a polynomial-time algorithm that nearly achieves the information-theoretic lower bound (up to a $\log^2(1/\alpha)$ factor in the exponent of the sample complexity).

The work of \citet{diakonikolas2026realizable} studies similar computational questions: they
establish an information–computation gap
in the Statistical Query model (and for Low-Degree Polynomials and PTF tests),
proving that these classes of algorithms must (i) either use substantially more samples than information-theoretically
necessary or (ii) incur exponential runtime. Moreover, they complement the SQ hardness with an algorithm with sample complexity of order $d^{O((\log(1+\frac{\epsilon}{1-\epsilon})/\alpha)^2)}$
with a runtime that is nearly polynomial in $n$ and $d$. Finally, \citet{ma2026adaptive} focus on the construction of confidence intervals for population means when observations are subject to missingness; their results provide the minimax length
of confidence intervals adaptive to potentially unknown parameters of the model for Gaussian distributions and for nonparametric classes
satisfying certain tail or symmetry assumptions. 

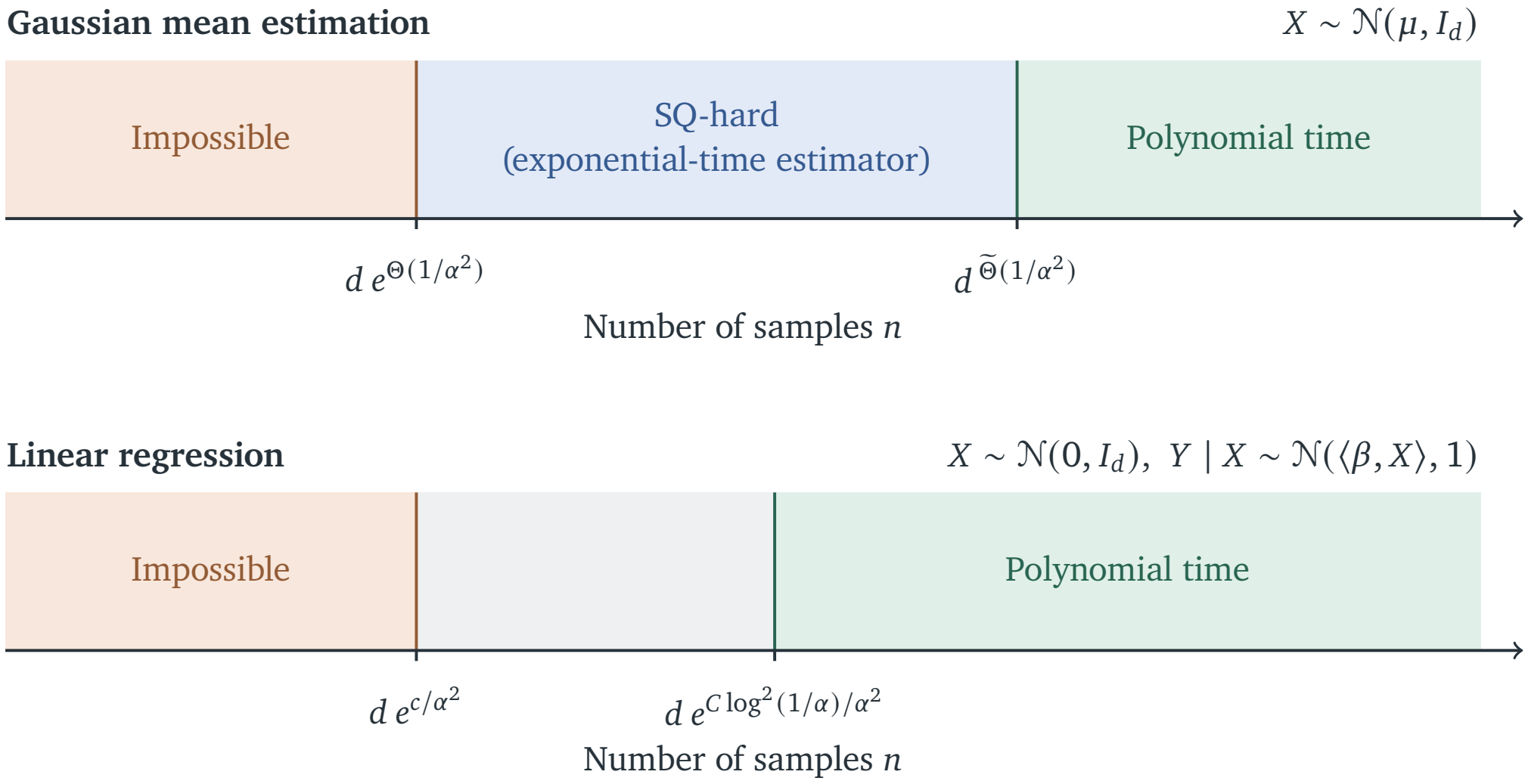
\begin{figure}[!ht]
    \centering
    \begingroup
    \definecolor{regEasyFill}{HTML}{E0F0E9}
    \definecolor{regEasyLine}{HTML}{286451}
    \definecolor{regSampleFill}{HTML}{E3EAF7}
    \definecolor{regSampleLine}{HTML}{355A91}
    \definecolor{regHardFill}{HTML}{F8E7DC}
    \definecolor{regHardLine}{HTML}{925B35}
    \definecolor{regOpenFill}{HTML}{EEF0F1}
    \definecolor{regAxis}{HTML}{263139}
    \begin{tikzpicture}[
        x = 1cm,
        y = 1cm,
        line width = 0.8pt,
        every node/.style = {font = \small, align = center},
        every path/.style = {line join = round}
    ]
        \begin{scope}[yshift = 4.1cm]
            \fill[regHardFill]
                (0, 0) rectangle (3.9, 1.5);
            \fill[regSampleFill]
                (3.9, 0) rectangle (9.6, 1.5);
            \fill[regEasyFill]
                (9.6, 0) rectangle (14, 1.5);
            \draw[regHardLine]
                (3.9, 0) -- (3.9, 1.5);
            \draw[regEasyLine]
                (9.6, 0) -- (9.6, 1.5);
            \draw[->, regAxis]
                (0, 0) -- (14.4, 0);
            \foreach \pos/\labelText in {
                3.9/{d\,e^{\Theta(1/\alpha^2)}},
                9.6/{d^{\,\wt{\Theta}(1/\alpha^2)}}
            } {
                \draw[regAxis]
                    (\pos, 0) -- (\pos, -0.1)
                    node[below = 3pt] {$\labelText$};
            }
            \node[text = regAxis] at (7, -1.05)
                {Number of samples $n$};
            \node[text = regAxis, anchor = base west, inner xsep = 0pt]
                at (0, 1.75)
                {\textbf{Gaussian mean estimation}};
            \node[text = regAxis, anchor = base east, inner xsep = 0pt]
                at (14, 1.75)
                {$X \sim \cN(\mu, I_d)$};
            \node[text = regHardLine]
                at (1.95, 0.75)
                {Impossible};
            \node[text = regSampleLine]
                at (6.75, 0.75)
                {SQ-hard \\ (exponential-time estimator)};
            \node[text = regEasyLine]
                at (11.8, 0.75)
                {Polynomial time};
        \end{scope}
        \begin{scope}
            \fill[regHardFill]
                (0, 0) rectangle (3.9, 1.5);
            \fill[regOpenFill]
                (3.9, 0) rectangle (7.3, 1.5);
            \fill[regEasyFill]
                (7.3, 0) rectangle (14, 1.5);
            \draw[regHardLine]
                (3.9, 0) -- (3.9, 1.5);
            \draw[regEasyLine]
                (7.3, 0) -- (7.3, 1.5);
            \draw[->, regAxis]
                (0, 0) -- (14.4, 0);
            \foreach \pos/\labelText in {
                3.9/{d\,e^{c/\alpha^2}},
                7.3/{d\,e^{C\log^2(1/\alpha)/\alpha^2}}
            } {
                \draw[regAxis]
                    (\pos, 0) -- (\pos, -0.1)
                    node[below = 3pt] {$\labelText$};
            }
            \node[text = regAxis] at (7, -1.05)
                {Number of samples $n$};
            \node[text = regAxis, anchor = base west, inner xsep = 0pt]
                at (0, 1.75)
                {\textbf{Linear regression}};
            \node[text = regAxis, anchor = base east, inner xsep = 0pt]
                at (14, 1.75)
                {$X \sim \cN(0, I_d)$, \ $Y \mid X \sim \cN(\langle \beta, X \rangle, 1)$};
            \node[text = regHardLine]
                at (1.95, 0.75)
                {Impossible};
            \node[text = regEasyLine]
                at (10.65, 0.75)
                {Polynomial time};
        \end{scope}
    \end{tikzpicture}
\endgroup
    \caption{\centering%
    Summary of results of \cite{verchand2026missing,diakonikolas2026realizable} for desired error $\alpha$ at constant contamination with all-or-nothing missing patterns. The gray region is not characterized by these results.}
    \label{fig:allOrNothing}
\end{figure}

To put everything together, the above line of work shows that \emph{consistent} mean and covariance estimation for Gaussians is possible under the realizable $\eps$-contamination model, and in fact the sample complexity scales linearly with the dimension $d$ (in the information-theoretic regime). A summary of the above results for Gaussian mean estimation and linear regression is given in \cref{fig:allOrNothing}.

However, those consistency results only hold when samples are either entirely missing or entirely observed.\footnote{In the appendix of \cite{verchand2026missing}, the results for mean and covariance estimation are extended from all-or-nothing missingness to a fixed collection of missingness patterns: the lower bounds carry over, and the estimators can be appropriately adapted, under the assumption that the MCAR component assigns at least constant probability to every missingness pattern in the collection. 
This is a restrictive assumption, as it limits the collection to constantly many patterns, whereas the missingness mechanisms we study can generate all $2^d$ patterns, each with exponentially small probability.}
The intuitive reason is that the techniques of these works operate on samples that share the same set of revealed coordinates: with all-or-nothing missingness these are the fully observed samples, and the extension of \cite{verchand2026missing} treats the samples following each missingness pattern separately. 
This breaks down when no single pattern occurs with non-negligible probability, as is the case, \eg, when each coordinate is masked independently.
This motivates the following question.

\enlargethispage{\baselineskip}
\begin{center}
    \emph{When is sample- and computationally-efficient estimation possible when samples are \emph{partially} observed\\ under the realizable $\eps$-contamination model?} 
\end{center}

This question was explicitly left open by \citet*{verchand2026missing}, who highlight the fundamental limits of estimation with many missingness patterns as an important direction for future work. For linear regression, \citet*{diakonikolas2026linear} similarly ask what happens when the missingness is neither fully random nor fully adversarial.

\subsection{Our Results}

We stress that we focus on high-dimensional inference in the case where the statistician observes only some of the entries for each sample. The main results of this paper prove novel statistical phenomena compared to the ``all or nothing'' missing case. We focus on the following two most fundamental inference tasks to study the above question. 

\begin{figure}[!ht]
    \centering
    \begingroup
    \definecolor{regimeEasyFill}{HTML}{E0F0E9}
    \definecolor{regimeEasyLine}{HTML}{286451}
    \definecolor{regimeFineFill}{HTML}{F8E7DC}
    \definecolor{regimeFineLine}{HTML}{925B35}
    \definecolor{regimeLargeFill}{HTML}{F4DDE0}
    \definecolor{regimeLargeLine}{HTML}{8B3F4D}
    \definecolor{regimeAxis}{HTML}{263139}
    \resizebox{\linewidth}{!}{%
        \begin{tikzpicture}[
            x = 1cm,
            y = 1cm,
            line width = 0.8pt,
            every node/.style = {font = \small, align = center},
            every path/.style = {line join = round}
        ]
            \fill[regimeFineFill]
                (0, 0) -- (14, 0) -- (14, 4) -- cycle;
            \fill[regimeLargeFill]
                (9.52, 0) rectangle (14, 8.4);
            \fill[regimeEasyFill]
                (0, 0) -- (3.92, 3.024)
                -- (3.92, 8.4) -- (0, 8.4) -- cycle;
            \draw[regimeFineLine]
                (0, 0) -- (9.52, 2.72);
            \draw[regimeLargeLine]
                (9.52, 0) -- (9.52, 8.4);
            \draw[regimeEasyLine]
                (0, 0) -- (3.92, 3.024) -- (3.92, 8.4);
            \draw[gray!65, densely dashed, line width = 0.5pt]
                (3.92, 0) -- (3.92, 3.024);
            \draw[->, regimeAxis]
                (0, 0) -- (14.4, 0);
            \draw[->, regimeAxis]
                (0, 0) -- (0, 8.7);
            \foreach \pos/\labelText in {
                0/0,
                3.92/\eps_0,
                9.52/\eps_1,
                14/1
            } {
                \draw[regimeAxis]
                    (\pos, 0) -- (\pos, -0.1)
                    node[below = 3pt] {$\labelText$};
            }
            \node[text = regimeAxis] at (7, -0.8)
                {Contamination $\eps$};
            \node[text = regimeAxis, rotate = 90] at (-0.8, 4.2)
                {Desired accuracy $\alpha$};
            \node[text = regimeEasyLine, text width = 4cm]
                at (1.96, 6.36)
                {$n = \wt{O}(d / \eps^2)$ samples and $\poly(n)$ time suffice \\ (\cref{thm:meanEstimationUB})};
            \node[text = regimeFineLine, text width = 4cm] at (6.86, 0.8)
                {$n \geq e^{\Omega(d\eps^2/\alpha^2)}$ samples required for any $\alpha < c \eps$ \\ (\cref{thm:meanEstimationLB})};
            \node[text = regimeLargeLine, text width = 4.1cm]
                at (11.76, 5.22)
                {$n \geq e^{\Omega(d/\alpha^2)}$ samples required for any $\alpha$ \\ (\cref{lem:largeContaminationLB})};
            \path (0, 0) -- (3.92, 3.024)
                node[
                    pos = 0.45,
                    sloped,
                    above = 4pt,
                    text = regimeEasyLine
                ] {$\alpha = C\eps$};
            \path (0, 0) -- (9.52, 2.72)
                node[
                    pos = 0.74,
                    sloped,
                    above = 4pt,
                    text = regimeFineLine
                ] {$\alpha = c\eps$};
        \end{tikzpicture}%
    }
\endgroup
    \caption{\centering Overview of our results for Gaussian mean estimation. Here, $\eps_0, \eps_1 \in (0, 1)$ and $c, C > 0$ are absolute constants, and $\alpha$ is Euclidean distance from the true mean.}
    \label{fig:meanEstimationResults}
\end{figure}
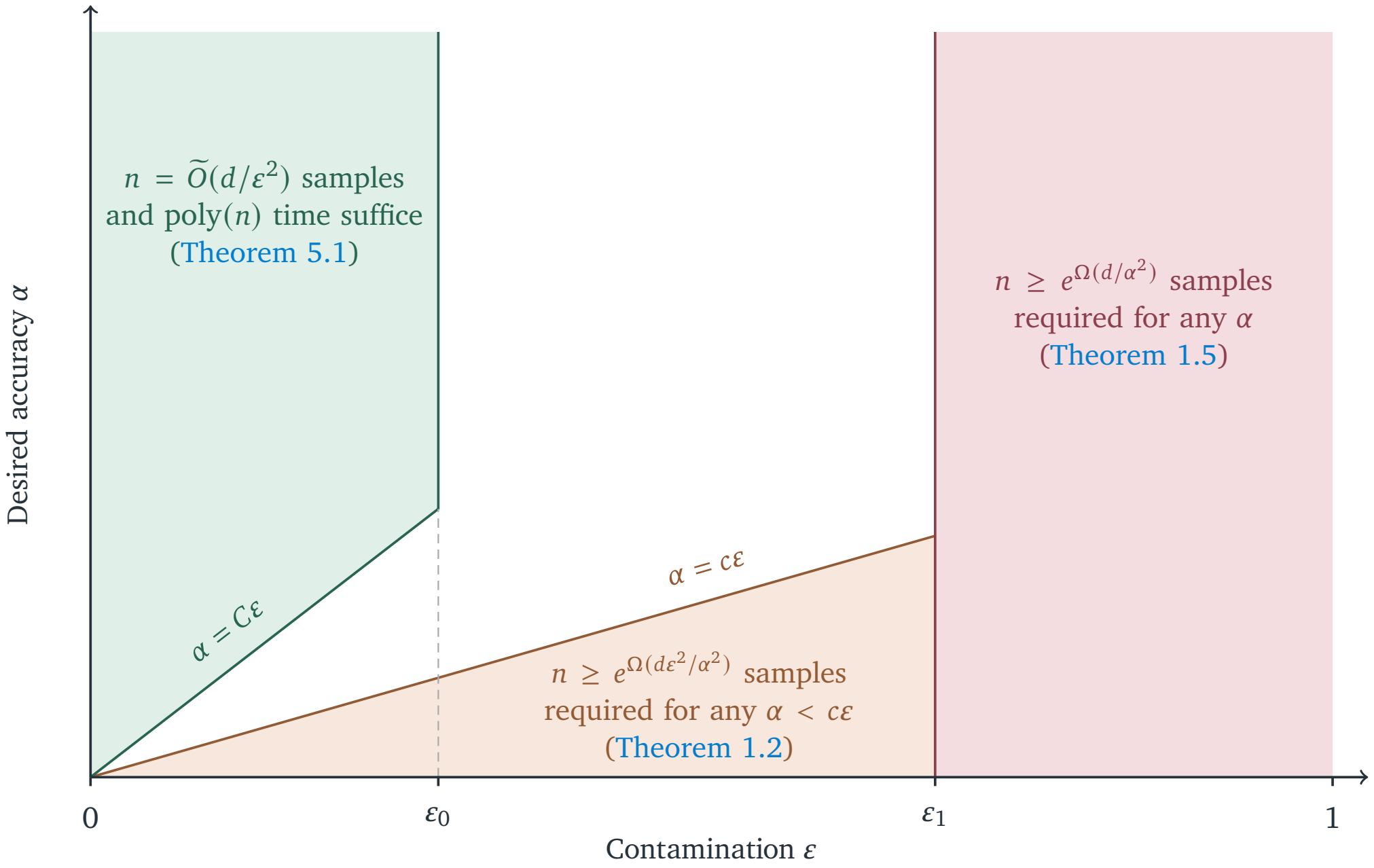

\paragraph{\emph{Gaussian mean estimation.}} The first problem is the  Gaussian mean estimation with partial $\epsilon$-realizable contamination. In this problem, the input consists of an accuracy parameter $\alpha >0$ and $n$ \iid\ samples from an isotropic Gaussian with unknown mean $\mu \in \R^d$, partially masked by an unknown $\epsilon$-admissible masking kernel (\Cref{def:model}). We prove a perhaps surprising set of results, summarized in \Cref{fig:meanEstimationResults}, which indicate that different regimes of contamination $\epsilon$ and accuracy $\alpha$ give different sample and time-complexity landscapes. 

\begin{enumerate}
    \item (Orange Region -- \Cref{thm:meanEstimationLB}) There is an absolute constant $c$ such that for any corruption $\epsilon$, {the (very) high-accuracy} regime $\alpha < c \epsilon$ requires \emph{exponentially many samples} $n \geq \exp(\Omega(d \epsilon^2/\alpha^2))$. This is in stark contrast with the ``all or nothing'' missingness where polynomial sample complexity is  possible.
    
    \item (Green Region -- \Cref{thm:meanEstimationUB}) There are absolute constants $\eps_0 \in (0, 1)$ and $C > c$ such that, when $0 < \epsilon \leq \epsilon_0$ (bounded contamination),
    in the coarser accuracy regime $\alpha \geq C \epsilon$, there exists a $\poly(d,1/\alpha)$-sample and time algorithm estimating the mean to accuracy $\alpha$. For $\alpha \geq C \epsilon \sqrt{\log(1/\epsilon)}$, this already follows from \citet{hu2021robust}; we remove the logarithmic factor, so that the upper and lower bounds match up to a constant.

    \item (Red Region -- \Cref{lem:largeContaminationLB}) When the contamination is very high, \ie, $\epsilon_1 < \epsilon < 1$ for some constant $\eps_1 \in (0, 1)$, then exponentially many samples are required.
\end{enumerate}

We highlight that this is in stark contrast to the all-or-nothing missingness case, since this problem admits an estimator with tight sample complexity $d \exp(\Theta(1/\alpha^2))$ at any constant contamination and any target accuracy.

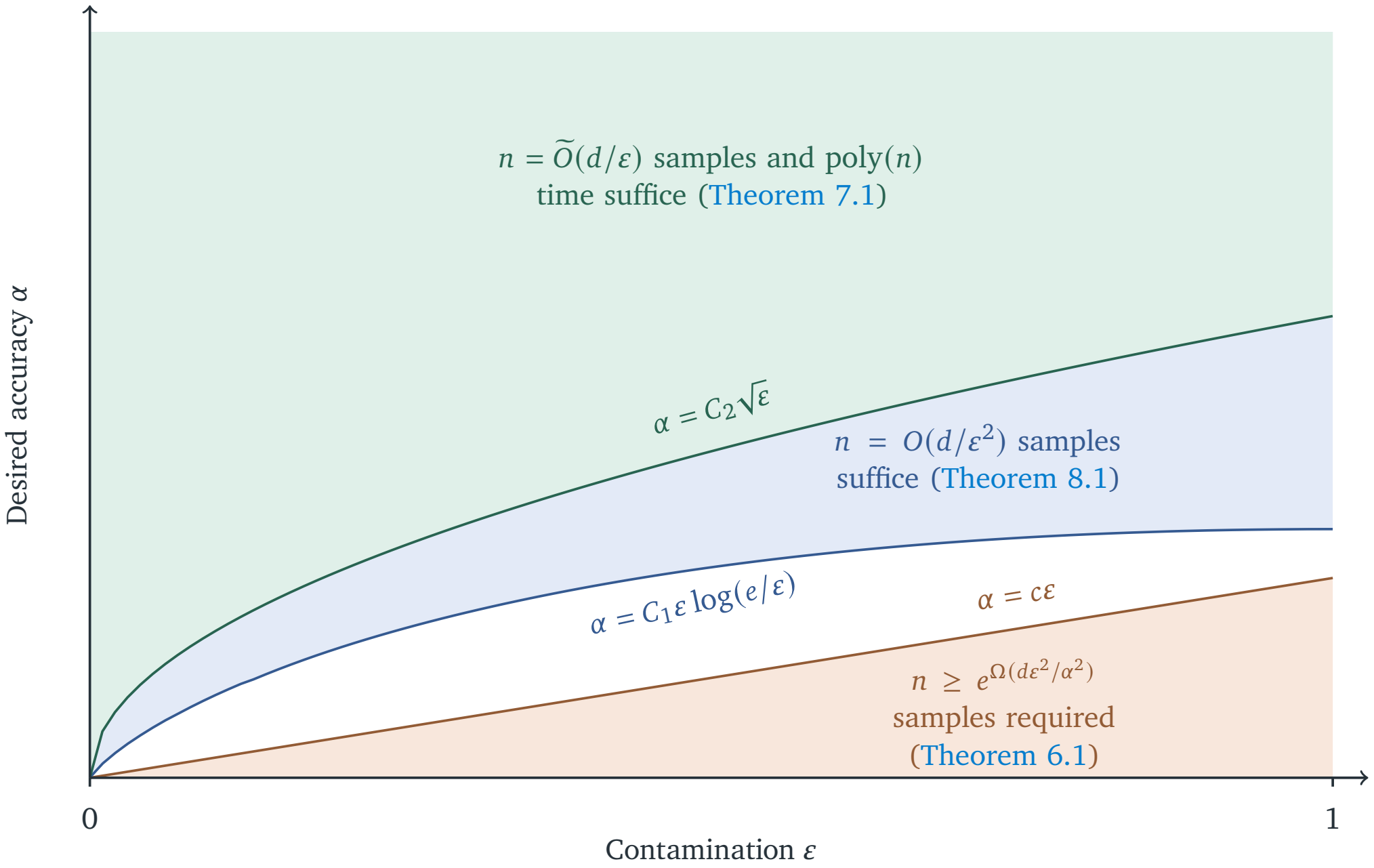
\begin{figure}[!ht]
    \centering
    \begingroup
    \definecolor{regEasyFill}{HTML}{E0F0E9}
    \definecolor{regEasyLine}{HTML}{286451}
    \definecolor{regSampleFill}{HTML}{E3EAF7}
    \definecolor{regSampleLine}{HTML}{355A91}
    \definecolor{regHardFill}{HTML}{F8E7DC}
    \definecolor{regHardLine}{HTML}{925B35}
    \definecolor{regAxis}{HTML}{263139}
    \begin{tikzpicture}[
        x = 1cm,
        y = 1cm,
        line width = 0.8pt,
        every node/.style = {font = \small, align = center},
        every path/.style = {line join = round}
    ]
        \fill[regHardFill]
            (0, 0) -- (14, 0) -- (14, 2.25) -- cycle;
        \fill[regSampleFill]
            (0, 0)
            -- plot[domain = 0.005:14, samples = 100]
                (\x, {2.8*(\x/14)*(1 - ln(\x/14))})
            -- (14, 8.4) -- (0, 8.4) -- cycle;
        \fill[regEasyFill]
            (0, 0)
            -- plot[domain = 0:14, samples = 100]
                (\x, {5.2*sqrt(\x/14)})
            -- (14, 8.4) -- (0, 8.4) -- cycle;
        \draw[regHardLine]
            (0, 0) -- (14, 2.25);
        \draw[regSampleLine]
            (0, 0)
            -- plot[domain = 0.005:14, samples = 100]
                (\x, {2.8*(\x/14)*(1 - ln(\x/14))});
        \draw[regEasyLine]
            plot[domain = 0:14, samples = 100]
                (\x, {5.2*sqrt(\x/14)});
        \draw[->, regAxis] (0, 0) -- (14.4, 0);
        \draw[->, regAxis] (0, 0) -- (0, 8.7);
        \foreach \pos/\labelText in {0/0, 14/1} {
            \draw[regAxis]
                (\pos, 0) -- (\pos, -0.1)
                node[below = 3pt] {$\labelText$};
        }
        \node[text = regAxis] at (7, -0.8)
            {Contamination $\eps$};
        \node[text = regAxis, rotate = 90] at (-0.8, 4.2)
            {Desired accuracy $\alpha$};
        \node[text = regEasyLine, text width = 5cm]
            at (7, 6.8)
            {$n = \wt{O}(d / \eps)$ samples and $\poly(n)$ time suffice (\cref{thm:regressionUB}) };
        \node[text = regSampleLine, text width = 4.5cm]
            at (10, 3.6)
            {$n = O(d / \eps^2)$ samples suffice (\cref{thm:polySampleRegressionUB})};
        \node[text = regHardLine, text width = 3cm]
            at (10.3, 0.72)
            {$n \geq e^{\Omega(d\eps^2/\alpha^2)}$\\ samples required (\cref{thm:regressionLB})};
        \node[text = regEasyLine, rotate = 15]
            at (7, 4.15)
            {$\alpha = C_2\sqrt{\eps}$};
        \node[text = regSampleLine, rotate = 12]
            at (6.8, 1.95)
            {$\alpha = C_1\eps\log(e/\eps)$};
        \path (0, 0) -- (14, 2.25)
            node[pos = 0.75, sloped, above = 4pt, text = regHardLine]
            {$\alpha = c\eps$};
    \end{tikzpicture}
\endgroup
    \caption{\centering Overview of our results for linear regression. Here, $c, C_1, C_2 > 0$ are absolute constants, and $\alpha$ is Euclidean distance from the true parameter vector.}
    \label{fig:regressionResults}
\end{figure}

\paragraph{\emph{Linear regression.}} We also study the problem of linear regression with partial $\epsilon$-realizable contamination. 
In this problem, we assume that the features $X \in \R^d$ are drawn from a centered, sub-Gaussian distribution, and that, conditionally on $X$, the response $Y \in \R$ is a linear function of $X$ with added mean-zero sub-Gaussian noise. That is,
$
    Y = \inangle{\beta, X} + Z
$
where $\beta \in \R^d$ is an unknown parameter vector and $Z \,\indep\, X$. We assume that $Y$ is always observed but $X$ is masked by $\epsilon$-realizable contamination. We again prove that in this setting there are interesting trade-offs between contamination level and desired accuracy, summarized in \cref{fig:regressionResults}:
\begin{enumerate}
    \item (Orange Region -- \Cref{thm:regressionLB}) In the regime where the desired error $\alpha$ is smaller than $c \eps$, the sample complexity scales exponentially with the parameters of the problem (in a similar way to the (very) high-accuracy regime of Gaussian mean estimation). 

    \item (Green Region -- \Cref{thm:regressionUB}) In the regime where $\alpha = C \sqrt{\epsilon}$, linear regression with partial realizable contamination admits a polynomial time algorithm. 

    \item (Blue Region -- \Cref{thm:polySampleRegressionUB}) While the sample complexity is exponential when $\alpha < c \epsilon$, we show that in the intermediate regime where $\alpha = C\epsilon\log(e/\epsilon)$, the sample complexity is polynomial in $d,1/\alpha$ (but with an inefficient runtime).
\end{enumerate}

\begin{remark}
    The feature distribution in our lower bound for linear regression (\cref{thm:regressionLB}) is sub-Gaussian but not Gaussian.
    For Gaussian features whose covariance is not known to the learner, we show a weaker, but still super-polynomial, lower bound in \cref{lem:gaussianRegressionLB}: viewing all other parameters as constants, accuracy $\alpha < c \eps$ requires $e^{\Omega(\sqrt{d / \alpha})}$ samples.
\end{remark}

\begin{figure}[!ht]
    \centering
    \begingroup
    \definecolor{regEasyFill}{HTML}{E0F0E9}
    \definecolor{regEasyLine}{HTML}{286451}
    \definecolor{regSampleFill}{HTML}{E3EAF7}
    \definecolor{regSampleLine}{HTML}{355A91}
    \definecolor{regHardFill}{HTML}{F8E7DC}
    \definecolor{regHardLine}{HTML}{925B35}
    \definecolor{regLargeFill}{HTML}{F4DDE0}
    \definecolor{regLargeLine}{HTML}{8B3F4D}
    \definecolor{regOpenFill}{HTML}{EEF0F1}
    \definecolor{regAxis}{HTML}{263139}
    \begin{tikzpicture}[
        x = 1cm,
        y = 1cm,
        line width = 0.8pt,
        every node/.style = {font = \small, align = center},
        every path/.style = {line join = round}
    ]
        \begin{scope}[yshift = 5.5cm]
            \fill[regHardFill]
                (0, 0) rectangle (4.2, 1.5);
            \fill[regOpenFill]
                (4.2, 0) rectangle (5.9, 1.5);
            \fill[regEasyFill]
                (5.9, 0) rectangle (13.4, 1.5);
            \draw[regHardLine]
                (4.2, 0) -- (4.2, 1.5);
            \draw[regEasyLine]
                (5.9, 0) -- (5.9, 1.5);
            \draw[->, regAxis]
                (0, 0) -- (13.8, 0);
            \foreach \pos/\labelText in {
                4.2/{c\eps},
                5.9/{C\eps}
            } {
                \draw[regAxis]
                    (\pos, 0) -- (\pos, -0.1)
                    node[below = 3pt] {$\labelText$};
            }
            \node[text = regAxis, anchor = base west, inner xsep = 0pt]
                at (-1.6, 1.75)
                {\textbf{Gaussian mean estimation}};
            \node[text = regAxis, anchor = base east, inner xsep = 0pt]
                at (13.4, 1.75)
                {partially observed $X \sim \cN(\mu, \Sigma)$, \ known $\Sigma$ with $\lVert \Sigma \rVert_{\mathrm{op}} = O(1)$};
            \node[text = regAxis, anchor = east]
                at (-0.2, 0.75)
                {$\eps \leq \eps_0$};
            \node[text = regHardLine]
                at (2.1, 0.75)
                {$n \geq e^{\Omega(d\eps^2/\alpha^2)}$ samples \\ required (\cref{thm:meanEstimationLB})};
            \node[text = regEasyLine]
                at (9.65, 0.75)
                {$n = \wt{O}(d/\eps^2)$ samples and $\poly(n)$ time \\ suffice (\cref{thm:meanEstimationUB})};
        \end{scope}
        \begin{scope}[yshift = 3.55cm]
            \fill[regLargeFill]
                (0, 0) rectangle (13.4, 1.1);
            \draw[->, regAxis]
                (0, 0) -- (13.8, 0);
            \node[text = regAxis] at (6.7, -0.5)
                {Desired accuracy $\alpha$};
            \node[text = regAxis, anchor = east]
                at (-0.2, 0.55)
                {$\eps \geq 1/6$};
            \node[text = regLargeLine]
                at (6.7, 0.55)
                {$n \geq e^{\Omega(d/\alpha^2)}$ samples required for any $\alpha$ (\cref{lem:largeContaminationLB})};
        \end{scope}
        \begin{scope}
            \fill[regHardFill]
                (0, 0) rectangle (4.2, 1.5);
            \fill[regOpenFill]
                (4.2, 0) rectangle (5.9, 1.5);
            \fill[regSampleFill]
                (5.9, 0) rectangle (9.6, 1.5);
            \fill[regEasyFill]
                (9.6, 0) rectangle (13.4, 1.5);
            \draw[regHardLine]
                (4.2, 0) -- (4.2, 1.5);
            \draw[regSampleLine]
                (5.9, 0) -- (5.9, 1.5);
            \draw[regEasyLine]
                (9.6, 0) -- (9.6, 1.5);
            \draw[->, regAxis]
                (0, 0) -- (13.8, 0);
            \foreach \pos/\labelText in {
                4.2/{c\eps},
                5.9/{C_1\eps\log(e/\eps)},
                9.6/{C_2\sqrt{\eps}}
            } {
                \draw[regAxis]
                    (\pos, 0) -- (\pos, -0.1)
                    node[below = 3pt] {$\labelText$};
            }
            \node[text = regAxis] at (6.7, -1.05)
                {Desired accuracy $\alpha$};
            \node[text = regAxis, anchor = base west, inner xsep = 0pt]
                at (-1.6, 1.75)
                {\textbf{Linear regression}};
            \node[text = regAxis, anchor = base east, inner xsep = 0pt]
                at (13.4, 1.75)
                {partially observed sub-Gaussian $X$, \ fully observed $Y$};
            \node[text = regAxis, anchor = east]
                at (-0.2, 0.75)
                {all $\eps$};
            \node[text = regHardLine]
                at (2.1, 0.75)
                {$n \geq e^{\Omega(d\eps^2/\alpha^2)}$ samples \\ required (\cref{thm:regressionLB})};
            \node[text = regSampleLine]
                at (7.75, 0.75)
                {$n = O(d/\eps^2)$ samples \\ suffice (\cref{thm:polySampleRegressionUB})};
            \node[text = regEasyLine]
                at (11.5, 0.75)
                {$n = \wt{O}(d/\eps)$ samples \\ and $\poly(n)$ time \\ suffice (\cref{thm:regressionUB})};
        \end{scope}
    \end{tikzpicture}
\endgroup
    \caption{\centering Summary of our results under partial missingness, as a function of the desired accuracy $\alpha$. The absolute constants are as in \cref{fig:meanEstimationResults,fig:regressionResults}, and the gray regions are not characterized by our results.}
    \label{fig:partialSummary}
\end{figure}
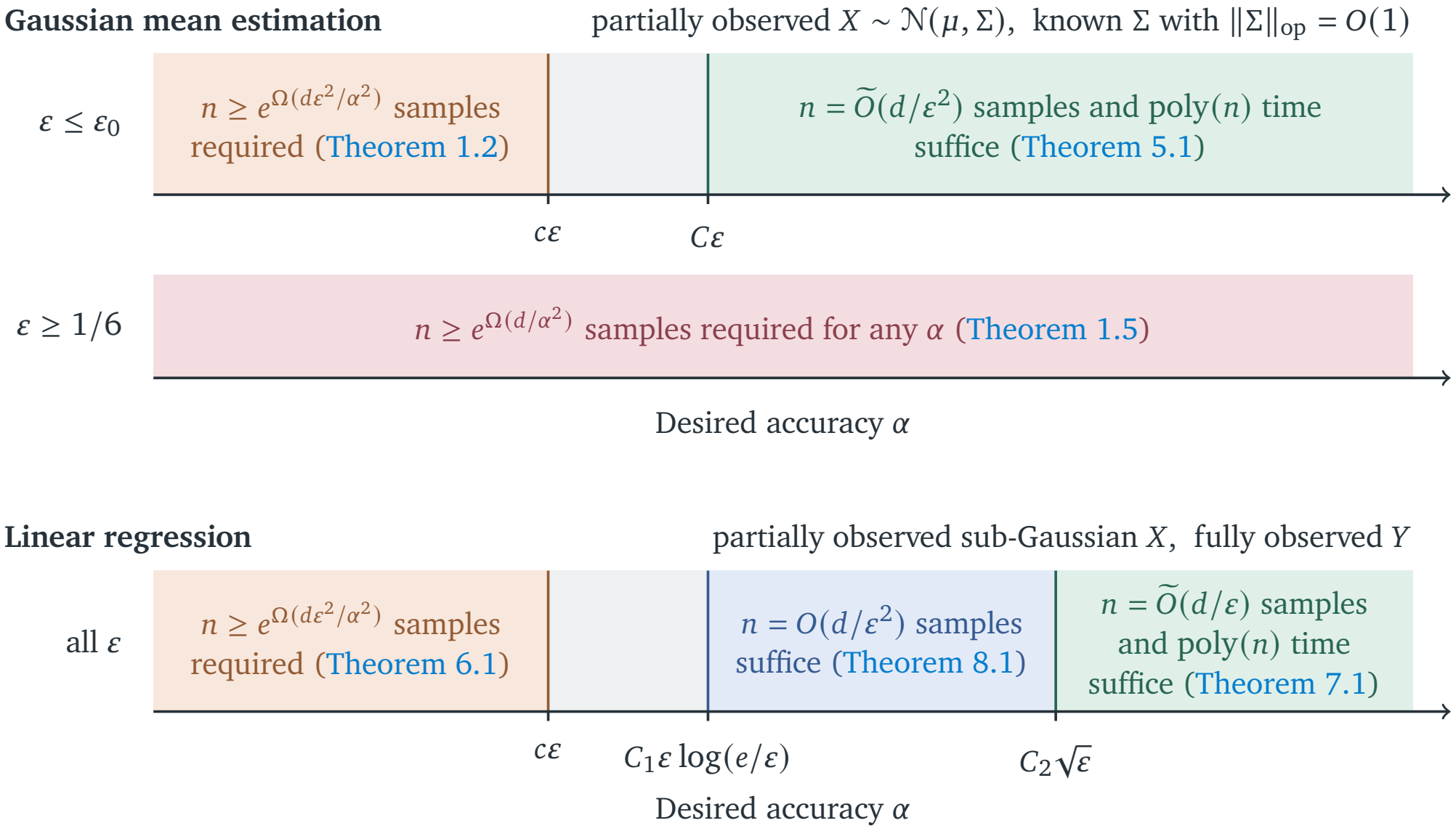

\paragraph{Summary of Results.}
To put the above in contrast to \Cref{fig:allOrNothing}, we provide a summary of all our results in \Cref{fig:partialSummary}.

\subsection{Gaussian Mean Estimation}

In this section, we zoom in on the details of \Cref{fig:meanEstimationResults}. In contrast to prior work that worked on the all-or-nothing missingness, we prove that partial missingness can lead to very strong negative results. Even for Gaussian mean estimation, we prove that exponential in $d$ many samples are required for estimation under this missingness model. Specifically, our first result is:

\begin{theorem} \label{thm:meanEstimationLB}
    Let $d \geq 1, n \in \N^*$ and $\eps \in (0, 1]$. For any estimator $\hmu \colon (\R_\star^d)^n \to \R^d$, there exists some mean vector $\mu \in \R^d$ and some $\eps$-admissible masking kernel $K(\cdot \mid X)$ such that the following holds. Let $\cR_{\mu, K}$ be the distribution over $\R_\star^d$ obtained by applying the kernel $K(\cdot \mid X)$ to a sample from the Gaussian $\cN(\mu, I_d)$. Then,
    \[
        \Pr_{
            (X^\star_1, \ldots, X^\star_n) \sim \cR_{\mu, K}^{\otimes n}
        } \inparen{
            \norm{\hmu(X^\star_1, \ldots, X^\star_n) - \mu}_2
            \geq c \eps \min\inparen{
                1,
                \sqrt{\frac{d}{\log(16 n)}}
            }
        }
        \geq \frac{3}{8} \;,
    \]
    where $c > 0$ is some universal constant. Moreover, the MCAR component of $K(\cdot \mid X)$ is uniform masking.
\end{theorem}

Hence, there is an absolute constant $c$ such that for any constant contamination budget $\eps$ and any accuracy $\alpha < c \cdot \eps$, any mean estimator requires at least $e^{\Omega(d / \alpha^2)}$ samples to achieve error at most $\alpha$ uniformly over the class of identity-covariance Gaussian distributions.
At the same time, we show that a sharp transition phenomenon appears on the positive side.
As we explain in \cref{subsec:relatedWorks}, the work of \citet{hu2021robust} already shows that, when the contamination scale $\eps$ is at most a sufficiently small positive constant, there is an absolute constant $C > 0$ such that the mean can be estimated to any accuracy $\alpha \geq C \cdot \eps \sqrt{\log(1/\eps)}$ using \emph{polynomially} many samples and runtime, when the covariance matrix is known and diagonal.
We extend to arbitrary known covariance and prove that the $\sqrt{\log(1 / \eps)}$ factor can be removed in our setting, thus obtaining an upper bound that precisely matches the scale of the lower bound in \cref{thm:meanEstimationLB}, differing only in constant factors.
\begin{inftheorem}[see \cref{thm:meanEstimationUB}]
    Suppose that $\eps \in (0, 1)$ is at most a sufficiently small constant, and let $\mu \in \R^d$ and $\Sigma \in \R^{d \times d}_{\succ 0}$ with $\norm{\Sigma}_\op \leq O(1)$.
    Let $K(\cdot \mid X)$ be an $\eps$-admissible kernel whose MCAR component reveals each coordinate with constant probability.
    There exists an algorithm that takes as input $\eps$, $\Sigma$ and $n = \wt{O}(d / \eps^2)$ \iid\ samples from $\cN(\mu, \Sigma)$ masked by $K(\cdot \mid X)$, runs in $\poly(n)$ time, and returns $\hmu \in \R^d$ such that, with probability at least $99 \%$,
    \[
        \norm{\hmu - \mu}_2 \leq O(\eps) \;.
    \]
\end{inftheorem}

At first sight, the two above results might seem conflicting. The surprising phenomenon is that, under partial masking and for sufficiently small contamination scale $\eps \leq \eps_0$, the problem of Gaussian mean estimation has a very sharp transition:

\begin{enumerate}
    \item At the high-accuracy regime $\alpha < c \epsilon$, the problem is hard and requires exponentially many samples. (Consistent estimation remains possible; see \cref{remark:consistentEstimation}.)

    \item However, when the desired accuracy becomes coarser, \ie, $\alpha \geq C \cdot \epsilon$ for a constant $C > c$, the problem becomes feasible and amenable to polynomial time algorithms.
\end{enumerate}

\begin{remark}[Consistent estimation] \label{remark:consistentEstimation}
    Even though high accuracy requires exponentially many samples, consistent estimation of the mean remains possible for every $\eps < 1$, provided that the MCAR component reveals each coordinate with positive probability.
    Indeed, let $q_j > 0$ be the probability that the MCAR component reveals the $j$-th coordinate.
    Conditional on $X_j$, this coordinate is revealed with probability $(1 - \eps) \, q_j + \eps \, \eta_j(X_j)$ for some $\eta_j(X_j) \in [0, 1]$, so each coordinate on its own is a univariate instance of realizable contamination with all-or-nothing missingness.
    Hence, we can apply the estimator of \citet*{verchand2026missing} (Theorem 3.1 and Lemma 1.2 therein, for $d = 1$) to each coordinate separately.
    For constant $\eps$ and $\min_j q_j$, its error is $O(\nfrac{1}{\sqrt{\log n}})$ on each coordinate; hence, for $\Sigma = I_d$, we obtain error $\alpha$ with $n = e^{O(d / \alpha^2)}$ samples, which matches the exponent of \cref{thm:meanEstimationLB} up to constant factors.
    The same argument applies to linear regression when $X \sim \cN(0, I_d)$ and the noise is Gaussian: each pair $(X_j, Y)$ is an instance of univariate regression with all-or-nothing missingness and parameter $\beta_j$, to which the estimator of \cite[Theorem~5.1]{verchand2026missing} applies.
\end{remark}

While we do not attempt to optimize the constant contamination $\eps_0$ below which our upper bound applies, we show that at least \emph{some} constant upper bound on the contamination $\eps$ is required, otherwise no polynomial-sample estimator can exist for any fixed constant accuracy. Finally, when the contamination is very high, \ie, $\epsilon \geq 1/6$, we prove an exponential sample lower bound at any accuracy.

\begin{lemma} 
[High Contamination]
\label{lem:largeContaminationLB}
    Suppose that $\eps \in [1/6, 1]$, and let $d \geq 1$ and $n \in \N^*$.
    Under the notation of \cref{thm:meanEstimationLB}, for any estimator $\hmu \colon (\R_\star^d)^n \to \R^d$, there exists some mean vector $\mu \in \R^d$ and some $\eps$-admissible kernel $K(\cdot \mid X)$, such that, for some universal constant $c > 0$,
    \[
        \Pr_{
            (X^\star_1, \ldots, X^\star_n)
            \sim \cR_{\mu, K}^{\otimes n}
        } \inparen{
            \norm{\hmu(X^\star_1, \ldots, X^\star_n) - \mu}_2
            \geq c \sqrt{\frac{d}{\log(4nd)}}
        }
        \geq \frac{3}{8} \;,
    \]
    and the MCAR component of $K(\cdot \mid X)$ reveals each coordinate with probability at least some universal constant.
\end{lemma}

Some remarks are in order to further clarify the picture for Gaussian mean estimation. \Cref{thm:meanEstimationLB} states that, for any constant contamination scale $\eps \in (0, 1)$, achieving accuracy $\alpha \leq c \eps$ for some sufficiently small constant $c > 0$ requires $e^{\Omega(d / \alpha^2)}$ samples in the worst case.
However, it does not preclude the possibility of achieving any accuracy $\alpha > c \eps$ under $\poly(d, \nfrac{1}{\alpha})$ samples.
As $\eps \to 0$, this makes sense, since we can achieve perfect accuracy in the limit simply by drawing polynomially many MCAR samples and computing the sample mean, so long as each coordinate has at least constant probability of being observed.
However, on the other end, as $\eps \to 1$, we may intuitively expect that the MNAR adversary has sufficient power to make achieving \emph{any} constant accuracy impossible with polynomially many samples.
This is precisely what \cref{lem:largeContaminationLB} establishes.
As we mentioned, our results for Gaussian mean estimation under partial realizable contamination are schematically summarized in \cref{fig:meanEstimationResults}.

\begin{remark}
    Throughout this introduction, we state our results for MCAR components that reveal each coordinate with at least constant probability.
    In general, the quantity that governs the transition is the ratio $\eps / q_{\min}$, where $q_{\min}$ is the smallest probability with which the MCAR component reveals a coordinate: our upper bound requires this ratio to be at most a small constant and achieves error $O(\eps / q_{\min})$ (\cref{thm:meanEstimationUB}), whereas exponentially many samples can be required for every fixed accuracy once this ratio is at least a constant (\cref{remark:ratio}).
\end{remark}

\subsection{Linear Regression}
Beyond mean estimation, we extend our techniques to the problem of linear regression under $\eps$-realizable partial missingness. The setting we consider is the following: we assume that the features $X \in \R^d$ are drawn from a centered, sub-Gaussian distribution (see \cref{def:subGaussian}) with at least constant variance in all directions. That is,
\begin{equation} \label{eq:featureDistributionAssumptions}
    \Exp X = 0 \;, \qquad
    \Exp X X^\top \succeq \lambda \cdot I_d \;, \qquad
    \norm{X}_{\psi_2} \leq \sigma
\end{equation}
for some constants $\sigma \geq 1$ and $\lambda \in (0, 1]$. Conditional on $X$, the response $Y \in \R$ is a linear function of $X$ with added mean-zero sub-Gaussian noise, \ie,
\begin{equation} \label{eq:responseDistributionAssumptions}
    Y = \inangle{\beta, X} + Z \;, \qquad
    \norm{\beta}_2 \leq B\;, \qquad
    \norm{Z}_{\psi_2} \leq \tau \;, \qquad
    \Exp{Z} = 0 \;, \qquad
    Z \,\indep\, X
\end{equation}
where $\beta \in \R^d$ is an unknown parameter vector and $B, \tau > 0$.
The goal is to estimate $\beta$ in $L_2$ norm using independent measurements of $(X, Y)$.
In the $\eps$-realizable contamination model, we further assume that $(X, Y)$ are not directly observed, but rather the features $X$ are masked by an $\eps$-admissible kernel $K(\cdot \mid X, Y) \in \Delta(2^{[d]})$, while the response $Y$ is always observed. Here, $\eps$-admissibility is as in \cref{def:model}, with the kernel and its MNAR component indexed by the pair $(x, y) \in \R^d \times \R$ instead of $x$.

We remark that, in the case where the missingness mechanism simply reveals each coordinate with a fixed probability independently of the others (hence, the mechanism is entirely MCAR), this model is the same as that studied by \citet{loh2011high}. In this setting, \citet{loh2011high} showed that it is possible to estimate $\beta$ to $\alpha$ accuracy using $\poly(d, \nfrac{1}{\alpha})$ samples and time.

Our first result extends our mean estimation lower bound (\cref{thm:meanEstimationLB}) to our (partially) masked regression model. Specifically, we establish that, viewing all other model parameters as constants, there is some sufficiently small constant $c > 0$ such that any estimator achieving accuracy $\alpha < c \eps$ requires at least $e^{\Omega(d \eps^2/\alpha^2)}$ samples.
This holds even when we restrict ourselves to $\eps$-admissible masking kernels whose MCAR components act independently on each coordinate.
Hence, in sharp contrast to the independent MCAR case, consistent estimation requires exponentially many samples, even at small contamination scale $\eps$.

\begin{inftheorem}[see \cref{thm:regressionLB}]
    Let $d \geq 2$, $n \in \N^*$ and $\eps \in (0, 1]$. For any estimator $\wh{\beta}$, there exists a regression model with constant $\sigma, \lambda, B, \tau$ and parameter vector $\beta \in \R^d$, and an $\eps$-admissible kernel $K(\cdot \mid X, Y)$, such that, if $\cR$ is the distribution over $\R_\star^d \times \R$ obtained by applying $K(\cdot \mid X, Y)$ to a sample $(X, Y)$ from the regression model, then
    \[
        \Pr_{\cR^{\otimes n}} \inparen{
            \norm{\wh{\beta} - \beta}_2
            \geq c \eps \min\inbrace{
                1,
                \sqrt{\frac{d}{\log(16 n)}}
            }
        }
        \geq \frac{3}{8} \;,
    \]
    where $c > 0$ is some universal constant. Moreover, the MCAR component of $K(\cdot \mid X, Y)$ masks each coordinate independently.
\end{inftheorem}

For our upper bounds, we adopt the setting of \cite{loh2011high}, and we assume that the MCAR component of our masking kernel reveals each coordinate with a fixed probability independently of the others; the MNAR component may act adversarially. Our first positive result shows that, while consistent estimation of $\beta$ is impossible under polynomial samples and time, it is still possible to obtain a useful approximation with error at most $O(\sqrt\eps)$.

\begin{inftheorem}[see \cref{thm:regressionUB}]
    Suppose that $\sigma, \lambda, \tau, B = \Theta(1)$ and $\eps \in (0, 1)$ are known.
    Let $K(\cdot \mid X, Y)$ be an $\eps$-admissible kernel whose MCAR component reveals each coordinate independently with constant probability.
    There exists an algorithm that draws $n = \wt{O}(d / \eps)$ independent samples masked by $K(\cdot \mid X, Y)$, runs in $\poly(n)$ time, and outputs $\wh\beta \in \R^d$ such that, with probability at least $99 \%$,
    \[
        \norm{\wh\beta - \beta}_2
        \leq O(\sqrt\eps) \;.
    \]
\end{inftheorem}

In contrast to our results in Gaussian mean estimation, our computational upper bound $O(\sqrt\eps)$ leaves a gap above our information-theoretical lower bound $\Omega(\eps)$. Closing this gap is an interesting problem which we leave open. However, we are able to close at least the statistical aspect of this gap, up to logarithmic factors. Specifically, we show that, using exponential runtime but polynomially many samples, it is possible to obtain accuracy up to $O(\eps \log \nfrac{e}{\eps})$.

\begin{inftheorem}[see \cref{thm:polySampleRegressionUB}]
    Suppose that $\sigma, \lambda, \tau, B = \Theta(1)$ and $\eps \in (0, 1)$ are known.
    Let $K(\cdot \mid X, Y)$ be an $\eps$-admissible kernel whose MCAR component reveals each coordinate independently with constant probability.
    There exists an algorithm that draws $n = O(d / \eps^2)$ independent samples masked by $K(\cdot \mid X, Y)$, and outputs $\wh\beta \in \R^d$ such that, with probability at least $99 \%$,
    \[
        \norm{\wh\beta - \beta}_2
        \leq O\inparen{
            \eps\log\frac{e}{\eps}
        } \;.
    \]
\end{inftheorem}

As before, our results for sub-Gaussian linear regression under partial realizable contamination are schematically summarized in \cref{fig:regressionResults}.

\subsection{Related Works} \label{subsec:relatedWorks}

\paragraph{Missing Completely at Random.}
Under MCAR, the masking mechanism is independent of the complete observation \cite{rubin1976inference}.
Even independent masking poses various difficulties in high dimensional inference. Even if each
coordinate is observed with probability $q$ (independent failures model or uniform MCAR), naive estimators that use complete samples need $q^{-d}$ observations in expectation. Hence, one needs to make use of the missing data in order to avoid the curse of dimensionality. There are multiple works operating in the MCAR setting \cite{loh2011high,lounici2014high,cai2016minimax,goel2019learning,wang2019rate,zhu2022high,tony2019high}. For instance, close to our linear regression case,
Loh and Wainwright~\cite{loh2011high} give statistical and computational
guarantees for sparse regression with missing covariates.

\paragraph{Missing Not at Random.}
Under MNAR, the probability of a mask may depend on the values that it hides, even after conditioning on the observed coordinates. 
This creates an identification problem because different complete-data distributions and masking mechanisms can induce exactly the same observed-data law \cite{little2019statistical,miao2016identifiability}. 
In this line of work, parametric assumptions are needed for identification and algorithmic progress was recently made in the case of all-or-nothing missingness, which corresponds to the areas of truncated or censored statistics (\eg, \cite{kouridakis2026linear,fotakis2020booleanProductTruncated,daskalakis2018efficient,daskalakis2019computationally,daskalakis2021efficient,zampetakis2022analyzing,lee2024efficient,liu2026fast}). 

\paragraph{Robust Mean Estimation from Incomplete Data.}
The work closest to our algorithm for Gaussian mean estimation is that of \citet{hu2021robust}.
In their model, an adversary first chooses the set of revealed coordinates of each sample. 
The samples are then drawn independently from distributions with a common mean, and the adversary may arbitrarily modify an $\eps$-fraction of the samples, including their sets of present coordinates.
Assuming that every coordinate is present in at least a $\gamma$-fraction of the samples, where $\gamma \geq C \eps$ for a sufficiently large constant $C$, they give nearly-linear time algorithms that achieve error $O((\eps / \gamma) \sqrt{\log(\gamma / \eps)})$ for sub-Gaussian distributions with identity covariance, and $O(\sqrt{\eps / \gamma})$ for distributions with bounded covariance.
Our model is a special case of theirs; indeed, observations through an $\eps$-admissible kernel can be generated by drawing a clean dataset, drawing a mask for each sample from the MCAR component (independently of the sample), and then, for each sample, re-drawing the mask from the MNAR component (conditionally on the sample) independently with probability $\eps$.
With high probability, at most a $2\eps$-fraction of the samples will be masked by the MNAR component.
Furthermore, assuming that the MCAR component reveals each coordinate with probability at least $q_{\min}$, with high probability every coordinate remains present in at least a $q_{\min} / 2$-fraction of them.
Consequently, the results of \citet{hu2021robust} imply error $O((\eps / q_{\min}) \sqrt{\log(q_{\min} / \eps)})$ for identity-covariance Gaussians in our model, and error $O(\sqrt{\eps / q_{\min}})$ under bounded covariance.

Our algorithm for Gaussian mean estimation (\cref{alg:meanEstimation}) follows the same strategy as their algorithm: it starts from the coordinate-wise median of the revealed values, imputes the missing coordinates around the current estimate, and iteratively applies a robust mean estimator for complete data to the imputed samples.
The main difference is the last phase, which exploits the additional structure of our setting: the clean distribution is Gaussian, the masks of the clean samples are \iid, and the contamination is of Huber type, \ie, the contaminated samples are themselves independent draws from a fixed distribution, rather than being chosen by an adversary who inspects the whole dataset.
We leverage this additional structure to show that the imputed samples follow a Huber mixture whose clean component is \emph{exactly} Gaussian (\cref{lem:completion}), and whose contamination rate is $O(\eps)$ once the current estimate is $O(\sqrt{\eps})$-accurate.
This allows us to use the robust estimator of \cite{diakonikolas2023near} to remove the logarithmic factor and obtain error $O(\eps / q_{\min})$, which, for constant $q_{\min}$, matches the lower bound of \cref{thm:meanEstimationLB} up to a constant factor.
Moreover, in the sub-Gaussian case, \citet{hu2021robust} require the covariance to be a known diagonal matrix and leave correlated coordinates as an open problem; for Gaussian data, we are able to handle arbitrary known covariance via a simple pre-processing step (\cref{lem:normalization}).

Lastly, as noted in the introduction, \citet*{ma2024estimation} study general missingness patterns under an \emph{arbitrary} contamination model, which also contains ours, and obtain nearly minimax optimal rates for distributions with a given covariance. Their estimator is also based on iterative imputation, and for identity covariance its error under contamination is of order $\sqrt{\eps / q_{\min}}$.

\paragraph{Coordinate-Level Adversaries.}
A different line of work considers adversaries that inspect the data and may hide or replace each coordinate in at most an $\eta$-fraction of the samples, with no MCAR component. \citet*{liu2021robust} study Gaussian mean estimation in this model and show that the error must grow with the dimension, as $\Omega(\eta \sqrt{d})$. 
\citet*{diakonikolas2026linear} characterize the optimal error for linear regression with Gaussian features: it also grows with the dimension, and no non-trivial estimation is possible once $\eta \gtrsim 1 / \sqrt{d}$. Such an adversary may affect almost every sample, whereas in our model the MNAR component affects only an $\eps$-fraction of the samples, which is what allows for dimension-free error guarantees.

\paragraph{Sensitivity Analysis.}
The studied realizable contamination model is closely related to the sensitivity analysis framework in observational studies \cite{zhao2019sensitivity,rosenbaum1987sensitivity}. In particular, in cases where unconfoundedness is violated and treatment effect identification requires further modeling assumptions \cite{cai2025makestreatmenteffectsidentifiable}, there is a rich line of work that studies partial identification \cite{manski2003partial} under a sensitivity analysis framework that models deviation from unconfoundedness (which is in parallel to deviation from MCAR in our case).

\subsection{AI Methodology}
We used OpenAI’s GPT models and Anthropic's Claude models to assist with developing and checking arguments and designing the plots. 
Our initial motivation was our observation that the unbiased gradient estimator of \cite{loh2011high} for the problem of linear regression with independently missing feature coordinates could be extended to the case where $\eps$-MNAR contamination is added to the features.
We used ChatGPT Astra 5.6 to formalize this observation, and then continued examining parameter estimation in the $\eps$-realizable setting by focusing on the fundamental problems of Gaussian mean estimation and sub-Gaussian linear regression.
For Gaussian mean estimation, we extensively interacted with the model in order to understand the computational landscape, pointing it towards previous relevant constructions for the lower bound \cite{ma2024estimation,verchand2026missing,diakonikolas2026realizable}, and towards existing algorithms in robust statistics for the upper bound \cite{diakonikolas2023algorithmic,diakonikolas_robust_highdim_pratical_17,diakonikolas2023near}.
Having this result, we believed that a similar lower bound construction would be able to transfer to linear regression, aiming at matching our existing upper bound. 
Then, we interacted with the model to extend the mean estimation lower bound to the linear regression case.
Lastly, the technique used in the exponential-time algorithm for linear regression is standard, and the model helped us formalize it.
We re-wrote all proofs in detail to expose the intuition behind them and explain the techniques and constructions used.
We also used both ChatGPT Astra 5.6 and Claude Fable 5.2 to derive the lower bound for Gaussian features (\cref{lem:gaussianRegressionLB}), to compare our results with prior work, and, at the final steps of writing the paper, to help fix any errors or formatting issues.

\section{Technical Overview} \label{sec:overview}

In this section, we provide an overview of our techniques regarding the lower and the upper bounds.

\subsection{Lower Bound Techniques}

Our sample complexity lower bounds are information-theoretical and rely on standard tools from statistical minimax theory. 
In particular, we use Le Cam's two point method (\cref{lem:lecam,cor:estTest}); given a class $\cP \coloneq \inbrace{P_\theta \colon \theta \in \Theta}$ of distributions indexed by some parameter $\theta$ in a vector space $\Theta$, establishing a lower bound for estimating $\theta$ uniformly over $\cP$ reduces to showing the existence of two distributions $P_{\theta_1}, P_{\theta_2} \in \cP$ which are close in TV distance, yet their parameters $\theta_1, \theta_2$ are separated. 
This approach formalizes the intuitive fact that, given two candidate distributions which are close in TV distance, distinguishing between them requires many samples.
Hence, all our lower bounds rely on constructing two problem instances with sufficiently separated parameters, whose observed distributions are exponentially close in TV distance, and we will now briefly discuss our constructions.

\subsubsection{Gaussian Mean Estimation\texorpdfstring{ (\cref{sec:meanEstimationLB})}{}}
For our main lower bound (\cref{thm:meanEstimationLB}), our construction naturally begins by considering two identity-covariance Gaussians centered at $\pm r v_d$, where $v_d = (\nfrac{1}{\sqrt{d}}, \ldots, \nfrac{1}{\sqrt{d}}) \in \R^d$ is a unit vector and $r > 0$ is a separation parameter.
As explained above, the main task is to construct two $\eps$-admissible masking kernels $K_\pm$, one for each Gaussian, such that the masked Gaussians appear close in TV distance. Concretely, we wish to show the following.

\begin{lemma} \label{lem:tvDistanceBound}
    Let $d \geq 1$ and $\eps \in (0, 1]$, and let $v_d = (\nfrac{1}{\sqrt{d}}, \ldots, \nfrac{1}{\sqrt{d}}) \in \R^d$. For any $0 < r \leq \eps / 32$, there exist some $\eps$-admissible kernels $K_+, K_-$ such that the following holds. Let $\cR_\pm$ be the distribution over $\R_\star^d$ obtained by applying the kernel $K_\pm(\cdot \mid X)$ to a sample from the Gaussian $\cN(\pm r v_d, I_d)$. Then,
    \[
        \tv(\cR_+, \cR_-)
        \leq 4 \exp\inparen{
            - \frac{c d \eps^2}{r^2}
        } \;,
    \]
    where $c > 0$ is some universal constant. Moreover, the MCAR component of both $K_+, K_-$ is uniform masking.
\end{lemma}

To obtain intuition, suppose that we are allowed to apply arbitrary MNAR masking to both distributions, and we wish to make them appear identical. 
Since each coordinate of an identity-covariance Gaussian is independent of the rest, we can restrict our attention to MNAR kernels that mask each coordinate independently; hence we can focus on the one-dimensional case.
Given two one-dimensional Gaussians $\cN(a, 1)$ and $\cN(b, 1)$, an approach to make one appear like the other is to reveal samples with probability proportional to the likelihood ratio of the two distributions; that is, given $X \sim \cN(a, 1)$, reveal it with probability $\min\inbrace{1, \phi(X - b) / \phi(X - a)}$, and use the inverse ratio for $X \sim \cN(b, 1)$.
It is easy to see that, under this masking only, the two observed distributions become identical, and in fact the distribution of $X$ conditional on it being revealed has density proportional to $\min\inbrace{\phi(x - a), \phi(x - b)}$ in both cases.

Of course, the kernels we construct must be $\eps$-admissible, hence they cannot act in the above way. Even so, the preceding discussion points to what the ideal design would look like.
For our actual construction, instead of directly trying to make our two Gaussians $\cN(r v_d, I_d)$ and $\cN(-r v_d, I_d)$ appear close to each other (which would require us to simultaneously design two MNAR components), it will be more convenient to define an intermediate distribution which \emph{only} contains MCAR masking, and then show how to design a single MNAR component that makes $\cN(\theta v_d, I_d)$ appear like that distribution, for each $\theta \in \pm r$.
Hence, for some parameter $h > 0$, consider the mixture
\begin{equation} \label{eq:cleanMixture}
    \cD_\star \coloneq \frac{1}{2} \cN(h v_d, I_d) + \frac{1}{2} \cN(-h v_d, I_d) \;.
\end{equation}

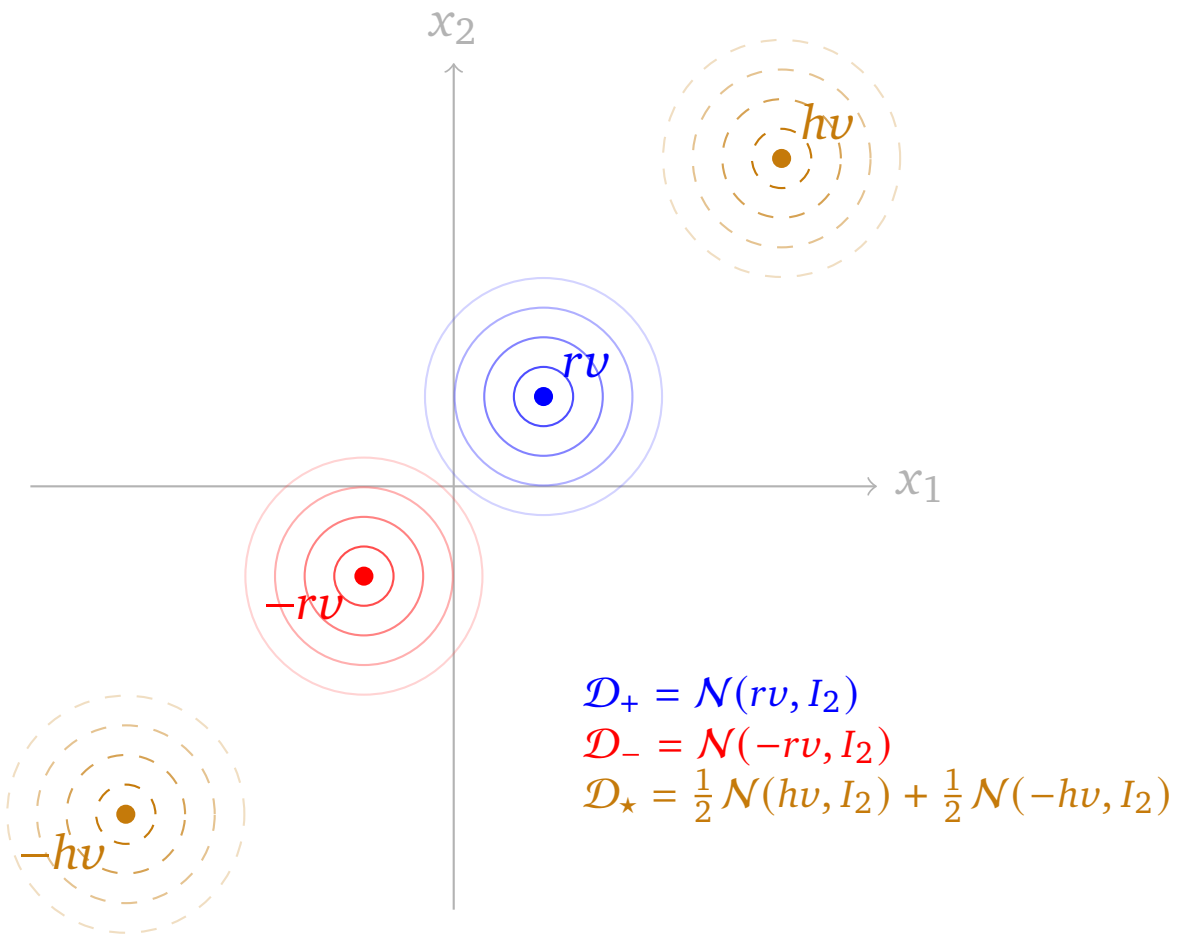
\begin{figure}
    \centering
    \begin{tikzpicture}[scale=2.8]

  \def\eps{0.3}
  \pgfmathsetmacro{\h}{2*sqrt(\eps)}
  \pgfmathsetmacro{\vx}{1/sqrt(2)}
  \pgfmathsetmacro{\vy}{1/sqrt(2)}

  \pgfmathsetmacro{\muPx}{\eps*\vx}
  \pgfmathsetmacro{\muPy}{\eps*\vy}
  \pgfmathsetmacro{\muMx}{-\eps*\vx}
  \pgfmathsetmacro{\muMy}{-\eps*\vy}
  \pgfmathsetmacro{\muHPx}{\h*\vx}
  \pgfmathsetmacro{\muHPy}{\h*\vy}
  \pgfmathsetmacro{\muHMx}{-\h*\vx}
  \pgfmathsetmacro{\muHMy}{-\h*\vy}

  \draw[->, gray!60] (-1.0,0) -- (1.0,0) node[right] {\small $x_1$};
  \draw[->, gray!60] (0,-1.0) -- (0,1.0) node[above] {\small $x_2$};

  \foreach \r/\op in {0.07/1.0, 0.14/0.7, 0.21/0.45, 0.28/0.25} {
    \draw[blue!70, thin, opacity=\op] (\muPx,\muPy) circle (\r);
  }
  \foreach \r/\op in {0.07/1.0, 0.14/0.7, 0.21/0.45, 0.28/0.25} {
    \draw[red!70, thin, opacity=\op] (\muMx,\muMy) circle (\r);
  }
  \foreach \r/\op in {0.07/1.0, 0.14/0.7, 0.21/0.45, 0.28/0.25} {
    \draw[orange!90!black, thin, dashed, opacity=\op] (\muHPx,\muHPy) circle (\r);
    \draw[orange!90!black, thin, dashed, opacity=\op] (\muHMx,\muHMy) circle (\r);
  }

  \filldraw[blue] (\muPx,\muPy) circle (0.02) node[above right] {\small $rv$};
  \filldraw[red] (\muMx,\muMy) circle (0.02) node[below left] {\small $-rv$};
  \filldraw[orange!90!black] (\muHPx,\muHPy) circle (0.02) node[above right] {\small $hv$};
  \filldraw[orange!90!black] (\muHMx,\muHMy) circle (0.02) node[below left] {\small $-hv$};

  \node[align=left, font=\scriptsize] at (1,-0.62) {
    \textcolor{blue}{$\mathcal{D}_+ = \mathcal{N}(rv, I_2)$} \\
    \textcolor{red}{$\mathcal{D}_- = \mathcal{N}(-rv, I_2)$} \\
    \textcolor{orange!90!black}{$\mathcal{D}_\star = \tfrac12\mathcal{N}(hv,I_2) + \tfrac12\mathcal{N}(-hv,I_2)$}
  };

\end{tikzpicture}
    \caption{\centering
        Illustration of constructed distributions for $d=2$; here, we denote $v = v_2 = (\nfrac{1}{\sqrt{2}}, \nfrac{1}{\sqrt{2}})$.
    }
    \label{fig:construction}
\end{figure}

Our constructed distributions are visualized in \cref{fig:construction}.
Our goal will be to design an $\eps$-admissible kernel that makes $\cN(\theta v_d, I_d)$ appear like $\cD_\star$ under \emph{uniform masking} (\cref{def:uniformMasking}).
For this, consider the following preliminary missingness mechanism: pick $t \in \pm h$ uniformly at random, and then, make $\cN(\theta v_d, I_d)$ appear as $\cN(t v_d, I_d)$ under uniform masking.
To achieve the latter, we use the intuition provided by our previous discussion; concretely, reveal each coordinate $i \in [d]$ of $X \sim \cN(\theta v_d, I_d)$ with probability
\begin{equation*}
    p_{t,i}(X) \coloneq \min\inbrace{
        1,\; 
        \frac{1}{2} \cdot \frac{
            \phi(X_i - \frac{t}{\sqrt{d}})
        }{
            \phi(X_i - \frac{\theta}{\sqrt{d}})
        }
    } \;.
\end{equation*}
Indeed, when $t = \theta$, the above probability equals $1/2$, so we exactly obtain uniform masking. When $t \neq \theta$, then the above masking scheme does not exactly replicate independent $1/2$-masking of $\cN(t v_d, I_d)$, however we show that it does not differ significantly either (\cref{lem:oneCoordinateTV}). In \cref{subsec:preliminaryKernel}, we show that this preliminary mechanism we just defined indeed achieves our objective (\cref{lem:tvDistanceBoundAux}). 
However, it is not guaranteed that this mechanism can actually arise from an $\eps$-admissible masking kernel. Hence, in \cref{subsec:admissibility,subsec:bound}, we show how to modify this missingness mechanism so that it becomes $\eps$-admissible, obtaining the following key lemma.

\begin{lemma} \label{lem:tvDistanceBoundAux}
    Adopt the notation of \cref{lem:tvDistanceBound}. For any $0 < r \leq \eps / 32$, set $h \coloneq 2r / \sqrt{\eps}$ and let $\cR_\star$ be the distribution over $\R_\star^d$ obtained by applying uniform masking to \cref{eq:cleanMixture}. Then, there exist some $\eps$-admissible kernels $K_+, K_-$, such that
    \[
        \tv(\cR_\pm, \cR_\star)
        \leq 2 \exp\inparen{
            - \frac{c d \eps^2}{r^2}
        } \;,
    \]
    where $c > 0$ is some universal constant. Moreover, the MCAR component of both $K_+, K_-$ is uniform masking.
\end{lemma}

\Cref{lem:tvDistanceBound} then follows directly from \cref{lem:tvDistanceBoundAux} via the triangle inequality, and from there \cref{thm:meanEstimationLB} follows via Le Cam's two point method, as discussed.
We note that the construction of \cref{lem:tvDistanceBound} positions the two Gaussians $O(\eps)$ apart; this is necessary, since the power of the MNAR component diminishes as $\eps \to 0$, and so the Gaussians need to be closer together in order to make them hard to distinguish.
On the other hand, when $\eps$ is at least a constant, we show in \cref{subsec:largeContamination} that the above construction can be extended to Gaussians that are $\sqrt{d}$ apart, and this allows us to show our large-contamination lower bound in \cref{lem:largeContaminationLB} (see \cref{remark:constructions} for further discussion).

\subsubsection{Sub-Gaussian Linear Regression\texorpdfstring{ (\cref{sec:regressionLB})}{}}
For our linear regression lower bound (\cref{thm:regressionLB}), our construction builds upon the one we described above for Gaussian mean estimation.
Throughout this discussion, it will be notationally convenient to set $m \coloneq d - 1$ and $v_m \coloneq \1 / \sqrt{m} \in \R^m$, and index the coordinates of a feature vector $X \in \R^d$ as $X_0, X_1, \ldots, X_m$.
As before, we let $r > 0$ be a separation parameter, and fix some $t \in \inbrace{-r, r}$; for each such $t$, we will construct one observed distribution over $(X, Y)$, such that the two distributions are exponentially close, yet their corresponding parameter vectors $\beta^r, \beta^{-r}$ are $\Theta(r)$ apart.
For simplicity, we will have $\beta^r, \beta^{-r}$ differ only in a single coordinate, and in particular we define
\[
    \beta^t \coloneq a (-t, v_m) \;,
\]
for some coefficient $a$ to be defined. Also, we will use Gaussian noise $Z \sim \cN(0, \tau^2/4)$, so that $\norm{Z}_{\psi_2} \leq \tau$.

For each $t \in \inbrace{-r, r}$, our construction is defined by (the push-forward law of) a feature vector $X^t \in \R^d$ and the parameter vector $\beta^t \in \R^d$. 
The key ideas behind our construction are: (i) we want to re-use our $\eps$-admissible kernel from \cref{lem:tvDistanceBound} to mask $X^t$, so it should have Gaussian structure, and (ii) since we cannot mask the response $Y^t$, we want it to have the same distribution for both $t \in \inbrace{-r, r}$, so that our two constructed instances cannot be distinguished just by looking at the response.
In general, these two ideas do not suffice to give a complete construction, as they do not guarantee that the joint laws $(X^r, Y^r)$ and $(X^{-r}, Y^{-r})$ are close.
For instance, one might consider letting all coordinates of $X^t$ be independent, so that $X^t_0 \sim \cN(t, 1)$ and $X^t_i \sim \cN(0, 1)$ for $i \in [m]$, and applying the masking kernels from \cref{lem:tvDistanceBound} on the features.
This indeed makes the observed marginals of $X^r$ and $X^{-r}$ appear close, and further makes $Y^r$ and $Y^{-r}$ have identical distributions, but the joint statistic $\Exp\insquare{X_0 Y \given X_0 \neq \star} = - a t \Exp\insquare{X_0^2 \given X_0 \neq \star}$ reveals the sign of $t$.

To overcome this issue, we require one further insight. Specifically, instead of simply making the observed marginals of $X^r$ and $X^{-r}$ appear close, we should design a masking kernel that conceals the \emph{residual information} that $X^r$ and $X^{-r}$ contain, after subtracting the information contained in $Y$.
To make matters concrete, we now describe the construction used in our proofs. Define the independent random variables $U \sim \unif[-\sqrt{3}, \sqrt{3}]$ and $H \sim \cN(0, \Sigma)$, and let
\[
    X_0 \coloneq U \;,\qquad
    X^t_{1:m} \coloneq t U v_m + H \;,
\]
where $\Sigma \in \R^{m \times m}_{\succeq 0}$ will be determined later, and the support of $U$ is chosen to achieve the normalization $\Exp U^2 = 1$. Under these choices, we have
\[
    Y = \inangle{\beta^t, X^t} + Z
    = a \inangle{H, v_m} + Z \;.
\]
Hence, the response $Y^t$ indeed has the same distribution for both choices of $t \in \inbrace{-r, r}$. To pick the parameters $a$ and $\Sigma$, note that $X^t_{1:m}$ has Gaussian law conditioned on $X_0 = U$ and $Y$, and in particular
\begin{equation} \label{eq:regressionConditionalDistribution}
    (X^t_{1:m} \mid U, Y) \sim \cN\inparen{
        t U v_m + \Exp\insquare{H \given Y},
        \cov(H \mid Y)
    } \;.
\end{equation}
This observation leads us to the following strategy: first, select $\Sigma$ and $a$ so that $\cov(H \mid Y) = I_m$. This would imply that $(X^t_{1:m} - \Exp[H \mid Y] \mid U, Y) \sim \cN(t U v_m, I_m)$.
Crucially, this distribution is independent of $Y$, hence $X^t_{1:m} - \Exp[H \mid Y]$ is exactly the residual information we wish to conceal -- indeed, the distributions of $X_{1:m}$ and $Y$ are only connected via $H$, and due to Gaussianity $\Exp[H \mid Y]$ is exactly the information about $Y$ contained in $X_{1:m}$. Moreover, the distribution $\cN(t U v_m, I_m)$ is precisely of the form required to apply \cref{lem:tvDistanceBound}. 
Hence, to mask $X^t_{1:m}$ given $(X_0, X^t_{1:m}, Y)$, we can use the kernel $K$ of \cref{lem:tvDistanceBound} for the distribution $\cN(t X_0 v_m, I_m)$, and mask $X^t_{1:m}$ in the same way that $K$ would mask $X^t_{1:m} - \Exp[H \mid Y]$.
To achieve $\cov(H \mid Y) = I_m$, explicitly computing $\cov(H \mid Y)$ motivates the choices %
\[
    \Sigma = I_m + v_m v_m^\top \qquadand
    a = \tau / (2 \sqrt{2}) \;.
\]
Indeed, a direct computation shows $\var(Y) = a^2 v_m^\top \Sigma v_m + \tau^2 / 4 = \tau^2 / 2$ and $\cov(H, Y) = a \Sigma v_m = (\tau / \sqrt{2}) v_m$ for these choices, and the Schur complement formula then gives
\begin{equation} \label{eq:regressionConditionalCovariance}
    \cov(H \mid Y) = \cov(H) - \frac{
        \cov(H, Y) \cov(H, Y)^\top
    }{
        \var(Y)
    }
    = (I_m + v_m v_m^\top) - \frac{
        (\tau v_m / \sqrt{2}) (\tau v_m / \sqrt{2})^\top
    }{
        \tau^2 / 2
    }
    = I_m \;.
\end{equation}
Having picked $a$ and $\Sigma$, we have completed the description of $X^t$ and $\beta^t$. 
Moreover, the conditional mean formula for the jointly Gaussian random variables $(H, Y)$ gives
\begin{equation} \label{eq:regressionConditionalExpectation}
    \Exp[H \mid Y]
    = \frac{
        \cov(H, Y)
    }{
        \var(Y)
    } Y
    = \frac{\sqrt{2} Y}{\tau} v_m \;,
\end{equation}
so this also completes our previous description of the masking kernel (for coordinate $X_0$, we can simply mask it uniformly, since it contains no information about $Y$). All that remains now is to combine these steps of our construction and formalize the proof of our lower bound, which we do in \cref{sec:regressionLB}.

\subsection{Algorithm Design}
We now turn our attention to the upper bounds we establish for our two settings. An equivalent way of writing a partially masked observation that will be notationally convenient is the following: conditioned on $X \in \R^d$, draw $S \sim K(\cdot \mid X)$ and set $M \coloneq \ind_S \in \inbrace{0, 1}^d$ to be the indicator vector of $S$. We observe $(M, M \odot X)$, where $\odot$ denotes element-wise multiplication.

A simple observation that follows directly from the definition of our $\eps$-realizable model is the following. Let $\cD_{\mathrm{MCAR}}$ be the distribution of $M \odot X$ when $M$ is drawn from the MCAR component of $K(\cdot \mid X)$ (hence, independently of $X$), and let $\cD_{\mathrm{MNAR}}$ be the distribution of $M \odot X$ when, conditionally on $X$, $M$ is drawn from the MNAR component of $K(\cdot \mid X)$.
Then, under the full kernel $K(\cdot \mid X)$,
\[
    M \odot X \sim (1 - \eps)\, \cD_{\mathrm{MCAR}} + \eps\, \cD_{\mathrm{MNAR}} \;.
\]
In other words, we can view the observation $M \odot X$ as being drawn from a \emph{Huber mixture with $\eps$-contamination}, where the clean component corresponds to MCAR masking and the contaminating component to the MNAR masking.

The reason why this viewpoint is useful is that, when observations $M \odot X$ are drawn under the MCAR masking only, we can construct useful estimators for the statistics of the (clean) distribution of $X$ from these observations, and show that they satisfy desirable guarantees.
Of course, these guarantees break down under the full $\eps$-realizable masking; however, in that case, our estimators can be viewed as coming from a Huber mixture with $\eps$-contamination, where under the clean component of the mixture they still satisfy our desired properties.
Therefore, we can pass independent copies of our initial estimators to black-box algorithms from the literature of \emph{robust statistics} \cite{diakonikolas2023algorithmic}, in order to obtain improved estimators that approximately satisfy our required guarantees, even under the full $\eps$-realizable masking.
In particular, we require black-box access to the following two algorithms, whose existence is guaranteed by \cref{fact:robustCovariance,fact:robustGaussian}.
\begin{itemize}
    \item Algorithm $\cA_{\mathrm{cov}}$, which draws samples from an $\eps$-contaminated distribution with bounded covariance $\preceq \sigma^2 I_d$ and returns an estimate of its mean with error $O(\sigma \sqrt{\eps})$, and
    \item Algorithm $\cA_{\mathrm{Gauss}}$, which draws samples from an $\eps$-contaminated, identity-covariance Gaussian and returns an estimate of its mean with error $O(\eps)$.
\end{itemize}

All our algorithms rely on this approach, and we will now describe their function and which statistics they need to robustly estimate.
Throughout, we will denote by $q_j$ the probability that the MCAR component of our masking kernel reveals coordinate $j \in [d]$, and let $Q \coloneq \diag(q)$.
For simplicity of exposition, we will assume that $\min_j q_j \geq \Omega(1)$ and that $Q$ is known; our actual algorithms estimate $Q$ from samples and have a dependence on the inverse of the minimum revelation probability.

\subsubsection{Gaussian Mean Estimation\texorpdfstring{ (\cref{sec:meanEstimationUB})}{}}
For Gaussian mean estimation (\cref{thm:meanEstimationUB}), we give an algorithm that achieves error $O(\eps)$ under $\eps$-realizable contamination.
To describe the algorithm, consider estimating the mean of the Gaussian $\cN(\mu, I_d)$ observed under an $\eps$-admissible masking kernel; extending to known, arbitrary covariance $\Sigma$ is straightforward (see \cref{lem:normalization}).
To obtain an $O(\eps)$-estimate of the true mean $\mu$, we would like to use $\cA_{\mathrm{Gauss}}$ on samples from our distribution; of course, the issue is that we do not observe any complete samples.
However, if we were somehow able to obtain some ``good enough'' initial approximation $\tmu$, then our main idea is to rely on the identity-covariance Gaussian structure of our data and \emph{impute} the missing coordinates of our samples from independent draws from $\cN(\tmu, I_d)$.
Concretely, we could draw sufficiently many masked samples $(M, M \odot X)$ and replace each with an imputed sample
\[
    \tX \coloneq \tmu + M \odot (X - \tmu) + (1 - M) \odot G \;,\qquad
    G \sim \cN(0, I_d)
\]
where $G$ is drawn independently. Then, we could pass this imputed dataset to $\cA_{\mathrm{Gauss}}$ and return its output.
This strategy of imputing the missing coordinates around a current estimate, and then running a robust mean estimator for complete data, follows \citet{hu2021robust}; we compare our algorithm and guarantees with theirs in \cref{subsec:relatedWorks}.

At first glance, there does not seem to be any guarantee that the output of $\cA_{\mathrm{Gauss}}$ will have any relation to our target $\mu$; however, our key observation is that the distribution of $\tX$ defined above has structure that we can exploit. In particular, by examining the density function of the distribution of $\tX$, we can show the following.

\begin{lemma}[see \cref{lem:completion,cor:completedHuber}]
    With the above notation, let $\nu \coloneq \tmu + Q (\mu - \tmu)$. Then, there exists some distribution $B$ on $\R^d$ such that
    \[
        \tX \sim (1 - \rho) \cN(\nu, I_d) + \rho B \;
    \]
    where
    \[
        \rho \leq \eps + \frac{1}{2} \norm{
            \mu - \tmu
        }_2^2 \;.
    \]
\end{lemma}

In other words, our imputed dataset can be viewed as being drawn from a $\rho$-contaminated Huber mixture whose clean component \emph{remains} a Gaussian distribution, with shifted mean $\nu = \tmu + Q(\mu - \tmu)$.
Note that, if we knew $\nu$ exactly, then we could simply compute $\tmu + Q^{-1}(\nu - \tmu)$ to precisely recover $\mu$.
Instead, by running $\cA_{\mathrm{Gauss}}$ on a sufficiently large imputed dataset, we can obtain an estimate $\hnu$ such that $\norm{\hnu - \nu}_2 \leq O(\rho)$, and use it to compute the final estimate $\tmu + Q^{-1}(\hnu - \tmu)$.
This is where the quality of our initial approximation $\tmu$ comes into play; to ensure that our final estimate achieves $O(\eps)$ error, we need to ensure that $\norm{\tmu - \mu}_2 \leq O(\sqrt\eps)$, since this controls the error $\rho$ we incur when we estimate $\nu$.

Hence, we have reduced the problem of estimating $\mu$ to finding an initial estimate $\tmu$ that satisfies the above error bound.
To find such an estimate, we will begin from a rough warm-start center $\hmu^{(0)}$ and iteratively refine it to approach $\mu$.
Concretely, our initial warm-start is obtained by drawing sufficiently many samples and taking the median of the revealed values in each coordinate.
A straightforward robustness analysis shows that this median warm-start satisfies $\norm{\hmu^{(0)} - \mu}_\infty \leq 1$ (\cref{lem:initialization}), however in the worst case $\norm{\hmu^{(0)} - \mu}_2 \asymp \sqrt{d}$, so we cannot directly use $\hmu^{(0)}$.

To improve upon this warm-start, we rely on the following key intuition: given an estimate $\hmu$ of $\mu$ with $\norm{\hmu - \mu}_2 \leq R$, we can view the distribution of $M \odot (X - \hmu)$ as a Huber mixture with $\eps$-contamination, where, under the clean component, $M$ follows the MCAR law.
It is straightforward to see that this component has mean $m = Q (\mu - \hmu)$ and covariance $\precsim (1 + R)^2 \cdot I_d$.
Similarly to before, if we could actually recover $m$, we would simply output $\hmu + Q^{-1} m$ to exactly obtain $\mu$, but instead we must run $\cA_{\mathrm{cov}}$ on samples from this mixture to obtain an estimate $\hm$ such that $\norm{m - \hm}_2 \lesssim (1 + R) \sqrt{\eps}$.
Computing $\hmu' \coloneq \hmu + Q^{-1} \hm$ then gives
\begin{equation*}
    \mu - \hmu' 
    = Q^{-1} (m - \hm)
    \qquad\Rightarrow\qquad
    \norm{\mu - \hmu'}_2
    \lesssim \sqrt{\eps} \norm{\mu - \hmu}_2 + \sqrt{\eps} \;.
\end{equation*}
In other words, even though we cannot directly recover $\mu$, the above procedure still improves the distance to the true mean, and importantly, iterating this procedure reduces the distance at an \emph{exponential} rate, up to reaching distance $O(\sqrt\eps)$, as desired. 

To summarize, our algorithm starts by computing a coordinate-wise median warm start, then iteratively refines it by running $\cA_{\mathrm{cov}}$, until it obtains an estimate $\tmu$ that is at most $O(\sqrt\eps)$ away from the true mean $\mu$.
We remark that, up to this point, no properties of Gaussianity are used, and the algorithm can be used to estimate the mean of any bounded-covariance distribution under $\eps$-admissible masking, up to accuracy $O(\sqrt\eps)$; this has already been established by \citet{hu2021robust} and \citet*{ma2024estimation}, see the discussion in \cref{subsec:relatedWorks}.
To reach accuracy $O(\eps)$ in the Gaussian case, we draw sufficiently many fresh masked samples and impute the missing values by independent draws from $\cN(\tmu, I_d)$, before passing these samples to $\cA_{\mathrm{Gauss}}$.
For this last part, we rely on the observation that our imputed dataset can be viewed as coming from a Huber-contaminated Gaussian, whose mean $\nu$ we can use to move from our current estimate $\tmu$ towards the true mean $\mu$.
The quality of the approximation $\hnu$ we obtain by calling $\cA_{\mathrm{Gauss}}$ depends on the quality of our initial estimate $\tmu$, which is why we needed to ensure $\norm{\tmu - \mu}_2 \lesssim \sqrt\eps$ in the first place.

An informal description of the resulting algorithm is given in \cref{alg:meanEstimationInformal}.

\begin{informalalgorithm}[h]
    \caption{Gaussian mean estimation (see \cref{alg:meanEstimation})} \label{alg:meanEstimationInformal}
    \DontPrintSemicolon
    \SetCommentSty{emph}
    \KwIn{Contamination bound $\eps$, revelation probabilities $Q = \diag(q)$, sample access to masked observations $(M, M \odot X)$ with $X \sim \cN(\mu, I_d)$}
    \KwOut{Estimate $\hmu \in \R^d$ such that $\norm{\hmu - \mu}_2 \leq O(\eps)$}
    \BlankLine
    \tcp{Phase 1: Warm start}
    Draw samples and, for $j \in [d]$, set $\hmu^{(0)}_j$ to the median of the revealed values of the $j$-th coordinate\;
    \BlankLine
    \tcp{Phase 2: Refinement}
    \For{$k = 0, \ldots, T - 1$, where $T = O(\log(d / \eps))$}{
        Draw fresh samples and run $\cA_{\mathrm{cov}}$ on $\inbrace{M^{(i)} \odot (X^{(i)} - \hmu^{(k)})}_i$ to obtain $\hm \approx Q (\mu - \hmu^{(k)})$\;
        Update $\hmu^{(k + 1)} \coloneq \hmu^{(k)} + Q^{-1} \hm$\;
    }
    Set $\tmu \coloneq \hmu^{(T)}$, which satisfies $\norm{\tmu - \mu}_2 \leq O(\sqrt\eps)$\;
    \BlankLine
    \tcp{Phase 3: Gaussian completion}
    Draw fresh samples and impute their missing coordinates as 
    \[
        \tX^{(i)} \coloneq \tmu + M^{(i)} \odot (X^{(i)} - \tmu) + (1 - M^{(i)}) \odot G^{(i)} \;,
    \]
    where $G^{(i)} \sim \cN(0, I_d)$ independently\;
    Run $\cA_{\mathrm{Gauss}}$ on $\inbrace{\tX^{(i)}}_i$ to obtain $\hnu \approx \tmu + Q (\mu - \tmu)$\;
    \Return{$\hmu \coloneq \tmu + Q^{-1} (\hnu - \tmu)$}\;
\end{informalalgorithm}

\subsubsection{Sub-Gaussian Linear Regression}
For linear regression, we give two algorithms for estimating the parameter vector $\beta$: one achieves error $O(\sqrt{\eps})$ under polynomial time (\cref{thm:regressionUB}) and the other achieves error $O(\eps \log (e / \eps))$ using polynomially many samples but exponential time (\cref{thm:polySampleRegressionUB}).
We will describe both of them in this section. Throughout, for simplicity of exposition, we treat all parameters $\lambda, \sigma, \tau, B$ of the linear regression model in \cref{eq:featureDistributionAssumptions,eq:responseDistributionAssumptions} as constants; our actual theorem statements explicitly give the dependence on all parameters.
Recall also that, for our regression upper bounds, we require that the MCAR component of the missingness mechanism reveal each coordinate $j \in [d]$ with probability $q_j$ independently of the others, and moreover, for this discussion, we assume that all $q_j$ are known and $\min_j q_j$ is at least a constant.

\paragraph{Polynomial-Time Algorithm (\cref{sec:regressionUB}).}
Our starting point is the work of \cite{loh2011high}. They considered the same problem of regression when feature coordinates are missing independently, without the MNAR $\eps$-contamination.
Given full observations, the standard approach to estimate $\beta$ would be to minimize the population mean squared error loss,
\[
    \cL(w) \coloneq \frac{1}{2} \Exp\insquare{
        (Y - \inangle{w, X})^2
    } \;,
\]
whose gradient is given by
\[
    \nabla\cL(w) = \Sigma(w - \beta) \;,
\]
where we denote $\Sigma \coloneq \Exp X X^\top$. With full observations, one can estimate $\Sigma$ and $\Sigma \beta = \Exp{XY}$ from samples to obtain unbiased estimates of $\nabla\cL(w)$ and run Projected Stochastic Gradient Descent (PSGD) to minimize $\cL$. Since $\cL$ is strongly convex and minimized at $\beta$, this would indeed recover the true parameter.
Of course, with masked samples, we cannot directly estimate the gradient $\nabla\cL$. \cite{loh2011high} propose a simple method for obtaining an unbiased estimator even in this setting, which we now describe. Below, we let $V \coloneq M \odot X$ and denote an observation from the regression model as $O \coloneq (M, V, Y)$.
For weights $\omega \in (0, \infty)^d$, let $A_\omega(O) \in \R^{d \times d}$ and $b_\omega(O) \in \R^d$ be defined as
\begin{equation*}
    A_\omega(O)_{jk} \coloneq \begin{cases}
        \omega_j\omega_k V_jV_k, & j \neq k, \\
        \omega_j V_j^2, & j = k,
    \end{cases} \;,\qquad
    b_\omega(O)_j \coloneq \omega_j YV_j \;.
\end{equation*}
\cite{loh2011high} propose using the following gradient estimator for $\nabla \cL$.
\begin{equation*}
    h_\omega(O;w) \coloneq A_\omega(O)w - b_\omega(O) \;.
\end{equation*}
To justify this choice, note that, if the masking variable $M \in \inbrace{0, 1}^d$ is independent of $(X, Y)$ and has independent coordinates with $\Exp M_j = q_j$, then
\begin{equation*}
    \Exp[V_jV_k] = q_jq_k\Sigma_{jk} \quad (j \neq k) \;, \qquad
    \Exp V_j^2 = q_j\Sigma_{jj} \;, \qquad
    \Exp[YV_j] = q_j(\Sigma\beta)_j \;.
\end{equation*}
Consequently, the weights $\omega_j = 1 / q_j$ give $\Exp[A_\omega(O)] = \Sigma$ and $\Exp[b_\omega(O)] = \Sigma \beta$, and thus $h_\omega(O;w)$ is an unbiased estimator of $\nabla \cL(w)$. Moreover, we can show that this estimator has bounded variance (\cref{lem:regressionScores}). Hence, when the samples are viewed under coordinate-wise independent MCAR masking only, we can indeed use $h_\omega(O;w)$ and run PSGD to recover $\beta$.

To adapt this approach to the $\eps$-realizable setting, we again rely on the Huber viewpoint. Specifically, if we compute $h_\omega(O; w)$ with weights $\omega_j = 1 / q_j$ and masked samples drawn from our $\eps$-realizable model, then we can view the distribution of $h_\omega(O; w)$ as a Huber model with $\eps$-contamination, whose clean component corresponds to MCAR masking. That is, under this clean component, $\Exp[h_\omega(O;w)] = \nabla \cL(w)$ as we established above.
Hence, to approximate $\Exp[h_\omega(O;w)]$, we can compute $h_\omega(O; w)$ sufficiently many times using independent observations, and pass these values to $\cA_{\mathrm{cov}}$.
This yields an estimator of $\nabla \cL$ with bias at most $O(\sqrt\eps)$, and standard analysis then shows that running PSGD with this estimator converges to a point at most $O(\sqrt\eps)$ away from the true parameter $\beta$, thus establishing our result. 
We note that the approach of running gradient descent with robustly estimated gradients is standard in robust statistics; see, \eg, \cite{prasad2020robust,diakonikolas2019sever}.

The resulting procedure is summarized in \cref{alg:regressionInformal}.

\begin{informalalgorithm}[h]
    \caption{Polynomial-time linear regression (see \cref{alg:regression})} \label{alg:regressionInformal}
    \DontPrintSemicolon
    \SetCommentSty{emph}
    \KwIn{Contamination bound $\eps$, revelation probabilities $q_1, \ldots, q_d$, sample access to observations $O = (M, M \odot X, Y)$}
    \KwOut{Estimate $\hbeta \in \R^d$ such that $\lVert \hbeta - \beta \rVert_2 \leq O(\sqrt\eps)$}
    \BlankLine
    Set $\omega_j \coloneq 1 / q_j$ for $j \in [d]$, and $\beta^{(0)} \coloneq 0$\;
    \For{$k = 0, \ldots, T - 1$, where $T = O(\log(1 / \eps))$}{
        Draw fresh observations $\inbrace{O^{(i)}}_i$ and compute the gradient estimates
        \[
            h_\omega(O^{(i)}; \beta^{(k)}) = A_\omega(O^{(i)}) \beta^{(k)} - b_\omega(O^{(i)})
        \] \;
        \vspace{-15pt}
        Run $\cA_{\mathrm{cov}}$ on $\inbrace{h_\omega(O^{(i)}; \beta^{(k)})}_i$ to obtain $\hat g_k \approx \nabla \cL(\beta^{(k)})$\;
        Update $\beta^{(k + 1)} \coloneq \Pi_B\inparen{\beta^{(k)} - \hat g_k / \sigma^2}$, where $\Pi_B$ is the projection onto the $L_2$ ball of radius $B$\;
    }
    \Return{$\hbeta \coloneq \beta^{(T)}$}\;
\end{informalalgorithm}

\paragraph{Polynomial-Sample, Exponential-Time Algorithm (\cref{sec:polySampleRegressionUB}).}
Instead of running PSGD on the population mean squared error loss $\cL$, one might consider directly minimizing it. Indeed, one might first estimate $\hSigma \approx \Sigma$ and $\hb \approx \Sigma \beta$, and then set $\hbeta = \hSigma^{-1} \hb$. By the expression for the gradient, this would give $\nabla \cL(\hbeta) \approx 0$, and since $\cL$ is strongly convex, this would imply $\hbeta \approx \beta$.
To obtain these estimates in the $\eps$-realizable model, since $\Exp[A_\omega(O)] = \Sigma$ and $\Exp[b_\omega(O)] = \Sigma \beta$, we could simply run $\cA_{\mathrm{cov}}$ on independent copies of $A_\omega(O)$ and $b_\omega(O)$ by vectorizing $A_\omega(O)$; however, for general sub-Gaussian $X$, the variance of the vectorized $A_\omega(O)$ might depend on the dimension $d$, and this would translate to dimension-dependent bias when estimating $\Sigma$ via $\cA_{\mathrm{cov}}$.
This is the reason why, in the previous section, we opted to instead robustly estimate the gradient, which we could do with bias $O(\sqrt\eps)$, and this allowed us to estimate $\beta$ up to the scale of that bias.

To go below this scale, we will in fact return to the idea of directly estimating $\hSigma \approx \Sigma$ and $\hb \approx \Sigma \beta$. However, instead of treating $\Sigma$ as an element of $\R^{d^2}$ (and $\Sigma \beta$ as an element of $\R^d$), we consider projecting $\Sigma$ and $\Sigma \beta$ on a one-dimensional subspace, robustly estimating these parameters on that subspace only, and repeating for sufficiently many such subspaces.
Concretely, we construct an (exponential-size) net $\cU$ over the unit sphere, and for each $u \in \cU$, we estimate $\inangle{\Sigma u, u}$ and $\inangle{\Sigma \beta, u}$ by drawing sufficiently many observations $A_\omega(O)$ and $b_\omega(O)$ and robustly estimating $\inangle{A_\omega(O) u, u}$ and $\inangle{b_\omega(O), u}$.
As before, we rely on the Huber viewpoint, which tells us that $\inangle{A_\omega(O) u, u}$ and $\inangle{b_\omega(O), u}$ are drawn from $\eps$-contaminated mixtures, whose clean components correspond to MCAR masking, under which our estimators have the desired expectations $\Exp \inangle{A_\omega(O) u, u} = \inangle{\Sigma u, u}$ and $\Exp \inangle{b_\omega(O), u} = \inangle{\Sigma \beta, u}$.

However, here we additionally take advantage of the fact that, in one dimension, for a sufficiently concentrated distribution, a simple clipped-mean estimator achieves error $O(\eps \log (e / \eps))$, greatly improving over the previous $O(\sqrt\eps)$.
Hence, we can obtain estimates $\hSigma_u$ and $\hb_u$ of $\inangle{\Sigma u, u}$ and $\inangle{\Sigma \beta, u}$ with bias at most $O(\eps \log (e / \eps))$, for all $u \in \cU$.
Then, we compute a single matrix $\hSigma$ and vector $\hb$ that (approximately) fit all those estimates simultaneously; this is done by solving a system of linear inequalities of the form $\abs{u^\top \hSigma u - \hSigma_u} \leq r_\Sigma$ and $\abs{\inangle{u, \hb} - \hb_u} \leq r_b$ for every $u \in \cU$.
As long as our net $\cU$ is sufficiently fine, our solutions will satisfy $\hSigma \approx \Sigma$ and $\hb \approx \Sigma \beta$, and our final output $\hbeta = \hSigma^{-1} \hb$ will have the desired $O(\eps \log (e / \eps))$ bias.
We note that this technique of reducing high-dimensional robust estimation to one-dimensional estimates along the directions of a net is standard; see, \eg, \cite{prasad2020univariate}.

\section{Preliminaries and Notation} \label{sec:prelims}

\subsection{Realizable Contamination}
It will be useful to give a name to the following masking kernel, which, in a sense, is the simplest MCAR mechanism one might consider.
\begin{definition}[Uniform Masking] \label{def:uniformMasking}
    We say that a distribution $\pi$ over $2^{[d]}$ is a \emph{uniform masking} if $\pi(S) = 2^{-d}$ for all $S \subseteq [d]$, \ie, $\pi$ picks each coordinate of $[d]$ with probability $1/2$ independently of the other coordinates.
\end{definition}
In our lower bound constructions, it will be convenient to use the following equivalent characterization of an $\eps$-admissible kernel, which states that establishing admissibility is equivalent to establishing a pointwise lower bound on the kernel.

\begin{lemma} \label{lem:floor}
    Fix $\eps \in (0, 1]$ and a distribution $\pi$ on $2^{[d]}$.
    A kernel $K$ satisfies \cref{eq:admissible} for some $\eta$ if and only if $K(S \mid x) \geq (1 - \eps) \pi(S)$ for all $S \subseteq [d]$ and $x \in \R^d$.
\end{lemma}
\begin{proof}
    If \cref{eq:admissible} holds, the floor follows from $\eta \geq 0$.
    Conversely, given the floor, set $\eta(S \mid x) \coloneq \inparen{K(S \mid x) - (1 - \eps) \pi(S)}/\eps$.
    It is non-negative by assumption, and $\sum_S \eta(S \mid x) = \inparen{1 - (1 - \eps)}/\eps = 1$, so $\eta(\cdot \mid x)$ is a probability distribution and \cref{eq:admissible} holds.
\end{proof}

An interesting consequence of \cref{lem:floor} is that, given an $\eps$-admissible kernel $K(\cdot \mid X)$, there may be multiple ways to decompose it into an MCAR and an MNAR component. 
For instance, take $d = 1$ and $\eps \in (0, 1/2]$, so the only masks are ``hide'' ($S = \emptyset$) and ``reveal'' ($S = \inbrace{1}$). Let $K(\emptyset \mid x) = K(\inbrace{1} \mid x) = 1/2$ for all $x \in \R$, and for $q \in [0, 1]$ let $\pi_q \in \Delta(\inbrace{\emptyset, \inbrace{1}})$ be the MCAR masking such that $\pi_q(\inbrace{1}) = q$ and $\pi_q(\emptyset) = 1-q$. 
One possible decomposition is that $K(S \mid x) = \pi_{\frac{1}{2}}(S)$ for $S \in \inbrace{\emptyset, \inbrace{1}}$; hence, the MNAR component coincides with the MCAR. 
Another possibility is that $K(S \mid x) = (1-\eps)\, \pi_{\frac{1}{2(1-\eps)}}(S) + \eps\, \eta(S \mid x)$, where the MNAR component always masks the output, \ie, $\eta(\emptyset \mid x) = 1$ for all $x \in \R$. 
A third decomposition is $K(S \mid x) = (1-\eps)\, \pi_{\frac{1-2\eps}{2(1-\eps)}}(S) + \eps\, \eta(S \mid x)$, where the MNAR component always reveals the output, \ie, $\eta(\inbrace{1} \mid x) = 1$ for all $x \in \R$.
Hence, it is in general impossible to uniquely identify the MCAR and MNAR components of an $\eps$-admissible masking kernel through observations; our results only require that the masking kernel admits such a decomposition.

Another simple fact that follows directly from the definition of $\eps$-admissibility bounds how much the MNAR component of the masking kernel can influence the probability that a particular coordinate is revealed, as we now describe.

\begin{lemma}[Pointwise band for reveal probabilities] \label{lem:revelationShift}
    Let $K$ be an $\eps$-admissible masking kernel with MCAR component $\pi \in \Delta(2^{[d]})$, and denote by $q_j$ the probability that the $j$-th coordinate is revealed under $\pi$, \ie,
    \begin{equation} \label{eq:marginalFreq}
        q_j \coloneq \sum_{S \ni j} \pi(S) \;.
    \end{equation}
    For every $j \in [d]$ and $x \in \R^d$,
    \[
        (1 - \eps) q_j
        \leq \sum_{S \ni j} K(S \mid x)
        \leq (1 - \eps) q_j + \eps \;.
    \]
    Consequently, $\Pr(j \in S) \in [(1 - \eps) q_j, (1 - \eps) q_j + \eps]$ for any clean distribution over $X \in \R^d$.
\end{lemma}
\begin{proof}
    \Cref{eq:admissible} gives $\sum_{S \ni j} K(S \mid x) = (1 - \eps) q_j + \eps \sum_{S \ni j} \eta(S \;\vert\; x)$, and $\sum_{S \ni j} \eta(S \;\vert\; x) \in [0, 1]$.
\end{proof}

As discussed in \cref{sec:overview}, for our upper bounds, we will denote a partially masked observation by $(M, M \odot X)$, where $M \in \inbrace{0, 1}^d$ is the indicator of the revealed coordinates.
The following simple lemma formalizes the Huber viewpoint we described in \cref{sec:overview}, which is used in all our algorithms.

\begin{lemma}[The Huber view] \label{lem:huber}
    Let $\cD$ be a (clean) distribution over $\R^d$, and let $K(\cdot \mid X)$ be an $\eps$-admissible masking kernel with MCAR and MNAR components $\pi(\cdot), \eta(\cdot \mid X) \in \Delta(2^{[d]})$. 
    Let $\cD_{\mathrm{MCAR}}$ be the distribution of the pair $(M, M \odot X)$ when $X \sim \cD$ and $M \sim \pi(\cdot)$ independently of $X$, and let $\cD_{\mathrm{MNAR}}$ be the distribution of $(M, M \odot X)$ when $X \sim \cD$ and $M \sim \eta(\cdot \mid X)$ conditionally on $X$. Then, under the full kernel $K(\cdot \mid X)$,
    \[
        (M, M \odot X) \sim (1 - \eps)\, \cD_{\mathrm{MCAR}} + \eps\, \cD_{\mathrm{MNAR}} \;.
    \]
    Consequently, the law of any (possibly randomized) function of $(M, M \odot X)$ admits the same decomposition. The same holds in the regression setting, where the kernel additionally depends on the always-observed response $Y$ and the observation is $(M, M \odot X, Y)$.
    Furthermore, for any coordinate $j \in [d]$, let $\cD_j$ be the $j$-th marginal of $\cD$, let $q_j > 0$ be the probability that the MCAR mechanism reveals the $j$-th coordinate as in \cref{eq:marginalFreq}, and let $r_j \coloneq \sum_{S \ni j} \Exp_{X \sim \cD}\insquare{\eta(S \given X)}$ be the same probability for the MNAR mechanism.
    Then, for some distribution $H_j$ on $\R$, the law of the $j$-th coordinate conditional on it being revealed is
    \[
        (X_j \mid M_j=1)
        \sim (1-\beta_j)\, \cD_j + \beta_j\, H_j, \qquad
        \beta_j \coloneq \frac{
            \eps r_j
        }{
            (1-\eps)q_j+\eps r_j
        } \;.
    \]
\end{lemma}
\begin{proof}
    The first claim is immediate by \cref{def:model}. For the second claim, note that, under the MNAR masking, the observed law of the $j$-th coordinate $X_j$ is the distribution $H_j$ on $\R$ which biases the clean marginal $\cD_j$ by $\sum_{S \ni j} \eta(S \mid X)$ for each $X \in \R^d$. On the other hand, the MCAR masking leaves the clean marginal $\cD_j$ unchanged. 
    By our definitions, $\Pr(M_j = 1) = (1 - \eps) q_j + \eps r_j$, where the $(1 - \eps) q_j$ component corresponds to the MCAR masking and the $\eps r_j$ component to the MNAR masking, hence the second claim follows.
\end{proof}

\subsection{Total Variation and Two-Point Lower Bounds}
For probability measures $P, Q$ on a common space, $\tv(P, Q) \coloneq \sup_A \abs{P(A) - Q(A)}$, which equals $\frac{1}{2} \int \abs{p - q}$ for densities $p, q$ with respect to any common dominating measure.
Total variation distance satisfies the following fundamental properties.

\begin{fact}[Properties of total variation; see \eg\ {\cite[Section~2.4]{tsybakov2009nonparametric}}] \label{fact:tv}
    The following hold:

    \begin{enumerate}[label={\bfseries\roman*.},nosep]
        \item (Data processing.)
            If $\cT$ is a Markov kernel, then $\tv(\cT P, \cT Q) \leq \tv(P, Q)$.
        \item (Convexity.)
            $\tv\inparen{\sum_i \lambda_i P_i, \sum_i \lambda_i Q_i} \leq \sum_i \lambda_i \tv(P_i, Q_i)$ for weights $\lambda_i \geq 0$ summing to one.
        \item (Products.)
            $\tv\inparen{\bigotimes_i P_i, \bigotimes_i Q_i} \leq \sum_i \tv(P_i, Q_i)$; in particular $\tv(P^{\otimes n}, Q^{\otimes n}) \leq n\,\tv(P, Q)$.
        \item (Coupling.)
            $\tv(P, Q) = \min_{\Gamma \in \cC(P, Q)} \Pr_{(U, V) \sim \Gamma}(U \neq V)$, where $\cC(P, Q)$ is the set of all couplings of $P$, $Q$.
    \end{enumerate}
\end{fact}

To convert TV distance bounds into sample complexity lower bounds for estimation, we will rely on Le Cam's two point method; this is a standard technique in statistical minimax theory, and we include a proof for completeness.

\begin{lemma}[Le Cam's two-point lemma] \label{lem:lecam}
    For any distributions $P_0, P_1$ and any test $\psi$ with values in $\inbrace{0, 1}$,
    $P_0(\psi = 1) + P_1(\psi = 0) \geq 1 - \tv(P_0, P_1)$.
\end{lemma}
\begin{proof}
    With $A \coloneq \inbrace{\psi = 1}$ we have $P_0(A) + P_1(A^c) = 1 - \inparen{P_1(A) - P_0(A)} \geq 1 - \tv(P_0, P_1)$.
\end{proof}

\begin{corollary}[From testing to estimation] \label{cor:estTest}
    Suppose that under $P_0$ (resp.\ $P_1$) the parameter of interest equals $\vartheta_0$ (resp.\ $\vartheta_1$) in $\R^k$, where $\norm{\vartheta_0 - \vartheta_1} \geq 2 s$.
    Then every estimator $\hat\vartheta$ satisfies
    \[
        \max_{i \in \inbrace{0, 1}} P_i\inparen{\norm{\hat\vartheta - \vartheta_i} \geq s}
        \geq \frac{1 - \tv(P_0, P_1)}{2} \;.
    \]
\end{corollary}
\begin{proof}
    Let $\psi \coloneq 0$ if $\norm{\hat\vartheta - \vartheta_0} \leq \norm{\hat\vartheta - \vartheta_1}$ and $\psi \coloneq 1$ otherwise.
    If $\norm{\hat\vartheta - \vartheta_i} < s$, the triangle inequality gives $\norm{\hat\vartheta - \vartheta_{1 - i}} \geq 2 s - \norm{\hat\vartheta - \vartheta_i} > s > \norm{\hat\vartheta - \vartheta_i}$, so $\psi = i$.
    Hence $\inbrace{\psi \neq i} \subseteq \inbrace{\norm{\hat\vartheta - \vartheta_i} \geq s}$.
    Bounding the maximum by an average and applying \cref{lem:lecam} then gives
    \begin{equation*}
        \max_{i \in \inbrace{0, 1}} P_i\inparen{\norm{\hat\vartheta - \vartheta_i} \geq s}
        \geq \max_{i \in \inbrace{0, 1}} P_i(\psi \neq i)
        \geq \frac{
            P_0(\psi \neq 0) + P_1(\psi \neq 1)
        }{
            2
        }
        \geq \frac{1 - \tv(P_0, P_1)}{2} \;.
    \end{equation*}
\end{proof}

\subsection{Useful Tools from Robust Mean Estimation}
Our upper bounds use two results from algorithmic robust statistics as black boxes, which we state here in a convenient form.

\begin{fact}[Robust mean estimation under bounded covariance; Theorem 3.2 of \cite{diakonikolas_robust_highdim_pratical_17}] \label{fact:robustCovariance}
    Let $D$ be a distribution on $\R^d$ with unknown mean vector $\mu$ and unknown covariance matrix $\Sigma \preceq \sigma^2 I_d$, where $\sigma > 0$ is a known upper bound.
    Let $\eps \in (0, \eps_0)$, where $\eps_0$ is a sufficiently small positive absolute constant, and let $B$ be an arbitrary distribution on $\R^d$.
    There exists an algorithm $\cA_{\mathrm{cov}}$ that takes as input $\eps, \sigma$, a parameter $\delta \in (0, 1)$, and $n = \wt{O}(\frac{d}{\eps} \log \frac{2}{\delta})$ \iid\ samples from the mixture $(1 - \eps) D + \eps B$, runs in $\poly(n)$ time, and outputs an estimate $\hmu \in \R^d$ such that $\norm{\hmu - \mu}_2 \leq O(\sigma \sqrt{\eps})$ with probability at least $1 - \delta$.
\end{fact}

\begin{fact}[Robust Gaussian mean estimation under Huber contamination; Theorem 1.3 of \cite{diakonikolas2023near}] \label{fact:robustGaussian}
    Let $\mu \in \R^d$ be an unknown mean vector. Let $\eps \in (0, \eps_0)$, where $\eps_0$ is a sufficiently small positive constant, and let $B$ be an arbitrary distribution on $\R^d$. 
    There is an algorithm $\cA_{\mathrm{Gauss}}$ that takes as input $\eps$, a parameter $\delta \in (0, 1)$, and $n = \wt{O}(\frac{d + \log \nfrac{1}{\delta}}{\eps^2})$ \iid\ samples from the mixture $(1 - \eps) \cN(\mu, I_d) + \eps B$, runs in $\poly(n)$ time, and outputs an estimate $\hmu \in \R^d$ such that $\norm{\hmu - \mu}_2 \leq O(\eps)$ with probability at least $1 - \delta$.
\end{fact}

The formulation in \cref{fact:robustGaussian} uses the same Huber contamination model as \cite{diakonikolas2023near}.
For \cref{fact:robustCovariance}, our formulation is somewhat different from \cite{diakonikolas_robust_highdim_pratical_17}; there, the authors consider a contamination model where first $n$ samples are drawn from $D$ and then an adversary is allowed to arbitrarily change $m$ of them, for $m \sim \mathrm{Bin}(n, \eps)$.
Our Huber model where samples are drawn from $(1 - \eps) D + \eps B$ is a special case of this adversarial model; indeed, $n$ samples from the mixture can be generated by first drawing $n$ samples from $D$ and then independently replacing each sample with a draw from $B$ with probability $\eps$. The number of replacements is then distributed exactly as $\mathrm{Bin}(n, \eps)$.
Also, the authors of \cite{diakonikolas_robust_highdim_pratical_17} give an algorithm which succeeds only with probability $9/10$; this confidence can be boosted to $1 - \delta$ by running the algorithm $O(\log \nfrac{1}{\delta})$ times with fresh samples each time, as explained in the following standard lemma.

\begin{lemma}[Boosting the confidence] \label{lem:boost}
    Let $\delta \in (0, 1)$, $v^\star \in \R^d$ and $s > 0$, and let $v_1, \dots, v_m$ be independent random vectors with $\Pr(\norm{v_i - v^\star} \leq s) \geq 9/10$ for each $i$.
    Output any $v_k$ such that $\abs{\inbrace{j : \norm{v_j - v_k} \leq 2 s}} > m/2$ (if no such index exists, arbitrarily output $v_1$).
    If $m \geq 4 \log(2/\delta)$, then $\norm{v_k - v^\star} \leq 3 s$ with probability at least $1 - \delta$.
\end{lemma}
\begin{proof}
    Let $\cG \coloneq \inbrace{i : \norm{v_i - v^\star} \leq s}$.
    By Hoeffding's inequality (\cref{fact:hoeffding}) for the independent indicators $\ind\inbrace{i \in \cG}$, whose means are at least $9/10$, we have $\Pr(\abs{\cG} > m/2) \geq 1 - \delta$.
    Condition on this event.
    By the triangle inequality, for any $k \in \cG$, it holds that $\norm{v_j - v_k} \leq 2 s$ for all $j \in \cG$, so a valid index $k$ exists.
    For any valid index $k$, its $2 s$-neighborhood contains more than $m/2$ indices and must therefore contain some element $j \in \cG$.
    Then $\norm{v_k - v^\star} \leq \norm{v_k - v_j} + \norm{v_j - v^\star} \leq 3 s$.
\end{proof}

\subsection{Useful Concentration Inequalities}
\begin{fact}[Hoeffding's inequality~\cite{hoeffding1963probability}; see also {\cite[Theorem~2.8]{boucheron2013concentration}}] \label{fact:hoeffding}
    Let $\hat\theta \coloneq \frac{1}{n} \sum_{i \in [n]} X_i$ be the average of $n$ independent random variables, such that $X_i \in [0, 1]$ a.s.\ for all $i \in [n]$, and let $\theta \coloneq \E \hat\theta$. Then, $\Pr(\abs{\hat\theta - \theta} \geq t) \leq 2 e^{-2nt^2}$.
\end{fact}

\begin{fact}[Multiplicative Chernoff bounds; see {\cite[Theorems~4.4 and~4.5]{mitzenmacher2005probability}}] \label{fact:chernoff}
    Let $N \sim \mathrm{Bin}(n, \theta)$.
    For $\lambda \in (0, 1]$, $\Pr(N \geq (1 + \lambda) n \theta) \leq e^{-\lambda^2n\theta/3}$, and for $\lambda \in (0, 1)$, $\Pr(N \leq (1 - \lambda) n \theta) \leq e^{-\lambda^2n\theta/2}$.
\end{fact}

\begin{definition}[Sub-Gaussian Random Variable] \label{def:subGaussian}
    For a random variable $X \in \R$, define its \emph{sub-Gaussian norm} as
    \[
        \norm{X}_{\psi_2} = \inf\inbrace{
            \sigma > 0 \colon 
            \Exp \exp\inparen{
                \frac{X^2}{\sigma^2}
            } \leq 2
        } \;.
    \]
    We say that $X$ is \emph{$\sigma$-sub-Gaussian} if $\norm{X}_{\psi_2} \leq \sigma$.
    Further, a random vector $X \in \R^d$ is called $\sigma$-sub-Gaussian if $\inangle{X, v}$ is $\sigma$-sub-Gaussian for any unit $v \in \R^d$.
\end{definition}

\begin{fact}[Sub-Gaussian Bounds; see Proposition 2.6.6 of \cite{vershynin2026high}] \label{fact:subGaussianBounds}
    There exist absolute constants $c, C > 0$ such that, for any random variable $X$, the following hold.
    
    \begin{enumerate}[label={\bfseries\roman*.},nosep]
        \item(Tails.) $\Pr(\abs{X} \geq t) \leq 2 \exp\inparen{-c t^2 / \norm{X}_{\psi_2}^2}$.
        \item(Moments.) $\norm{X}_{L_p} \coloneq \inparen{\Exp \abs{X}^p}^{1/p} \leq C \norm{X}_{\psi_2} \sqrt{p}$ for all $p \geq 1$.
        \item(MGF of $X^2$.) $\Exp \exp\inparen{X^2 / \norm{X}_{\psi_2}^2} \leq 2$.
        \item(MGF.) If $\Exp X = 0$, then $\Exp \exp\inparen{\lambda X} \leq \exp(C \lambda^2 \norm{X}_{\psi_2}^2) $ for all $\lambda \in \R$.
    \end{enumerate}

    Moreover, up to absolute constant factors, $\norm{X}_{\psi_2}$ is the smallest possible number that makes each of these statements valid.
\end{fact}

\begin{definition}[Sub-exponential Random Variable] \label{def:subExponential}
    For a random variable $X \in \R$, define its \emph{sub-exponential norm} as
    \[
        \norm{X}_{\psi_1} = \inf\inbrace{
            \sigma > 0 \colon 
            \Exp \exp\inparen{
                \frac{\abs{X}}{\sigma}
            } \leq 2
        } \;.
    \]
    We say that $X$ is \emph{$\sigma$-sub-exponential} if $\norm{X}_{\psi_1} \leq \sigma$.
    Further, a random vector $X \in \R^d$ is called $\sigma$-sub-exponential if $\inangle{X, v}$ is $\sigma$-sub-exponential for any unit $v \in \R^d$.
\end{definition}

\begin{fact}[Sub-exponential Bounds; see Proposition 2.8.1 of \cite{vershynin2026high}] \label{fact:subExponentialBounds}
    There exist absolute constants $c, C > 0$ such that, for any random variable $X$, the following hold.
    
    \begin{enumerate}[label={\bfseries\roman*.},nosep]
        \item(Tails.) $\Pr(\abs{X} \geq t) \leq 2 \exp\inparen{-c t / \norm{X}_{\psi_1}}$.
        \item(Moments.) $\norm{X}_{L_p} \coloneq \inparen{\Exp \abs{X}^p}^{1/p} \leq C \norm{X}_{\psi_1} p$ for all $p \geq 1$.
        \item(MGF of $\abs{X}$.) $\Exp \exp\inparen{\abs{X} / \norm{X}_{\psi_1}} \leq 2$.
    \end{enumerate}
\end{fact}

\begin{fact}[Product of sub-Gaussian random variables; Lemma 2.8.6 of \cite{vershynin2026high}] \label{fact:subGaussianProduct}
    For any random variables $X, Y$,
    \[
        \norm{XY}_{\psi_1}
        \leq \norm{X}_{\psi_2} \norm{Y}_{\psi_2}
    \]
\end{fact}

\section{Lower Bounds for Gaussian Mean Estimation\texorpdfstring{ (\cref{thm:meanEstimationLB})}{}} \label{sec:meanEstimationLB}
As we discussed in \cref{sec:overview}, the key ingredient in establishing our lower bound for Gaussian mean estimation under realizable contamination is \cref{lem:tvDistanceBoundAux}. Therefore, in this section we adopt the notation of \cref{lem:tvDistanceBoundAux}; specifically, we fix a dimension $d \geq 1$, a contamination budget $\eps \in (0, 1]$ and a parameter $r \in (0, \frac{\eps}{32}]$. 
Further, we let
\begin{equation} \label{eq:hDef}
    h \coloneq \frac{2 r}{\sqrt{\eps}} \;,
\end{equation}
and, for $\tau \in \inbrace{\pm h}$, define $\cU_\tau$ to be the distribution over $\R_\star^d$ obtained by applying uniform masking to $\cN(\tau v_d, I_d)$. Then, the distribution $\cR_\star$ of \cref{lem:tvDistanceBoundAux} can be written as
\begin{equation} \label{eq:mixture}
    \cR_\star \coloneq \frac{1}{2} \cU_h + \frac{1}{2} \cU_{-h} \;.
\end{equation}
We discuss why it is helpful to consider an intermediate distribution $\cR_\star$ that is a (partially masked) mixture of two Gaussians, rather than a single Gaussian, in \cref{remark:mixture}.
Our proof begins by formalizing the preliminary mechanism we described in \cref{sec:overview}, as explained below.

\subsection{A Preliminary Kernel} \label{subsec:preliminaryKernel}
In what follows, we fix some $\theta \in \inbrace{+r, -r}$. We will show how to construct a missingness kernel $\tK(\cdot \mid X)$ which, when applied to $\cN(\theta v_d, I_d)$, yields an observed distribution close to $\cR_\star$. This will not directly yield \cref{lem:tvDistanceBoundAux}, because we will not require that $\tK(\cdot \mid X)$ be $\eps$-admissible; relaxing the $\eps$-admissibility requirement will allow us to give a particularly clean construction for $\tK(\cdot \mid X)$, and we will then show how to tweak the kernel to be $\eps$-admissible without significantly increasing the desired TV distance.

As discussed in \cref{sec:overview}, to construct our preliminary kernel, for each sample $X \sim \cN(\theta v_d, I_d)$, we pick $t \in \pm h$ uniformly at random, and then, to make the sample appear as if it came from $\cN(t v_d, I_d)$, we independently reveal each coordinate $i \in [d]$ with probability
\begin{equation} \label{eq:revelationProbability}
    p_{t,i}(X) \coloneq \min\inbrace{
        1,\; 
        \frac{1}{2} \cdot \frac{
            \phi(X_i - \frac{t}{\sqrt{d}})
        }{
            \phi(X_i - \frac{\theta}{\sqrt{d}})
        }
    } \;.
\end{equation}
Hence, our preliminary masking kernel $\tK(\cdot \mid X)$ can be described as
\begin{equation} \label{eq:preliminaryKernel}
    \tK(S \mid X) 
    \coloneq \frac{1}{2} L_h(S \mid X) 
    + \frac{1}{2} L_{-h}(S \mid X) \;,
\end{equation}
where
\begin{equation} \label{eq:componentKernel}
    L_\tau(S \mid X) 
    \coloneq \prod_{i \in S} p_{\tau, i}(X)
    \prod_{i \in [d] \setminus S} (1 - p_{\tau, i}(X)) \;,
\end{equation}
for all $S \subseteq [d]$. Let $\wt\cR_\theta$ be the observed distribution obtained by applying $\tK(\cdot \mid X)$ to $\cN(\theta v_d, I_d)$. To show that our construction achieves small $\tv(\wt\cR_\theta, \cR_\star)$, we will first show that our masking scheme indeed achieves small TV distance coordinate-wise, and then we will tensorize across the independent coordinates (\cref{fact:tv}(iii)).

\begin{lemma}[One-coordinate TV error] \label{lem:oneCoordinateTV}
    Let $0 < \abs{a - b} \leq \frac{1}{2}$.
    Let $\cR_a$ be the observed law when $X \sim \cN(a, 1)$ is revealed with probability $\min\inbrace{1, \frac{1}{2} \phi(X - b)/\phi(X - a)}$, and let $\cR_b$ be the observed law when $X \sim \cN(b, 1)$ is revealed with probability $\frac{1}{2}$ independently of $X$.
    Then
    \[
        \tv(\cR_a, \cR_b) \leq \frac{1}{2} \exp\inparen{-\frac{1}{8 (a - b)^2}} \;.
    \]
\end{lemma}
\begin{proof}
    The sub-density of $\cR_b$ at $x \in \R$ is $f_b(x) = \frac{1}{2} \phi(x - b)$, while the sub-density of $\cR_a$ is 
    $
        f_a(x) = \phi(x-a) \cdot \min\inbrace{
            1,\; 
            \frac{1}{2} \cdot \frac{
                \phi(x - b)
            }{
                \phi(x - a)
            }
        }
        = \min\inbrace{
            \phi(x-a),
            \frac{1}{2} \phi(x - b)
        }
        \leq f_b(x)
    $.
    Hence, $\cR_a(A) \leq \cR_b(A)$ for any $A \subseteq \R$, and since $\cR_a, \cR_b$ are probability distributions on $\R_\star$ we have $\cR_a(\star) = 1 - \cR_a(\R) \geq 1 - \cR_b(\R) = \cR_b(\star)$. The desired TV distance can therefore be expressed as
    \begin{align*}
        \tv(\cR_a, \cR_b)
        &= \sup_{A \subseteq \R_\star} \abs{
            \cR_a(A) - \cR_b(A)
        }
        = \cR_b(\R) - \cR_a(\R)
        = \int_\R \inparen{
            f_b(x) - f_a(x)
        } \odif{x} \\
        &= \int_\R \max\inbrace{
            0, \;
            \frac{1}{2} \phi(x - b)
            - \phi(x - a)
        } \odif{x} \;.
    \end{align*}
    To bound the above, straightforward manipulations give us
    \begin{align*}
        \tv(\cR_a, \cR_b)
        &= \frac{1}{2} \int_\R \max\inbrace{
            0, \;
            1 - \frac{2 \phi(x - a)}{\phi(x - b)}
        } \phi(x - b) \odif{x} \\
        &\leq \frac{1}{2} \int_\R \ind\inbrace{
            1 - \frac{2 \phi(x - a)}{\phi(x - b)} \geq 0
        }
        \phi(x - b) \odif{x} \\
        &= \frac{1}{2} \Pr_{X \sim \cN(0, 1)} \inparen{
            \frac{\phi(X + b - a)}{\phi(X)}
            \leq \frac{1}{2}
        } \\
        &= \frac{1}{2} \Pr_{X \sim \cN(0, 1)} \inparen{
            (b-a) X + \frac{(b-a)^2}{2} \geq \log 2
        } \;.
    \end{align*}
    Suppose that $b - a > 0$; the other case follows similarly by symmetry of $\cN(0, 1)$. Then
    \[
        \tv(\cR_a, \cR_b)
        \leq \frac{1}{2} \Pr_{X \sim \cN(0, 1)} \inparen{
            X \geq \frac{
                \log 2 - \frac{(b - a)^2}{2}
            }{
                b - a
            }
        }
        \leq \frac{1}{2} \Pr_{X \sim \cN(0, 1)} \inparen{
            X \geq \frac{
                1
            }{
                2 (b - a)
            }
        }
        \leq \frac{1}{2} \exp\inparen{
            - \frac{
                1
            }{
                8 (b - a)^2
            }
        } \;,
    \]
    where the second inequality is because $\log 2 - \frac{(b-a)^2}{2} \geq \log 2 - \frac{1}{8} \geq \frac{1}{2}$ and the third is because $\Pr_{X \sim \cN(0,1)} (X \geq t) \leq e^{-t^2/2}$ by standard Gaussian concentration.
\end{proof}

We are now ready to show our key TV distance bound for our preliminary kernel $\tK(\cdot \mid X)$. Before we establish the lemma, we record an elementary consequence of our construction. Namely, for $\theta \in \inbrace{\pm r}$ and $\tau \in \inbrace{\pm h}$,
\begin{equation} \label{eq:dist}
    0
    < h - r
    \leq \abs{\tau - \theta}
    \leq h + r
    \leq \frac{3 r}{\sqrt{\eps}}
    \leq \frac{3 \sqrt{\eps}}{32}
    \leq \frac{3}{32} \;,
\end{equation}
by \cref{eq:hDef} and the assumption that $r \leq \eps / 32$.

\begin{lemma} \label{lem:preliminaryTVbound}
    With the prevailing definitions and notation, it holds that
    \[
        \tv(\wt\cR_\theta, \cR_\star)
        \leq \exp\inparen{
            - \frac{c d \eps}{r^2}
        } \;,
    \]
    where $c > 0$ is some universal constant.
\end{lemma}
\begin{proof}
    For $\tau \in \pm h$, let $\cQ_\tau$ be the observed distribution over $\R_\star^d$ obtained by applying the kernel $L_\tau(\cdot \mid X)$ in \cref{eq:componentKernel} to the distribution $\cN(\theta v_d, I_d)$, so that $\wt\cR_\theta = \frac{1}{2} \cQ_h + \frac{1}{2} \cQ_{-h}$.
    Also, recall from \cref{eq:mixture} that $\cU_\tau$ is the distribution obtained by applying uniform masking to $\cN(\tau v_d, I_d)$, and $\cR_\star \coloneq \frac{1}{2} \cU_h + \frac{1}{2} \cU_{-h}$. 
    Since the Gaussians we consider have identity covariances, the coordinates of $\cN(\tau v_d, I_d)$ are \iid\ from $\cN(\frac{\tau}{\sqrt{d}}, 1)$, and similarly the coordinates of $\cN(\theta v_d, I_d)$ are \iid\ from $\cN(\frac{\theta}{\sqrt{d}}, 1)$.
    Since $\frac{\abs{\tau - \theta}}{\sqrt{d}} \leq \frac{1}{2}$ by \cref{eq:dist}, we can apply \cref{lem:oneCoordinateTV} to each coordinate of $\cQ_\tau, \cU_\tau$ and tensorize the TV distance (\cref{fact:tv}(iii)), to obtain
    \[
        \tv(\cQ_\tau, \cU_\tau) \leq \frac{d}{2} \exp\inparen{
            -\frac{d}{8 (\tau - \theta)^2}
        } \;,
    \]
    Substituting \cref{eq:dist} yields
    \[
        \tv(\cQ_\tau, \cU_\tau) 
        \leq \frac{d}{2} \exp\inparen{
            -\frac{d \eps}{72 r^2}
        }
        \leq \exp\inparen{
            -\frac{c d \eps}{r^2}
        } \;,
    \]
    for some constant $c > 0$, since $r \lesssim \eps$. The lemma now follows from convexity of TV distance (\cref{fact:tv}(ii)).
\end{proof}

\subsection{Ensuring \texorpdfstring{$\eps$}{epsilon}-Admissibility} \label{subsec:admissibility}
So far, we have shown how to construct a masking kernel $\tK(\cdot \mid X)$ so that $\tv(\wt\cR_\theta, \cR_\star) \leq e^{-\Omega(d \eps / r^2)}$. However, the kernel we have constructed does not necessarily satisfy $\eps$-admissibility. 
The reason is that, while we only have (MNAR) corruption budget $\eps$ to design an admissible masking kernel, for outliers $X \sim \cN(\theta v_d, I_d)$ far away from $\pm h v_d$, the kernel $\tK(\cdot \mid X)$ defined in \crefrange{eq:revelationProbability}{eq:componentKernel} will aggressively mask most coordinates of $X$, spending much of the corruption budget.
To fix this, since outliers are low-probability events, we can simply apply independent $1/2$-masking to them, which does not spend any corruption budget. Then, for non-outlier $X$, we can mask with $\tK(\cdot \mid X)$, which will spend less corruption budget since it will not mask too aggressively.

Concretely, we will slightly modify $\tK(\cdot \mid X)$ to ensure admissibility, without significantly affecting the TV distance bound. For fixed $\theta \in \inbrace{+r, -r}$ as before, we define the parameter
\[
    \ell \coloneq \frac{\eps}{16 r} \geq 2 \;,
\]
and the ``non-outlier'' ball
\[
    B_\theta \coloneq \inbrace{
        x \colon \norm{x - \theta v_d}_2 \leq \ell \sqrt{d}
    } \;.
\]
Following our above discussion, we define a new masking kernel $K(\cdot \mid X)$ which mimics $\tK(\cdot \mid X)$ for ``non-outlier'' $X$, and otherwise simply applies independent $1/2$-missingness; that is, 
\begin{equation} \label{eq:fixedKernel}
    K(S \mid X) \coloneq \begin{dcases}
        \tK(S \mid X), & X \in B_\theta \\
        2^{-d}, & X \not\in B_\theta
    \end{dcases} \;.
\end{equation}
Our first task will be to show that $K(\cdot \mid X)$ is $\eps$-admissible; we will establish this in the current section, and in the next one (\cref{subsec:bound}) we will show that it satisfies the TV distance bound of \cref{lem:tvDistanceBoundAux}.
To show $\eps$-admissibility, by \cref{lem:floor}, it suffices to show that $K(S \mid X) \geq (1 - \eps) 2^{-d}$. By definition of $K(\cdot \mid X)$ in \cref{eq:fixedKernel}, the above holds trivially for $X \not\in B_\theta$, so we need to show it for $X \in B_\theta$. For such $X$, by \cref{eq:preliminaryKernel,eq:componentKernel,eq:fixedKernel} we have
\[
    K(S \mid X)
    = \tK(S \mid X) 
    = \frac{1}{2} L_h(S \mid X) 
    + \frac{1}{2} L_{-h}(S \mid X) \;.
\]
Hence, to lower bound the mass $K(S \mid X)$, it suffices to lower bound $L_{\pm h}(S \mid X)$ defined in \cref{eq:componentKernel}. We do so via standard analytical tools; the details are deferred to \cref{subsec:meanEstimationLBProofs}. The upshot of the analysis is that our fixed kernel above is indeed $\eps$-admissible, as given below.

\begin{lemma} \label{lem:kernelLowerBound}
    With the prevailing notation, for all $S \subseteq [d]$ and $X \in B_\theta$, it holds that
    \[
        K(S \mid X)
        \geq e^{-3 \eps / 4} 2^{-d}
        \geq (1 - \eps) 2^{-d} \;.
    \]
\end{lemma}

\subsection{Bounding the Error of the Admissible Kernel} \label{subsec:bound}
To complete the proof of \cref{lem:tvDistanceBoundAux}, we need to show that the observed distribution after applying $K(\cdot \mid X)$ to $\cN(\theta v_d, I_d)$ is close to the observed distribution after applying uniform masking to the mixture $\frac{1}{2} \cN(h v_d, I_d) + \frac{1}{2} \cN(-h v_d, I_d)$.
Recall that we have fixed $\theta \in \inbrace{+r, -r}$, and we denote $\cR_\star$ the observed distribution over $\R_\star^d$ after applying uniform masking to the above mixture (see \cref{eq:mixture}). Further, recall that $\wt\cR_\theta$ denotes the observed distribution after applying $\tK(\cdot \mid X)$ to $\cN(\theta v_d, I_d)$, and we will denote by $\cR_\theta$ the observed distribution after applying the fixed kernel $K(\cdot \mid X)$ to the same Gaussian.

Hence, to prove \cref{lem:tvDistanceBoundAux}, we need to show that $\cR_\theta$ is close to $\cR_\star$. In \cref{lem:preliminaryTVbound}, we have shown that $\wt\cR_\theta$ is indeed close to $\cR_\star$, so it suffices to show that, after fixing the masking kernel, $\cR_\theta$ is not too far from $\wt\cR_\theta$. This is done in the following proof, via a simple coupling argument.

\begin{proof}[Proof of \cref{lem:tvDistanceBoundAux}]
    By \cref{lem:floor,lem:kernelLowerBound}, we know that the kernel $K(\cdot \mid X)$ that produces $\cR_\theta$ is $\eps$-admissible, and further we can take its MCAR component to be uniform masking. Hence, it remains to show the TV distance bound.
    Consider coupling $\cR_\theta$ and $\wt\cR_\theta$ as follows: first draw $X \sim \cN(\theta v_d, I_d)$, and then, if $X \in B_\theta$, draw the same revealed coordinates $S \sim \tK(\cdot \mid X)$ for both distributions; otherwise, if $X \not\in B_\theta$, apply independent $1/2$-masking for $\cR_\theta$ and draw the revealed coordinates of $\wt\cR_\theta$ from $\tK(\cdot \mid X)$.
    By definition of $\cR_\theta$ and $\wt\cR_\theta$, this is indeed a valid coupling, and the two outputs of the coupling only differ when $X \not\in B_\theta$. Hence,
    \[
        \tv(\cR_\theta, \wt\cR_\theta)
        \leq \Pr(X \not\in B_\theta)
        = \Pr\inparen{
            \norm{X - \theta v_d}_2 
            > \ell \sqrt{d}
        }
        \leq e^{- c (\ell - 1)^2 d}
        \leq e^{- c \ell^2 d / 4}
        \leq e^{-c' \eps^2 d / r^2} \;,
    \]
    where the second inequality is by Gaussian concentration of norm (\eg, Theorem 5.2.3 of \cite{vershynin2026high}), the third is because $\ell \geq 2$, and $c, c' > 0$ are absolute constants. Therefore, by the triangle inequality and \cref{lem:preliminaryTVbound}, for some absolute constants $c'', c''' > 0$,
    \[
        \tv(\cR_\theta, \cR_\star)
        \leq e^{-c' \eps^2 d / r^2} + e^{-c'' \eps d / r^2}
        \leq 2 e^{-c''' \eps^2 d / r^2} \;,
    \]
    and the lemma follows.
\end{proof}

\subsection{Putting Everything Together}
Having shown \cref{lem:tvDistanceBoundAux}, it is now straightforward to show our main lower bound for Gaussian mean estimation under realizable contamination, via Le Cam's two point method. 

\begin{proof}[Proof of \cref{thm:meanEstimationLB}]
    First, note that \cref{lem:tvDistanceBound} holds by \cref{lem:tvDistanceBoundAux} and an application of the triangle inequality. Under the notation of \cref{lem:tvDistanceBound}, define $\mu_\pm \coloneq \pm r v_d$ and consider distinguishing between the two hypotheses $H_+ \coloneq \inbrace{\mu = \mu_+}$ and $H_- \coloneq \inbrace{\mu = \mu_-}$.
    Then \cref{cor:estTest}, \cref{fact:tv}(iii) and \cref{lem:tvDistanceBound} imply that, for any $r \in (0, \eps / 32]$,
    \begin{equation*}
        \max_\pm \Pr_{
            \cR_\pm^{\otimes n}
        }\inparen{
            \norm{\hmu - \mu_\pm}_2 \geq r
        }
        \geq \frac{
            1 - \tv(\cR_+^{\otimes n}, \cR_-^{\otimes n})
        }{
            2
        }
        \geq \frac{
            1 - 4 n e^{-c d \eps^2 / r^2}
        }{
            2
        } \;.
    \end{equation*}
    Picking $r = \frac{\eps}{32} \min\inbrace{1, \sqrt{\frac{c d}{\log (16 n)}}}$ makes the right-hand side at least $3/8$ and yields the theorem.
\end{proof}

\begin{remark}[Why use a mixture reference?] \label{remark:mixture}
    One point in our construction that has not been discussed so far is our choice to use a mixture of two Gaussians as the reference distribution $\cR_\star$ in \cref{eq:mixture}, rather than a single Gaussian. 
    To explain this choice, consider an alternative construction where we take $\cR_\star$ to be the observed distribution after applying $1/2$-masking to a single Gaussian $\cN(h v_d, I_d)$, and we wish to construct a masking kernel that makes $\cN(\theta v_d, I_d)$ appear close to $\cR_\star$ in TV distance, for $\theta \in \inbrace{\pm r}$.
    The TV analysis of \cref{subsec:preliminaryKernel} would still go through, with the single kernel $L_h$ of \cref{eq:componentKernel} in place of $\tK$; \cref{lem:oneCoordinateTV} shows that the two observed distributions would differ in TV distance by at most $e^{-\Omega(d \eps / r^2)}$ on each coordinate, and the $d$ independent coordinates together would only cost a factor of $d$.
    
    The issue comes from the MNAR budget: the product of the $d$ per-coordinate masks must assign mass at least $(1 - \eps) 2^{-d}$ to any subset of $[d]$ (\cref{lem:floor}).
    Our constructed kernel $K(\cdot \mid X)$ satisfies this, as established in \cref{lem:kernelLowerBound}.
    If we used a single target mean, the proof of \cref{lem:kernelLowerBound} would not go through, because the first-order term of the log-likelihood ratio used by the masking kernel $L_h$ fluctuates with $X$ and $S$.
    Indeed, if $\cR_\star$ had only a single component, then the $\cosh$ term in \cref{eq:kernelLowerBound} would be replaced by an exponential, which for large $d$ is much smaller than $1$ for some $S \subset [d]$, violating \cref{lem:floor}.
    Averaging over two symmetric targets $\pm h$ turns this term into a hyperbolic cosine, which dominates the remaining factor $e^{-\theta f'(\theta)}$ because $\abs{\theta} \leq h/2$ (see \cref{eq:auxRelations}).
\end{remark}

\subsection{Extension for Large Contamination\texorpdfstring{ (\cref{lem:largeContaminationLB})}{}} \label{subsec:largeContamination}
Lastly, we show how to extend the construction we have developed so far in this section, in order to show our lower bound for large contamination scales.

\begin{proof}[Proof of \cref{lem:largeContaminationLB}]
    Let $r \leq \sqrt{d}/4$ be a parameter to be determined later, and define the mean vectors $\mu_\pm \coloneq \pm r v_d$.
    Further, let $\pi_0$ be the uniform distribution on $2^{[d]}$, and let $\delta_\emptyset$ be the point mass at $\emptyset$, \ie, $\delta_\emptyset$ hides the entire sample. 
    Define the distribution
    \[
        \pi \coloneq \frac{4}{5} \delta_\emptyset + \frac{1}{5} \pi_0.
    \]
    Under $\pi$, every coordinate is revealed with probability $1/10$.
    Let $\cU_\pm$ be the observed distribution obtained by applying $\pi_0$ to $\cN(\mu_\pm, I_d)$.
    For each sign, define a kernel $L_\pm(\cdot \mid X)$ that, conditional on $X$, independently reveals each coordinate $j \in [d]$ with probability
    \[
        \min\inbrace{
            1,\;
            \frac{1}{2}
            \frac{\phi(X_j - \mu_{\mp,j})}
                 {\phi(X_j - \mu_{\pm,j})}
        } \;.
    \]
    This is essentially a re-parametrization of our construction in \crefrange{eq:revelationProbability}{eq:componentKernel}.
    Let $\cQ_\pm$ be the observed distribution obtained by applying $L_\pm$ to $\cN(\mu_\pm, I_d)$.
    Since $2r/\sqrt{d} \leq 1/2$, \cref{lem:oneCoordinateTV} and independence across coordinates give
    \[
        \tv(\cQ_\pm, \cU_\mp)
        \leq \frac{d}{2}
            \exp\inparen{-\frac{d}{32r^2}} \;,
    \]
    by \cref{fact:tv}(iii). Now, set $\gamma \coloneq (1 - \eps)/5$. Since $\eps \geq 1/6$, we have $0 \leq \gamma \leq \eps$, so
    \[
        \eta_\pm(\cdot \mid X)
        \coloneq \frac{\gamma}{\eps} L_\pm(\cdot \mid X)
        + \inparen{1 - \frac{\gamma}{\eps}} \delta_\emptyset
    \]
    are valid masking kernels.
    Hence, the kernels $K_\pm(\cdot \mid X) \coloneq (1 - \eps)\pi + \eps \eta_\pm(\cdot \mid X)$ are $\eps$-admissible with the same MCAR component $\pi$.
    By definition of $\cU_\pm$ and $\cQ_\pm$, the observed distributions corresponding to $K_\pm(\cdot \mid X)$ satisfy
    \[
        \cR_\pm
        = (1 - \eps) \inparen{
            \frac{4}{5} \delta_{\star^d}
            + \frac{1}{5} \cU_\pm
        }
        + \eps \inparen{
            \frac{\gamma}{\eps} \cQ_\pm
            + \inparen{1 - \frac{\gamma}{\eps}} \delta_{\star^d}
        }%
        = (1 - 2\gamma) \delta_{\star^d}
            + \gamma \cU_\pm + \gamma \cQ_\pm \;,
    \]
    where $\delta_{\star^d}$ is the point mass at the fully masked observation.
    Hence, by \cref{fact:tv}(ii),
    \begin{align*}
        \tv(\cR_+, \cR_-)
        &\leq \gamma \tv(\cU_+, \cQ_-)
            + \gamma \tv(\cQ_+, \cU_-) \\
        &\leq \gamma d \exp\inparen{-\frac{d}{32r^2}}
        \leq d \exp\inparen{-\frac{d}{32r^2}} \;.
    \end{align*}
    Finally, $\norm{\mu_+ - \mu_-}_2 = 2r$, so \cref{fact:tv}(iii) and \cref{cor:estTest} imply that
    \[
        \max_\pm \Pr_{\cR_\pm^{\otimes n}} \inparen{
            \norm{\hmu - \mu_\pm}_2 \geq r
        }
        \geq \frac{1 - n d \exp\inparen{-\frac{d}{32r^2}}}{2} \;.
    \]
    The claim now follows by picking $r \coloneq \sqrt{\frac{d}{32 \log(4nd)}} \leq \sqrt{d}/4$, which makes the bound equal to $3/8$.
\end{proof}

\begin{remark}\label{remark:constructions}
    It is instructive to compare the constructions in \cref{lem:tvDistanceBound} and \cref{lem:largeContaminationLB}. 
    Both constructions rely on defining two Gaussians and showing that there exists some pair of $\eps$-admissible kernels that each make one Gaussian appear like the other (in fact, in both constructions, this pair of admissible kernels only differ in their MNAR component).
    In both constructions, the two Gaussians are located at $\pm r v_d$ for some $r > 0$.
    However, the construction of \cref{lem:tvDistanceBound} requires $r \lesssim \eps$, \ie, the two Gaussians are located $O(\eps)$ apart; this closeness of the Gaussians allowed us to construct a masking kernel that fits within the $\eps$ MNAR budget for arbitrarily small $\eps$, and still makes the distributions look close.
    On the other hand, once we allow the contamination $\eps$ to be at least a sufficiently large constant, the construction of \cref{lem:largeContaminationLB} shows that we can take $r \lesssim \sqrt{d}$, \ie, we can build a masking kernel that makes the two Gaussians look close even though their centers are $O(\sqrt{d})$ apart.
\end{remark}

\begin{remark}[The role of the ratio $\eps / q_{\min}$] \label{remark:ratio}
    The proof of \cref{lem:largeContaminationLB} extends to every $\eps \in (0, 1)$, if we allow the MCAR component to reveal coordinates less often.
    Indeed, for any $0 < a \leq \min\inbrace{1, \nfrac{\eps}{(1 - \eps)}}$, replace $\pi$ by $\pi_a \coloneq (1 - a)\, \delta_\emptyset + a\, \pi_0$ and set $\gamma \coloneq a (1 - \eps) \leq \eps$.
    The same calculation gives $\cR_\pm = (1 - 2\gamma)\, \delta_{\star^d} + \gamma\, \cU_\pm + \gamma\, \cQ_\pm$, so the conclusion of \cref{lem:largeContaminationLB} holds verbatim for a kernel whose MCAR component reveals each coordinate with probability $q = a / 2$; for such a kernel, exponentially many samples are required for every fixed accuracy and contamination $\eps$.
    Hence, the assumption of \cref{thm:meanEstimationUB} below that $\eps / q_{\min}$ is at most a small constant cannot be replaced with only a constant upper bound on $\eps$; it is the ratio $\eps / q_{\min}$, rather than $\eps$ alone, that governs the transition.
\end{remark}

\section{Upper Bound for Gaussian Mean Estimation} \label{sec:meanEstimationUB}
So far we have established that, for Gaussian mean estimation under $\eps$-realizable contamination, when we allow partial masking, it is information-theoretically impossible to achieve accuracy $\alpha < c \eps$ for sufficiently small $c > 0$ using only polynomially many samples. 
We complement this result by an upper bound showing that, when the MCAR mechanism reveals each coordinate with at least constant probability, and when the contamination factor $\eps$ is at most a sufficiently small positive constant, we can estimate the mean up to accuracy $C \eps$ in $\poly(d / \eps)$ samples and time, for sufficiently large constant $C > 0$. 
Hence, in this regime, there is a sharp statistical and computational phase transition occurring at the $\Theta(\eps)$ scale. This is established in our \cref{thm:meanEstimationUB} below.

\begin{theorem} \label{thm:meanEstimationUB}
    There exists some sufficiently small absolute constant $\zeta_0 > 0$ such that the following holds.
    Suppose that $\eps/q_{\min} \in (0, \zeta_0)$, where $q_{\min}$ is the smallest probability with which the MCAR component of the masking kernel reveals a coordinate, and let $\mu \in \R^d$, $\Sigma \in \R^{d \times d}_{\succ 0}$ and $\Lambda \coloneq \norm{\Sigma}_{\op}$.
    There exists an algorithm (\cref{alg:meanEstimation}) that takes as input $\eps$, $\Sigma$, a parameter $\delta \in (0, 1/2]$ and $n$ \iid\ samples from $\cN(\mu, \Sigma)$, masked by an $\eps$-admissible kernel $K(\cdot \mid X)$, for
    \begin{equation*}
        n = \wt{O} \inparen{
            \frac{d\log(1/\delta)}{\eps^2}
        } \;.
    \end{equation*}
    The algorithm runs in $\poly(n)$ time, and returns $\hmu \in \R^d$ such that, with probability at least $1 - \delta$,
    \[
        \norm{\hmu - \mu}_2 \leq O\inparen{
            \frac{\eps \sqrt{\Lambda}}{q_{\min}}
        } \;.
    \]
\end{theorem}

As discussed in \cref{subsec:relatedWorks}, an upper bound of $O((\eps / q_{\min}) \sqrt{\log(q_{\min} / \eps)})$ for identity covariance already follows from the work of \citet{hu2021robust}; \cref{thm:meanEstimationUB} extends to arbitrary known covariance and removes the logarithmic factor, which is what makes the transition sharp.

The rest of this section is devoted to proving \cref{thm:meanEstimationUB}. In the above theorem statement and throughout the section, we use the notation from \cref{sec:prelims}. Specifically, we write a partially masked observation as $(M, M \odot X)$, where $M \coloneq \ind_S \in \inbrace{0, 1}^d$ is the indicator vector of the set $S$ of revealed coordinates. Further, we denote by $q_j$ the probability that the $j$-th coordinate is revealed under the MCAR masking, \ie,
\begin{equation*}
    q_j \coloneq \sum_{S \ni j} \; \pi(S) \;.
\end{equation*}
We are particularly interested in the minimum among these revelation probabilities, so we define
\begin{equation*}
    q_{\min} \coloneq \min_{j \in [d]} q_j \;.
\end{equation*}
Throughout, we consider observing masked samples from a distribution $\cN(\mu, \Sigma)$ through an $\eps$-admissible kernel $K$, where $\mu \in \R^d$ is the mean vector we wish to estimate and $\Sigma \in \R^{d \times d}_{\succ 0}$ is a known covariance matrix. We denote $\Lambda \coloneq \norm{\Sigma}_{\mathrm{op}}$.

\subsection{Pre-Processing}
Our main algorithm will accept masked samples from a Gaussian with identity covariance; hence, in order to run our algorithm, we will need to pre-process our data so that their underlying distribution has identity covariance. 
We cannot simply whiten a vector $X$ with missing entries, since $\Sigma^{-1/2} X$ generally depends on these entries. Instead, since we know that $X$ is Gaussian, we can add noise coordinate-wise, as explained in the following simple lemma.

\begin{lemma} \label{lem:normalization}
    Let $X \sim \cN(\mu, \Sigma)$ be observed through an $\eps$-admissible kernel $K(\cdot \mid X)$ with MCAR component $\pi$. 
    Generate masked samples $(M, M \odot W)$ as follows: draw $(M, M \odot X)$ from the observed distribution, and set $W = X + Z$, where $Z \sim \cN(0, \Sigma_Z)$ is independent of $X, M$.
    Then $(M, M \odot W)$ is distributed as the observation of $W \sim \cN(\mu, \Sigma + \Sigma_Z)$ through the kernel
    \begin{equation*}
        \wt K(S \mid W)
        \coloneq \Exp\insquare{K(S \mid W - Z) \mid W} \;,
    \end{equation*}
    which is $\eps$-admissible with the same clean component $\pi$.
\end{lemma}
\begin{proof}
    Given $X$, the mask is drawn from $K(\cdot \mid X)$ independently of $Z$.
    Hence, $\Pr(S \mid W) = \E[K(S \mid X) \mid W] = \Exp\insquare{K(S \mid W - Z) \mid W}$ since $X = W - Z$, and the joint law of $(W, S)$ is that of $W$ followed by $\wt K(\cdot \mid W)$.
    Since $K(S \mid x) \geq (1 - \eps) \pi(S)$ for all $x$, the conditional expectation satisfies the same floor, so $\wt K$ is $\eps$-admissible by \cref{lem:floor}.
\end{proof}

Therefore, we will pre-process each sample $(M, M \odot X)$ by drawing independent noise $Z \sim \cN(0, \Lambda I_d - \Sigma)$, adding it to the revealed coordinates only, and dividing by $\sqrt{\Lambda}$. 
That is, our observations will be of the form $(M, M \odot \frac{X + Z}{\sqrt{\Lambda}})$, which by \cref{lem:normalization} are distributed like observations from $\cN(\frac{\mu}{\sqrt{\Lambda}}, I_d)$ through an $\eps$-admissible kernel with MCAR component $\pi$.

Having established how to pre-process our data, we now turn our attention to our main algorithm for mean estimation. The full description is given in \cref{alg:meanEstimation}. We will analyze each phase of \cref{alg:meanEstimation} to derive its sample complexity and prove its correctness. In all that follows, we slightly abuse the preceding notation and assume that \cref{alg:meanEstimation} is given samples from $\cN(\mu, I_d)$, masked by an $\eps$-admissible kernel $K(\cdot \mid X)$.

\begin{algorithm}[h]
    \caption{Contamination-scale Gaussian mean estimation} \label{alg:meanEstimation}
    \DontPrintSemicolon
    \SetCommentSty{emph}
    \KwIn{Contamination bound $\eps > 0$, failure probability $\delta \in (0, 1/2]$, sample access to \iid\ masked observations $(M, M \odot X)$ such that $X \sim \cN(\mu, I_d)$}
    \KwOut{Estimate $\hmu \in \R^d$ of $\mu$}
    \BlankLine
    \tcp{Phase 1: Frequency Estimation and Warm Start}
    Draw $n_1 \coloneq \ceil{\frac{1}{2 \eps^2} \log\frac{16d}{\delta}}$ \iid\ samples $(M^{(i)}, M^{(i)} \odot X^{(i)})$\;
    Set $\hat q_j \coloneq \frac{1}{n_1} \sum_{i = 1}^{n_1}M^{(i)}_j$ for $j \in [d]$ and $\hQ \coloneq \diag(\hat q)$ \;
    Set $\hmu^{(0)}_j \coloneq \operatorname{median} \inbrace{X^{(i)}_j \colon i \in [n_1], \ M^{(i)}_j = 1}$ for $j \in [d]$ \;
    \BlankLine
    \tcp{Phase 2: Refinement}
    Set $R_0 \coloneq \sqrt d$ and $T \coloneq \ceil{\log_2(2\sqrt d)} + \ceil{\log_{16}(1/\eps)}$ \;
    \For{$k = 0, \ldots, T - 1$}{
        Draw $n_2 = \wt O\inparen{\frac{d}{\eps} \log\frac{8T}{\delta}}$ \iid\ samples $(M^{(i)}, M^{(i)} \odot X^{(i)})$ \;
        Set $\bar\sigma_k \coloneq 2(1 + R_k)$ and let
        $V^{(i)} \coloneq \hat Q^{-1/2}\inparen{M^{(i)} \odot (X^{(i)} - \hmu^{(k)})}$ for $i \in [n_2]$\;
        Run $\cA_{\mathrm{cov}}$ of \cref{fact:robustCovariance} on $\inbrace{V^{(i)}}_{i \in [n_2]}$ with contamination bound $\eps$, covariance bound $\bar\sigma_k$, and failure probability $\delta/(4T)$, obtaining $\hat m$\;
        Update $\hmu^{(k+1)} \coloneq \hmu^{(k)} + \hQ^{-1/2} \hm$ and $R_{k+1} \coloneq R_k/2 + 1/4$\;
    }
    Set $\tmu \coloneq \hmu^{(T)}$ \;
    \BlankLine
    \tcp{Phase 3: Completion and Recovery}
    Draw $n_3 = \wt O\inparen{\frac{d + \log(4/\delta)}{\eps^2}}$ \iid\ samples $(M^{(i)}, M^{(i)} \odot X^{(i)})$  \;
    For $i \in [n_3]$, form $\tX^{(i)} \coloneq \tmu + M^{(i)} \odot (X^{(i)} - \tmu) + (1 - M^{(i)}) \odot G^{(i)}$, where $G^{(i)} \sim \cN(0, I_d)$ independently \;
    Run $\cA_{\mathrm{Gauss}}$ of \cref{fact:robustGaussian} on $\inbrace{\tX^{(i)}}_{i \in [n_3]}$ with contamination bound a sufficiently large constant multiple of $\eps$ (see \cref{lem:recovery}) and failure probability $\delta/4$, obtaining $\wt\nu$\;
    \Return{$\hmu \coloneq \tmu + \hQ^{-1} \inparen{\wt\nu - \tmu}$}\;
\end{algorithm}

\subsection{Frequency Estimation and Warm-Start Center}
The first phase of \cref{alg:meanEstimation} is to obtain empirical estimates of the marginal revelation frequencies $q_j$ (\cref{eq:marginalFreq}), as well as an initial warm-start vector $\hmu^{(0)}$.
For this, we will require two simple lemmas that follow from standard concentration inequalities.

\begin{lemma}[Revelation Frequencies] \label{lem:frequencyEstimation}
    Let $\inbrace{(M^{(i)}, M^{(i)} \odot X^{(i)})}_{i \in [m]}$ be $m$ \iid\ masked samples, and define the empirical marginal revelation frequencies $\hq_j \coloneq \frac{1}{m} \sum_{i \in [m]} M^{(i)}_j$.
    For any $\delta \in (0, 1)$, it holds with probability at least $1 - \delta$ that
    \begin{equation*}
        \abs{\hq_j - q_j}
        \leq \eps + \sqrt{
            \frac{\log(2 d / \delta)}{2 m}
        }\;, \qquad
        \text{for all} \quad j = 1, \ldots, d \;.
    \end{equation*}
\end{lemma}
\begin{proof}
    We have
    \begin{equation*}
        \abs{\hq_j - q_j}
        \leq \abs{\Exp \hq_j - q_j}
        + \abs{\hq_j - \Exp \hq_j}
        \leq \eps + \abs{\hq_j - \Exp \hq_j} \;,
    \end{equation*}
    where we used \cref{lem:revelationShift} since $\Exp \hq_j = \Pr(j \in S)$. The claim now follows by Hoeffding's inequality (\cref{fact:hoeffding}) and a union bound.
\end{proof}

Note that we can only estimate the marginal MCAR revelation frequencies $q_j$ up to error $\Omega(\eps)$; this is unavoidable, since the MCAR/MNAR decomposition of the observed masking kernel need not be unique (see the discussion after \cref{lem:floor}). Our algorithm needs to tolerate this error.

For the warm start, we now show that, given a sufficiently large sample size, the coordinate-wise median of the revealed coordinates is a good starting point.

\begin{lemma}[Coordinate-wise median] \label{lem:median}
    Suppose that $\eps \leq q_{\min}/16$.
    Consider drawing $m$ \iid\ masked samples, and let $\hmu^{(0)}$ be the coordinate-wise median of the revealed coordinates.
    If $m \geq \frac{128 \log(4 d/\delta)}{q_{\min}}$ for some $\delta \in (0, 1)$, then $\norm{\hmu^{(0)} - \mu}_\infty \leq 1$ holds with probability at least $1 - \delta$.
\end{lemma}
\begin{proof}
    Fix a coordinate $j \in [d]$. By \cref{lem:huber}, the observed law of $X_j$ has TV distance at most $\beta_j$ from $\cN(\mu_j, 1)$, where
    \[
        \beta_j \coloneq \frac{
            \eps r_j
        }{
            (1-\eps)q_j+\eps r_j
        }
        \leq \frac{\eps}{(1-\eps)q_j}
        \leq \frac{1}{15} \;,
    \]
    under the assumptions $\eps \leq q_{\min}/16$ and $q_j \geq q_{\min}$. This TV distance bound implies 
    \begin{equation} \label{eq:distanceFromMean}
        \Pr\inparen{
            X_j \not\in [\mu_j - 1, \mu_j + 1] \given M_j=1
        }
        \leq \Pr_{Z \sim \cN(\mu_j, 1)}\inparen{
            Z \not\in [\mu_j - 1, \mu_j + 1]
        } + \frac{1}{15} 
        < \frac{2}{5} \;.
    \end{equation}
    Next, let $N_j$ be the number of samples where the $j$-th coordinate is revealed, and set $L \coloneq \log\frac{4d}{\delta}$.
    Independence across samples gives
    \[
        \E N_j
        = m \cdot \Pr(M_j = 1)
        \geq m (1-\eps) q_j
        \geq \frac{128L}{q_{\min}}
               \frac{15}{16} q_{\min}
        = 120L \;.
    \]
    The multiplicative Chernoff bound (\cref{fact:chernoff}) then gives $\Pr(N_j < 60 L) \leq e^{-15 L} \leq \frac{\delta}{4d}$.
    Conditional on $N_j = k$, the revealed $j$-th coordinates are independent draws from $(X_j \mid M_j=1)$; to see this, first condition on exactly which $k$ samples reveal their $j$-th coordinate, and note that the observed joint distribution of these $j$-th coordinates is the same for any such conditioning due to independence.
    Therefore, letting $B_j$ be the number of revealed $j$-th coordinates that fall within $[\mu_j - 1, \mu_j + 1]$, Hoeffding's inequality (\cref{fact:hoeffding}) along with \cref{eq:distanceFromMean} gives
    \begin{equation*}
        \Pr\inparen{
            B_j \leq \frac{N_j}{2}
            \given N_j = k
        }
        \leq 2e^{-k/50},
        \qquad\text{therefore}\qquad
        \Pr\inparen{
            B_j \leq \frac{N_j}{2}
            \given N_j \geq 60 L
        }
        \leq 2e^{-6L/5}
        \leq \frac{\delta}{2d} \;.
    \end{equation*}
    Since $\Pr(N_j < 60 L) \leq \frac{\delta}{4d}$, overall we obtain that $\Pr(B_j > N_j / 2) \geq 1 - \delta/d$ via a union bound. 
    On the event $\inbrace{B_j > N_j / 2}$, the median $\hmu^{(0)}_j$ along the $j$-th coordinate also lies in $[\mu_j - 1, \mu_j + 1]$. Hence, the lemma follows by a union bound over the $d$ coordinates.
\end{proof}

Combining the above establishes the correctness of our algorithm's first phase.

\begin{lemma}[Initialization] \label{lem:initialization}
    Suppose that $0 < \eps \leq q_{\min}/16$. With probability at least $1 - \delta/2$, the estimates $\inbrace{\hq_j}_{j \in [d]}$ and initialization $\hmu^{(0)}$ of \cref{alg:meanEstimation} satisfy
    \[
        \max_{j \in [d]} \abs{
            \frac{\hq_j}{q_j} - 1
        } 
        \leq \frac{2\eps}{q_{\min}} 
        \leq \frac{1}{8}
        \qquadand
        \norm{\hmu^{(0)} - \mu}_\infty \leq 1 \;.
    \]
\end{lemma}
\begin{proof}
    The algorithm uses $n_1 \coloneq \ceil{\log(16d/\delta)/(2\eps^2)}$ samples to compute the empirical estimators $\inbrace{\hq_j}_{j \in [d]}$. Hence, \cref{lem:frequencyEstimation} gives that, with probability $1 - \delta/4$, for all $j \in [d]$,
    \[
        \abs{\hq_j - q_j}
        \leq \eps + \sqrt{
            \frac{\log(8 d / \delta)}{2 n_1}
        }
        \leq 2 \eps \;,
    \]
    and thus
    \[
        \abs{\hat q_j/q_j - 1} 
        \leq \frac{2 \eps}{q_j}
        \leq \frac{2 \eps}{q_{\min}}
        \leq \frac{1}{8} \;,
    \]
    giving the first claim. For the second claim, note that $\eps \leq q_{\min}/16$ and $q_{\min} \leq 1$ give
    \[
        n_1 \geq \frac{
            128 \log(16 d / \delta)
        }{
            q_{\min}
        } \;,
    \]
    hence \cref{lem:median} applies, so the second claim also holds with probability $1 - \delta / 4$.
    A union bound now proves the lemma.
\end{proof}

\subsection{Refining the Warm-Start Center}
Our median warm-start guarantees that $\norm{\hmu^{(0)} - \mu}_\infty \leq 1$ (\cref{lem:initialization}), however in the worst case $\norm{\hmu^{(0)} - \mu}_2 \asymp \sqrt{d}$. 
As discussed in \cref{sec:overview}, we need to refine this warm-start to obtain some $\hmu^{(T)}$ that is sufficiently close to $\mu$; to do this, we repeatedly run the algorithm of \cref{fact:robustCovariance} to obtain increasingly accurate estimates of the true mean $\mu$.
\Cref{lem:refine} below shows that each iteration of this procedure decreases the distance to $\mu$ by a constant factor, down to distance $O(\sqrt{\eps / q_{\min}})$.
For technical reasons, our lemma statement and proof below differ somewhat from the discussion in \cref{sec:overview} (specifically, there we assumed that $Q$ was known exactly, and each revelation probability was at least a constant), however the main intuition remains.
In all that follows, we let $\eps_0$ be the smallest of the positive constants whose existence is guaranteed by \cref{fact:robustCovariance,fact:robustGaussian} (in this second phase of our algorithm we only use \cref{fact:robustCovariance}, but the next phase will require \cref{fact:robustGaussian}). 

\begin{lemma}[One refinement step] \label{lem:refine}
    Suppose that $\eps \in (0, \eps_0)$.
    Let $\hmu \in \R^d$ be such that $\norm{\hmu - \mu}_2 \leq R$ for some $R > 0$.
    Further, assume that $\inbrace{\hq_j}_{j \in [d]}$ satisfy $\abs{\hat q_j/q_j - 1} \leq \lambda \leq 1/8$ for all $j \in [d]$, and let $\hQ \coloneq \diag(\hq)$.
    Define the random variable
    \[
        V \coloneq \hat Q^{-1/2}\inparen{M \odot (X - \hmu)} \;.
    \]
    Finally, define $\bar\sigma \coloneq 2(1 + R)$. Consider running $\cA_{\mathrm{cov}}$ of \cref{fact:robustCovariance} on independent copies of $V$ with contamination parameter $\eps$, covariance bound $\bar\sigma$, and failure probability $\delta \in (0,1)$, and let $\hm$ be the output.
    If 
    \[
        \hmu' \coloneq \hmu + \hQ^{-1/2} \hm \;,
    \]
    then with probability at least $1 - \delta$,
    \begin{align*}
        \norm{\hmu' - \mu}_2
        & \leq \frac{
            \lambda
        }{
            1 - \lambda
        } \norm{\hmu - \mu}_2
        + O\inparen{
            \sqrt{
                \frac{\eps}{q_{\min}}
            }
        }(1 + R), \quadand \\
        \norm{Q^{1/2}(\hmu '- \mu)}_2
        & \leq \frac{
            \lambda
        }{
            1 - \lambda
        } \norm{
            Q^{1/2}(\hmu - \mu)
        }_2
        + O(\sqrt\eps)(1 + R).
    \end{align*}
\end{lemma}
\begin{proof}
    Write $e \coloneq \mu - \hmu$ for brevity, so that $\norm{e}_2 \leq R$. Further, write $D_M \coloneq \diag(M)$, so that $V = \hQ^{-1/2} D_M (X - \hmu)$.
    When $M$ is drawn from the MCAR component, independence of $M$ and $X$ implies
    \[
        m \coloneq \E V = \hat Q^{-1/2} Q e \;.
    \]
    Further, since $\Exp\insquare{(X - \mu)(X - \mu)^\top} = I_d$, it follows that $\Exp\insquare{(X - \hmu)(X - \hmu)^\top} = I_d + e e^\top \preceq (1 + R^2) I_d$.
    Hence, when $M$ is drawn from the MCAR component, we have the following bound
    \begin{align*}
        \cov(V)
        &\preceq \Exp[V V^\top]
        = \hQ^{-1/2} \Exp\insquare{
            D_M (X - \hmu) (X - \hmu)^\top D_M
        } \hQ^{-1/2} \\
        &\preceq (1 + R^2) \hQ^{-1/2} \Exp[D_M^2] \hQ^{-1/2} \\
        &= (1 + R^2) \hQ^{-1/2} Q \hQ^{-1/2} \\
        &\preceq \frac{1 + R^2}{1 - \lambda} I_d
        \preceq \bar{\sigma}^2 I_d \;,
    \end{align*}
    where the second line uses independence of $X$ and $M$ under the MCAR masking, the third is because $M \in \inbrace{0, 1}^d$ implies $D_M^2 = D_M$, and the last is by the assumption on $\inbrace{\hq_j}_{j \in [d]}$.
    
    Therefore, by \cref{lem:huber}, the full law of $V$ can be viewed as a Huber mixture with $\eps$-contamination, whose clean component has mean $m$ and covariance $\preceq \bar{\sigma}^2 I_d$.
    Thus \cref{fact:robustCovariance} gives $\norm{\hat m - m}_2 \leq O(\bar\sigma \sqrt\eps)$ with probability $1 - \delta$. Condition on this event.
    The update satisfies
    \begin{align*}
        \mu - \hmu' 
        &= \mu - \hmu - \hQ^{-1/2} \hm
        = (I - \hQ^{-1} Q)e + \hQ^{-1} Q e - \hQ^{-1/2} \hm \\
        &= (I - \hQ^{-1} Q)e + \hQ^{-1/2} (m - \hm) \;.
    \end{align*}
    Here, $\norm{I - \hQ^{-1} Q}_{\op} \leq \lambda/(1 - \lambda)$ by the assumption on $\inbrace{\hq_j}_{j \in [d]}$, and similarly
    \[
        \norm{
            \hQ^{-1/2}
        }_{\op} \leq \frac{
            1
        }{
            \sqrt{(1 - \lambda) q_{\min}}
        }
        \qquadand
        \norm{
            Q^{1/2} \hQ^{-1/2}
        }_{\op} \leq \frac{
            1
        }{
            \sqrt{1 - \lambda}
        } \;.
    \]
    The lemma now follows by combining the above bounds with the triangle inequality and using $\bar\sigma = 2 (1 + R)$.
\end{proof}

Given the one-iteration guarantee of \cref{lem:refine}, it is now straightforward to bound the number of iterations required to reach distance $O(\sqrt{\eps / q_{\min}})$ from the true mean, and establish correctness of the second phase of our algorithm.

\begin{lemma}\label{lem:iteration}
    Assume that $\eps / q_{\min}$ is at most a sufficiently small positive constant and $\eps \in (0, \eps_0)$.
    Suppose that $\hmu^{(0)} \in \R^d$ and $\inbrace{\hq_j}_{j \in [d]}$ satisfy the guarantees of \cref{lem:initialization}, that is
    \[
        \norm{\hmu^{(0)} - \mu}_\infty \leq 1
        \qquadand
        \max_{j \in [d]} \abs{\frac{\hq_j}{q_j} - 1} \leq \lambda \leq 1/8
    \]
    Then, with probability at least $1 - \delta / 4$, the second phase of \cref{alg:meanEstimation} satisfies
    \[
        \norm{\mu - \hmu^{(k)}}_2 \leq R_k \;,\qquad
        \text{for all} \quad k = 0, 1, \ldots, T \;,
    \]
    with $R_k$ as in the algorithm's description. Furthermore, the final center $\tmu \coloneq \hmu^{(T)}$ satisfies
    \[
        \norm{\mu - \tmu}_2 \leq 1
        \qquadand
        \norm{Q^{1/2}(\mu - \tmu)}_2 \leq O(\sqrt\eps) \;.
    \]
\end{lemma}
\begin{proof}
    \cref{alg:meanEstimation} runs the update of \cref{lem:refine} for $T \coloneq \ceil{\log_2(2\sqrt d)} + \ceil{\log_{16}(1/\eps)}$ rounds, each with sample size $n_2$.
    The sample size is sufficiently large so that, by the guarantee of \cref{fact:robustCovariance}, conditional on all preceding rounds succeeding, each round fails with probability at most $\delta / (4T)$; hence all rounds succeed with probability at least $1 - \delta / 4$.
    For $\eps / q_{\min}$ sufficiently small, the coefficient $O(\sqrt{\eps/q_{\min}})$ in \cref{lem:refine} is at most $1/4$.
    We show the first claim by induction. The base case holds by the assumption on $\hmu^{(0)}$. 
    For the inductive step, assume $\norm{\mu - \hmu^{(k)}}_2 \leq R_k$ holds for some $k$. Then the guarantee of \cref{lem:refine} and the assumption $\lambda \leq 1/8$ give
    \[
        \norm{\mu - \hmu^{(k + 1)}}_2
        \leq R_k/7 + (1 + R_k)/4
        \leq R_k/2 + 1/4 = R_{k + 1} \;,
    \]
    which completes the induction. The identity $R_k = 2^{-k}(\sqrt d - 1/2) + 1/2$ shows that $R_k \leq 1$ after $K_1 \coloneq \ceil{\log_2(2\sqrt d)}$ rounds.

    For the last claim, let $W_k \coloneq \norm{Q^{1/2}(\mu - \hmu^{(k)})}$. Since $\norm{Q}_{\op} \leq 1$ and $\norm{\mu - \hmu^{(K_1)}}_2 \leq 1$, it follows that $W_{K_1} \leq 1$. Hence, for $k \geq K_1$, the guarantee of \cref{lem:refine} gives $W_{k + 1} \leq W_k/7 + O(\sqrt\eps)$. Therefore, after another $K_2 \coloneq \ceil{\log_{16}(1/\eps)}$ rounds,
    \[
        W_{K_1 + K_2}
        \leq 7^{-K_2} 
        + O(\sqrt\eps) \sum_{i = 0}^{K_2 - 1} 7^{-i}
        \leq O(\sqrt\eps) \;.
    \]
    since $7^{-K_2} \leq \sqrt\eps$ and the geometric sum is at most a constant.
\end{proof}

\subsection{Gaussian Completion and Recovery}
So far, we have established how to obtain an $O(\sqrt{\eps / q_{\min}})$-accurate estimate of $\mu$. To improve upon this, as discussed in \cref{sec:overview}, we need to exploit the Gaussian structure of our data, and in particular we will rely on the algorithm of \cref{fact:robustGaussian}.
The key idea here is to \emph{impute} the missing coordinates of a sample $X$ with the corresponding coordinates of an independent draw from $\cN(\tmu, I_d)$.
In \cref{lem:completion,cor:completedHuber} below, we show that this completion can be viewed \emph{exactly} as sampling from a Huber mixture $(1 - \rho)\cN(\nu, I_d) + \rho B$, where $B$ is an arbitrary distribution and $\nu$ is such that $\nu - \tmu$ is a rescaled version of the direction $\mu - \tmu$.
Hence, we can indeed run the algorithm of \cref{fact:robustGaussian} on our imputed samples to obtain an estimate of the direction $\mu - \tmu$, which we can use to compute the final output of \cref{alg:meanEstimation}.
Below, we prove that this Huber view of the distribution of completed samples is indeed valid.

\begin{lemma}[Gaussian completion] \label{lem:completion}
    Let $M \in \inbrace{0, 1}^d$ be drawn from the MCAR law and $Q = \diag(q)$. Fix $\tmu \in \R^d$, set $e \coloneq \mu - \tmu$ and $\nu \coloneq \tmu + Q e$, and draw independent $X \sim \cN(\mu, I_d)$ and $G \sim \cN(0, I_d)$. Define
    \[
        \tX \coloneq \tmu + M \odot (X - \tmu) + (1 - M) \odot G \;.
    \]
    Then the density $f(x)$ of $\tX$ satisfies
    \[
        f(x) \geq \exp\inparen{
            -\frac{1}{2} \sum_j q_j (1 - q_j) e_j^2
        } \phi(x - \nu) \;,
    \]
    where $\phi$ is the density of $\cN(0, I_d)$.
\end{lemma}
\begin{proof}
    For fixed $M$, the completed coordinates $j \in [d]$ are independent unit-variance Gaussians, with mean $\mu_j$ if $M_j = 1$ and mean $\tmu_j$ when $M_j = 0$.
    Hence, defining $D_M \coloneq \diag(M)$ and $\delta_M \coloneq (D_M - Q) e$, it follows that $\tX \mid M \sim \cN(\tmu + D_M e, I_d) = \cN(\nu + \delta_M, I_d)$, where we used our definitions for $e$ and $\nu$. 
    Therefore, $f(x) = \Exp_M \phi(x - \nu - \delta_M)$, which implies
    \[
        \frac{
            f(x)
        }{
            \phi(x - \nu)
        }
        = \Exp_M \exp\inparen{
            \inangle{x - \nu, \delta_M} 
            - \frac{1}{2} \norm{\delta_M}_2^2
        }
        \geq \exp\inparen{
            - \frac{1}{2} \Exp_M \norm{\delta_M}_2^2
        } \;,
    \]
    where we used Jensen's inequality and the fact that $\Exp_M \delta_M = \Exp_M (D_M - Q) e = 0$. To conclude, note that $\norm{\delta_M}_2^2 = \sum_j (M_j - q_j)^2 e_j^2$, hence $\Exp_M \norm{\delta_M}_2^2 = \sum_j q_j (1 - q_j) e_j^2$ as desired.
\end{proof}

\begin{corollary}[The completed distribution] \label{cor:completedHuber}
    With the notation of \cref{lem:completion}, there exists some distribution $B$ on $\R^d$ such that, under the full realizable masking, $\tX \sim (1 - \rho)\cN(\nu, I_d) + \rho B$, where
    \[
        \rho \leq \eps + \frac{1}{2} \sum_j q_j(1 - q_j)e_j^2
        \leq \eps + \frac12 \norm{Q^{1/2} e}_2^2 \;.
    \]
\end{corollary}
\begin{proof}
    By \cref{lem:completion}, under the MCAR masking, there exists some distribution $H$ on $\R^d$ such that $\tX \sim s \cN(\nu, I_d) + (1 - s)H$, where $s \coloneq \exp(-\frac{1}{2} \sum_j q_j(1 - q_j)e_j^2)$.
    Hence, by \cref{lem:huber}, under the full realizable masking, there exists some other distribution $H'$ such that $\tX \sim (1 - \eps)(s \cN(\nu, I_d) + (1 - s)H) + \eps H'$.
    The full completed law therefore has Gaussian mass at least $(1 - \eps)s$, so the claim holds with $\rho = 1 - (1 - \eps)s \leq \eps + 1 - s$.
    To complete the proof, note that $1 - s \leq \frac{1}{2} \sum_j q_j(1 - q_j)e_j^2$ by the inequality $1 - e^{-z} \leq z$ and the definition of $s$.
\end{proof}

Note that, in \cref{cor:completedHuber}, the contamination scale $\rho$ depends on the quality of our initial estimate $\tmu$. Since the algorithm of \cref{fact:robustGaussian} only guarantees error $O(\rho)$, to obtain an overall error of $O(\eps)$, we need to ensure $\rho = O(\eps)$ or equivalently $\norm{Q^{1/2} e}_2 = O(\sqrt\eps)$.
This is precisely what we established in \cref{lem:iteration}. Hence, it is now straightforward to prove the correctness of the third and last phase of \cref{alg:meanEstimation}.

\begin{lemma} \label{lem:recovery}
    Suppose that $\eps/q_{\min}$ is at most a sufficiently small positive constant, and $\eps \in (0, \eps_0)$. Assume that $\tmu \in \R^d$ and $\inbrace{\hq_j}_{j \in [d]}$ satisfy the guarantees of \cref{lem:initialization,lem:iteration}. 
    Then the third phase of \cref{alg:meanEstimation} computes $\hmu \in \R^d$ such that, with probability at least $1 - \delta / 4$,
    \[
        \norm{\hmu - \mu}_2 \leq O\inparen{
            \frac{\eps}{q_{\min}}
        } \;.
    \]
\end{lemma}
\begin{proof}
    By \cref{lem:completion,cor:completedHuber}, the samples $\inbrace{\tX^{(i)}}_{i \in [n_3]}$ used by the algorithm are \iid\ from a mixture $(1 - \rho) \cN(\nu, I_d) + \rho B$, with $\nu = \tmu + Q (\mu - \tmu)$ and $\rho \leq \eps + \frac{1}{2} \norm{Q^{1/2} (\mu - \tmu)}_2^2$.
    The guarantee of \cref{lem:iteration} implies that $\rho \leq O(\eps)$. 
    For $\eps/q_{\min}$ sufficiently small, $\rho$ is below $\eps_0$, and the sample size $n_3$ used by the algorithm is such that the guarantee of \cref{fact:robustGaussian} holds with probability at least $1 - \delta / 4$. 
    Hence, with this probability, the call to $\cA_{\mathrm{Gauss}}$ returns $\tnu$ such that $\norm{\tnu - \nu}_2 \leq O(\eps)$.
    
    To complete the proof, recall that the algorithm returns $\hmu \coloneq \tmu + \hQ^{-1} \inparen{\wt\nu - \tmu}$, and since $\nu = \tmu + Q (\mu - \tmu)$, straightforward computations give
    \[
        \hmu - \mu = \hQ^{-1} (\tnu - \nu)
        + (\hQ^{-1} Q - I) (\mu - \tmu) \;.
    \]
    By the guarantee of \cref{lem:initialization}, it follows that $\norm{\hQ^{-1}}_\op \leq O(1 / q_{\min})$ and $\norm{\hQ^{-1} Q - I}_\op \leq O(\eps / q_{\min})$, while the guarantee of \cref{lem:iteration} gives $\norm{\mu - \tmu}_2 \leq O(1)$. Hence, the lemma follows by an application of the triangle inequality and the fact that $\norm{\tnu - \nu}_2 \leq O(\eps)$ by our conditioning event.
\end{proof}

\subsection{Putting Everything Together}
Having established the correctness of all three phases of \cref{alg:meanEstimation}, it is now straightforward to prove our upper bound for Gaussian mean estimation under realizable contamination.

\begin{proof}[Proof of \cref{thm:meanEstimationUB}]
    We run \cref{alg:meanEstimation}, pre-processing all samples it receives by drawing independent noise $Z \sim \cN(0, \Lambda I_d - \Sigma)$, adding it to the revealed coordinates only, and dividing by $\sqrt{\Lambda}$.
    By \cref{lem:normalization}, all samples \cref{alg:meanEstimation} receives are masked samples from $\cN(\frac{\mu}{\sqrt{\Lambda}}, I_d)$.
    By \cref{lem:initialization,lem:iteration,lem:recovery} and a union bound, all three phases of \cref{alg:meanEstimation} succeed with probability at least $1 - \delta$.
    On this event, \cref{alg:meanEstimation} returns $\hmu$ such that $\norm{\hmu - \frac{\mu}{\sqrt{\Lambda}}}_2 \leq O(\eps / q_{\min})$.
    Multiplying the output of \cref{alg:meanEstimation} by $\sqrt{\Lambda}$ then gives the distance bound.
    As for the sample complexity, it follows immediately by the description of \cref{alg:meanEstimation}.
\end{proof}

\begin{remark}[Mean estimation under bounded covariance]
    Note that phases 1 and 2 of \cref{alg:meanEstimation} already achieve $O(\sqrt{\eps / q_{\min}})$ error; phase 3 is only required to bring the error down to $O(\eps / q_{\min})$.
    In fact, only phase 3 of the algorithm relies crucially on Gaussianity; indeed, let $X$ have an arbitrary distribution with mean $\mu$ and covariance $\cov(X) \preceq \Lambda I_d$, where $\Lambda > 0$ is known, and suppose $X$ is observed through an $\eps$-admissible kernel.
    If $\eps/q_{\min}$ is at most a sufficiently small positive constant, then we can still apply phases 1 and 2 of \cref{alg:meanEstimation} to the re-scaled vector $W \coloneq X/(2\sqrt{\Lambda})$.
    This would give an estimate $\tmu$ such that
    \begin{equation} \label{eq:boundedCovarianceGuarantee}
        \norm{2\sqrt{\Lambda}\,\tmu - \mu}_2
        \leq O\inparen{\sqrt{\frac{\Lambda\eps}{q_{\min}}}} \;,
    \end{equation}
    with probability at least $1 - \delta$, using the same sample sizes and running in polynomial time. As discussed in \cref{subsec:relatedWorks}, this result has already been established in \cite{hu2021robust} and \cite{ma2024estimation}.

    To see why the claim holds, write $\nu \coloneq \mu/(2\sqrt{\Lambda})$.
    Our rescaling guarantees $\cov(W) \preceq I_d/4$, hence, Chebyshev's inequality and \cref{lem:huber} give
    \[
        \Pr\inparen{\abs{W_j - \nu_j} > 1 \given M_j = 1}
        \leq \frac{1}{4} + \frac{1}{15}
        < \frac{2}{5} \;.
    \]
    This is exactly \cref{eq:distanceFromMean} in the proof of \cref{lem:median}, which is the only place in the proof where Gaussianity is used.
    Otherwise, the proofs of \cref{lem:median,lem:initialization} apply unchanged.
    The proof of \cref{lem:refine} also applies: for any center $\hmu \in \R^d$,
    \[
        \Exp\insquare{(W - \hmu)(W - \hmu)^\top}
        = \cov(W) + (\nu - \hmu)(\nu - \hmu)^\top
        \preceq \inparen{1 + \norm{\nu - \hmu}_2^2} I_d \;,
    \]
    which is the only second-moment bound used there.
    Consequently, \cref{lem:iteration} gives
    $\norm{Q^{1/2}(\tmu - \nu)}_2 \leq O(\sqrt{\eps})$.
    The claimed bound in \cref{eq:boundedCovarianceGuarantee} then follows from $Q \succeq q_{\min} I_d$ and rescaling.
\end{remark}

\section{Lower Bound for Sub-Gaussian Linear Regression} \label{sec:regressionLB}
We now shift our attention to the linear regression setting, given by \cref{eq:featureDistributionAssumptions,eq:responseDistributionAssumptions}. Recall that the samples $(X, Y)$ are not directly observed, but rather the features $X$ are masked by an $\eps$-admissible kernel $K(\cdot \mid X, Y) \in \Delta(2^{[d]})$, while the response $Y$ is always revealed.

Our first result extends our mean estimation lower bound (\cref{thm:meanEstimationLB}) to our (partially) masked regression model, establishing that, for some sufficiently small constant $c > 0$, any estimator achieving accuracy $\alpha < c \tau \eps$ requires at least $e^{\Omega(d \tau^2 \eps^2/\alpha^2)}$ samples.
Formally, we have the following.

\begin{theorem} \label{thm:regressionLB}
    Let $d \geq 2$, $n \in \N^*$, $\eps \in (0, 1]$ and $\tau > 0$.
    For any estimator $\wh{\beta} \colon (\R_\star^d \times \R)^n \to \R^d$, there exists a regression model defined by
    some distribution over $X \in \R^d$ satisfying \cref{eq:featureDistributionAssumptions} for constant $\sigma, \lambda > 0$, 
    some noise distribution over $Z \in \R$ satisfying \cref{eq:responseDistributionAssumptions},
    some $\eps$-admissible kernel $K(\cdot \mid X, Y)$ and 
    some parameter vector $\beta \in \R^d$ with $\norm{\beta}_2^2 \in (\tau^2/8, \tau^2/4)$, such that, 
    if $\cR$ is the distribution over $\R_\star^d \times \R$ obtained by applying $K(\cdot \mid X, Y)$ to a sample $(X, Y)$ from the regression model, then
    \[
        \Pr_{\cR^{\otimes n}} \inparen{
            \norm{\wh{\beta} - \beta}_2
            \geq c \tau \eps \min\inbrace{
                1,
                \sqrt{\frac{d}{\log(16 n)}}
            }
        }
        \geq \frac{3}{8} \;,
    \]
    where $c > 0$ is some universal constant. Moreover, the MCAR component of $K(\cdot \mid X, Y)$ is uniform masking.
\end{theorem}

We have already discussed our construction in detail in \cref{sec:overview}; below, we follow along the footsteps of that discussion and formally prove the desired bound.

\begin{proof}[Proof of \cref{thm:regressionLB}]
    We adopt the notation of the prevailing discussion. We let $0 < r \leq \eps/(32 \sqrt{3})$ be a parameter to be chosen at the end, and fix some $t \in \inbrace{-r, r}$ throughout.

    \paragraph{The construction.}
    Following our discussion in \cref{sec:overview}, we define the mutually independent random variables
    \[
        U \sim \unif\insquare{-\sqrt{3}, \sqrt{3}}, \qquad
        H \sim \cN(0, I_m + v_m v_m^\top), \qquad
        Z \sim \cN(0, \tau^2/4) \;,
    \]
    and our regression construction is given by
    \begin{gather}
        X^t_0 \coloneq U \;, \qquad
        X_{1:m}^t \coloneq t U v_m + H \;, \qquad
        \beta^t \coloneq \frac{\tau}{2 \sqrt{2}}(-t, v_m) \;,  \notag\\
        Y^t \coloneq \inangle{\beta^t, X^t} + Z 
        = \frac{\tau}{2 \sqrt{2}} \inangle{H, v_m} + Z
        \sim \cN(0, \tau^2/2) \;. \label{eq:regressionConstruction}
    \end{gather}
    It is clear that $(X^t, Y^t)$ defined above satisfy \cref{eq:responseDistributionAssumptions} and $\norm{\beta^t}_2^2 = \frac{\tau^2}{8}(1 + t^2) \in (\tau^2 / 8, \tau^2 / 4)$, as desired.
    To ensure the validity of our construction, we need to show that they also satisfy \cref{eq:featureDistributionAssumptions}, \ie, that the feature distribution is centered, sub-Gaussian and satisfies a covariance lower bound.
    This follows straightforwardly from our above construction; we formally show it at the end of this proof.

    \paragraph{The masking kernel.}
    Our discussion in \cref{sec:overview} motivates the following approach. First, define the random vector
    \begin{equation} \label{eq:Wdefinition}
        W^t \coloneq X^t_{1:m} - \frac{\sqrt{2} Y^t}{\tau} v_m \;.
    \end{equation}
    By \cref{eq:regressionConditionalDistribution,eq:regressionConditionalCovariance,eq:regressionConditionalExpectation}, it follows that
    \begin{equation} \label{eq:Wdistribution}
        (W^t \mid U) \sim \cN(t U v_m, I_m) \;.
    \end{equation} 
    In particular $W^t \,\indep\, Y^t \;\vert\; U$.
    For any $u \in [-\sqrt{3}, \sqrt{3}]$, let $\bar{K}_{t, u}$ be the masking kernel guaranteed to exist by \cref{lem:tvDistanceBound} for the distribution $\cN(t u v_m, I_m)$ and for radius $r \abs{u} \leq \eps/32$.
    Then, we define our full masking kernel $K_t(\cdot \mid X^t, Y^t)$ as follows:
    \begin{enumerate}
        \item Mask $X_0^t$ with probability $1/2$ independently of the other coordinates.
        \item Compute $u = X_0^t$ and $W^t$, draw $S \sim \bar{K}_{t, u}(\cdot \mid W^t)$, and mask $X^t_{1:m}$ by revealing only the coordinates of $S$.
    \end{enumerate}
    By the guarantee of \cref{lem:tvDistanceBound}, the kernel $\bar{K}_{t, u}$ satisfies $\bar{K}_{t, u}(S' \mid W^t) \geq (1 - \eps) 2^{-m}$ for all $S' \subseteq [m]$. Hence, the kernel $K_t(\cdot \mid X^t, Y^t)$ we defined satisfies, for any $S \subseteq \inbrace{0} \cup [m]$,
    \begin{equation*}
        K_t(S \mid X^t, Y^t)
        = \frac{1}{2} \bar{K}_{t, u}(S \cap [m] \mid W^t)
        \geq \frac{1}{2} (1 - \eps) 2^{-m}
        = (1 - \eps) 2^{-d} \;,
    \end{equation*}
    which implies that $K_t(\cdot \mid X^t, Y^t)$ is $\eps$-admissible, and we can take its MCAR component to be uniform masking, as desired.

    \paragraph{Bounding the TV distance.}
    Having completed the description of our construction, we now need to show a TV distance bound between our masked distributions and convert it into a minimax lower bound.
    For this, we will use a coupling argument (see \cref{fact:tv}(iv)). Let $(X^{t, \star}, Y^t) \in \R^d_\star \times \R$ be the random variables obtained by applying the kernel $K_t(\cdot \mid X^t, Y^t)$ to $(X^t, Y^t)$, and let $\cR_t$ be their law. We construct a coupling of $\cR_r$ and $\cR_{-r}$ as follows.
    
    \begin{enumerate}
        \item Draw $\tU \sim \unif[-\sqrt{3}, \sqrt{3}]$ and $\tY \sim \cN(0, \tau^2/2)$ independently.
        \item Conditional on $\tU$, consider the distributions obtained by applying $\bar{K}_{t, \tU}$ to $\cN(t \tU v_m, I_m)$ for $t \in \inbrace{-r, r}$, and draw $(\tW^{r, \star}, \tW^{-r, \star})$ from the optimal coupling between those distributions, so that, by the guarantee of \cref{lem:tvDistanceBound}, 
        \[
            \Pr\inparen{
                \tW^{r, \star} \neq \tW^{-r, \star}
                \given \tU
            }
            \leq 4 e^{- c m \eps^2 / (r \tU)^2} 
            \leq 4 e^{- c m \eps^2 / (3 r)^2}
        \]
        for some absolute constant $c > 0$.
        \item Let $\tX^{t, \star}_{1:m}$ be masked on the same coordinates as $\tW^{t, \star}$ and equal to $\tW^{t, \star} + \frac{\sqrt{2} \tY}{\tau} v_m$ on the other coordinates.
        \item With independent probability $1/2$, let $\tX^{t, \star}_0 = \tU$, otherwise let $\tX^{t, \star}_0$ be masked, for both $t \in \inbrace{-r, r}$.
        \item Return $\inparen{(\tX^{r, \star}, \tY),\, (\tX^{-r, \star}, \tY)}$.
    \end{enumerate}

    By our above construction and \cref{eq:regressionConstruction,eq:Wdefinition,eq:Wdistribution}, it follows that $(\tX^{t, \star}, \tY)$ has the same law as $(X^{t, \star}, Y^t)$ for both $t \in \inbrace{-r, r}$, so the above indeed defines a valid coupling.
    By definition of the coupling, it follows that $(\tX^{r, \star}, \tY) \neq (\tX^{-r, \star}, \tY)$ if and only if $\tW^{r, \star} \neq \tW^{-r, \star}$. Therefore,
    \begin{equation*}
         \tv\inparen{
            \cR_r, \cR_{-r}
        }
        \leq \Pr\inparen{
            (\tX^{r, \star}, \tY) \neq (\tX^{-r, \star}, \tY)
        }
        = \Pr\inparen{
            \tW^{r, \star} \neq \tW^{-r, \star}
        }
        \leq 4 e^{- c m \eps^2 / (3 r)^2} \;,
    \end{equation*}
    yielding the desired TV distance bound. To convert this into a minimax lower bound, since $\norm{\beta^r - \beta^{-r}} = \tau r / \sqrt{2}$, by \cref{fact:tv}(iii) and \cref{cor:estTest} we have
    \begin{equation*}
        \max_\pm \Pr_{\cR_{\pm r}^{\otimes n}} \inparen{
            \norm{\hat{\beta} - \beta^{\pm r}}_2 \geq \frac{\tau r}{2 \sqrt{2}}
        }
        \geq \frac{
            1 - 4 n e^{- c m \eps^2 / (3 r)^2}
        }{
            2
        } \;.
    \end{equation*}
    Picking $r = \frac{\eps}{96} \min\inbrace{1, \sqrt{\frac{c d}{\log (16 n)}}}$ makes the right-hand side at least $3/8$ and yields the desired bound.

    \paragraph{The feature distribution.}
    The only claim we have yet to show is the covariance lower bound and the sub-Gaussianity of the distribution over $X$ we constructed. Since $\Exp U = 0$ and $\Exp H = 0$, it is immediate that $X$ is centered. 
    For the covariance lower bound, since $\Exp U^2 = 1$, it is easy to see that
    \begin{equation*}
        \Sigma_t
        \coloneq \Exp X X^\top
        = \begin{pmatrix}
            1 & t v_m^\top \\
            t v_m & I_m + (1 + t^2) v_m v_m^\top
        \end{pmatrix} \;.
    \end{equation*}
    On vectors of the form $(0, w)$ with $w \perp v_m$, this matrix acts as the identity, so it has $d-2$ eigenvalues equal to $1$ on this subspace.
    On the remaining two-dimensional subspace, \ie\ the subspace generated by $(1, 0)$ and $(0, v_m)$, the matrix acts as $\bigl(\begin{smallmatrix}1 & t \\ t & 2 + t^2\end{smallmatrix}\bigr)$, whose determinant is $2$ and whose trace is $3 + t^2 \leq 13/4$.
    Hence, the matrix has two more eigenvalues in this subspace, which have product $2$ and sum at most $13/4$, and therefore must lie between $1/2$ and $4$.
    This implies $(1/2) I_d \preceq \Sigma_t \preceq 4 I_d$, giving the covariance lower bound for $\lambda = 1/2$.
    
    Finally, to verify sub-Gaussianity, it suffices to show an MGF upper bound for $X^t$ (\cref{fact:subGaussianBounds}). Observe that, for any $s \in \R$, since $\Exp U^k$ is $0$ for odd $k$ and $3^{k/2} / (k+1)$ for even $k$,
     \[
        \Exp\insquare{e^{s U}}
        = \sum_{k = 0}^{\infty} \frac{3^k s^{2 k}}{(2 k + 1)!}
        \leq \sum_{k = 0}^{\infty} \frac{s^{2 k}}{2^k k!}
        = e^{s^2/2} \;,
    \]
    where we used $(2k+1)! \geq 6^k k!$, which follows by a simple induction. Turning to the MGF of $X^t$, for any $a = (a_0, a') \in \R \times \R^m$ and $s \in \R$, independence of $U$ and $H$ gives
    \begin{align*}
        \Exp\insquare{e^{s \inangle{X^t, a}}}
        &= \Exp\insquare{e^{s(a_0 + t \inangle{a', v_m})U}}
        \Exp\insquare{e^{s \inangle{H, a'}}} \\
        & \leq \exp\inparen{
            \frac{s^2}{2} \inparen{
                a_0 + t \inangle{a', v_m}
            }^2
        }
        \exp\inparen{
            \frac{s^2}{2}\inparen{
                \norm{a'}_2^2 + \inangle{a', v_m}^2
            }
        } \\
        &= \exp\inparen{
            \frac{s^2}{2} \inparen{
                a_0^2
                + 2 a_0 t \inangle{a', v_m}
                + \inparen{
                    \norm{a'}_2^2 + (1 + t^2) \inangle{a', v_m}^2 
                }
            }
        }
        = \exp\inparen{\frac{s^2}{2} a^\top \Sigma_t a} \;.
    \end{align*}
    Since $\Sigma_t \preceq 4 I_d$, the above is at most $\exp(2 s^2 \norm{a}_2^2)$, hence $X^t$ is $\sigma$-sub-Gaussian for constant $\sigma$.
\end{proof}

\section{Polynomial-Time Upper Bound for Linear Regression} \label{sec:regressionUB}
We consider the same linear regression model as in the preceding section, characterized by \cref{eq:featureDistributionAssumptions,eq:responseDistributionAssumptions}.
As before, we consider that the features $X \in \R^d$ are masked by an $\eps$-admissible kernel $K(\cdot \mid X, Y)$, while the response $Y$ is always observed.
For our upper bounds, we will assume that the MCAR component of $K(\cdot \mid X, Y)$ reveals each coordinate $j \in [d]$ of $X$ \emph{independently} with some unknown probability $q_j$, and we define $q_{\min} \coloneq \min_j q_j > 0$.
That is, our masking kernel is essentially an $\eps$-corrupted version of the missingness model used by \cite{loh2011high} for the same linear regression problem.

Our first positive result for masked linear regression is that, treating all other parameters as constants for now, we can estimate the true parameter vector $\beta \in \R^d$ up to accuracy $O((\tau + B) \sqrt{\eps})$ in polynomial time.
In contrast to our results for Gaussian mean estimation (\cref{sec:meanEstimationLB,sec:meanEstimationUB}), this represents a gap from the $\Omega(\tau \eps)$ lower bound of \cref{sec:regressionLB}; in \cref{sec:polySampleRegressionUB}, we show that this gap is not statistical, and in particular, it is possible to achieve $O((\tau + B) \eps \log \nfrac{e}{\eps})$ accuracy using polynomially many samples. 
Whether this accuracy is achievable in polynomial time -- as in the mean estimation setting -- remains an interesting open question.
Formally, we show the following.

\begin{theorem} \label{thm:regressionUB}
    There exists an algorithm (\cref{alg:regression}) that takes as input $\delta \in (0, 1/2]$ and the parameters $\sigma, \lambda, \tau, B, \eps$ of our masked regression model, draws $n$ independent masked samples for
    \[
        n = \wt O\inparen{
            \frac{\sigma^2 d}{\lambda \eps}
            \log\frac{2}{\delta}
        } \;,
    \]
    runs in $\poly(n)$ time, and outputs $\wh\beta \in \R^d$ satisfying
    \[
        \norm{\wh\beta - \beta}_2
        \leq O\inparen{
            \frac{
                \sqrt\eps\, \sigma^2 (\tau + B)
            }{
                \lambda\, q_{\min}
            }
        }
    \]
    with probability at least $1 - \delta$.
\end{theorem}

Our algorithm is essentially robust projected stochastic gradient descent (PSGD) on the mean squared error loss.
The main challenge is that we cannot directly compute stochastic gradients to run PSGD, due to the missingness present in our data. \cite{loh2011high} overcome this by using the per-coordinate masking probabilities $q_1, \ldots, q_d$ to obtain an unbiased estimate of the gradient.
This is also our first step in computing a stochastic gradient, as we explain in \cref{subsec:correcting} below. 
However, this step alone is insufficient, since an $\eps$-fraction of our data is adversarially masked and could significantly bias our gradient estimate.
To fix this, we use tools from robust mean estimation to improve our initial stochastic gradient into one with controlled bias, and this allows us to show the desired convergence, as we show in \cref{subsec:psgd}.

\begin{algorithm}[h]
    \caption{Polynomial-time regression under realizable contamination} \label{alg:regression}
    \DontPrintSemicolon
    \SetCommentSty{emph}
    \KwIn{Contamination bound $\eps \in (0, 1]$, parameter bounds $B, \tau >0$, $\sigma \geq 1$, $\lambda \in (0, 1]$, failure probability $\delta \in (0, 1/2]$, and \iid\ sample access to $O = (M, M\odot X, Y)$.}
    \KwOut{Estimate $\wh\beta \in \R^d$}
    \BlankLine
    \tcp{Phase 1: Frequency Estimation}
    Draw $n_1 \coloneq \ceil{\frac{1}{2\eps}\log\frac{4d}{\delta}}$ independent samples, and set $\hq_j \coloneq \frac{1}{n_1}\sum_{i = 1}^{n_1}M_j^{(i)}$ for $j \in [d]$\;
    Set $\hq_{\min} \coloneq \min_{j \in [d]}\hq_j$ and $\omega_j \coloneq 1/\hq_j$ for $j \in [d]$\;
    \BlankLine
    \tcp{Phase 2: Projected Stochastic Gradient Descent}
    Set $\beta^{(0)} \coloneq 0$ and $T \coloneq \ceil{\frac{\sigma^2}{2\lambda}\log\frac{1}{\eps}}$\;
    \For{$k = 0, \ldots, T - 1$}{
        Draw $n_2 = \wt O\inparen{\frac{d}{\eps}\log\frac{4T}{\delta}}$ independent samples $\inbrace{O^{(i)}}_{i \in [n_2]}$ \;
        Compute $h_\omega(O^{(i)}; \beta^{(k)}) = A_\omega(O^{(i)})\beta^{(k)} - b_\omega(O^{(i)})$ via \cref{eq:unbiasedEstimators}\;
        Run $\cA_{\mathrm{cov}}$ of \cref{fact:robustCovariance} on $\inbrace{h_\omega(O^{(i)}; \beta^{(k)})}_{i \in [n_2]}$ with contamination bound $\eps$, covariance bound $s \coloneq \Theta(\sigma^2 (\tau + B) / \hq_{\min})$, and failure probability $\delta/(2T)$; let $\hat g_k$ be the output\;
        Update $\beta^{(k + 1)} \coloneq \Pi_B\inparen{\beta^{(k)} - \hat g_k/\sigma^2}$, where 
        $
            \Pi_B(v) = \begin{cases}
                v, & \norm{v}_2 \leq B \\
                B v / \norm{v}_2 & \text{otherwise}
            \end{cases}
        $ \;
    }
    \Return{$\wh\beta \coloneq \beta^{(T)}$}\;
\end{algorithm}

\subsection{Correcting for Missing Coordinates} \label{subsec:correcting}
As discussed in \cref{sec:overview}, following \cite{loh2011high}, we define $A_\omega(O) \in \R^{d \times d}$ and $b_\omega(O) \in \R^d$ as
\begin{equation} \label{eq:unbiasedEstimators}
    A_\omega(O)_{jk} \coloneq \begin{cases}
        \omega_j\omega_k V_jV_k, & j \neq k, \\
        \omega_j V_j^2, & j = k,
    \end{cases} \;,\qquad
    b_\omega(O)_j \coloneq \omega_j YV_j \;,
\end{equation}
for weights $\omega \in (0, \infty)^d$. Then, we define the gradient estimator
\begin{equation} \label{eq:gradientEstimator}
    h_\omega(O;w) \coloneq A_\omega(O)w - b_\omega(O) \;.
\end{equation}
Under the MCAR component only, since we assume that this component masks coordinates independently,
\begin{equation} \label{eq:correctedMoments}
    \Exp[V_jV_k] = q_jq_k\Sigma_{jk} \quad (j \neq k) \;, \qquad
    \Exp V_j^2 = q_j\Sigma_{jj} \;, \qquad
    \Exp[YV_j] = q_j(\Sigma\beta)_j \;.
\end{equation}
Consequently, the weights $\omega_j = 1 / q_j$ give $\Exp[A_\omega(O)] = \Sigma$ and $\Exp[b_\omega(O)] = \Sigma \beta$, yielding the unbiased gradient estimate $\Exp[h_\omega(O;w)] = \nabla \cL(w)$.
Since we do not precisely know the masking probabilities $q_j$, we need to use estimates $\hq_j$ computed from data, so our gradient estimator will be biased even under the MCAR component only. Hence, our first step is to bound the bias and second moment of our gradient estimates. The proof of the following lemma is given in \cref{subsec:regressionUBproofs}.

\begin{lemma}[Corrected Gradient Estimates] \label{lem:regressionScores}
    Suppose that $\hq \in (0, 1]^d$ satisfies $\abs{\hq_j/q_j - 1} \leq \eta \leq 1/4$ for all $j \in [d]$, and let $\omega_j \coloneq 1/\hq_j$.
    Under the MCAR component, for every $w \in \R^d$,
    \begin{enumerate}[label = (\roman*)]
        \item $
            \norm{
                \Exp h_\omega(O;w)-\Sigma(w - \beta)
            }_2
            \leq O\inparen{
                \eta \sigma^2 \inparen{
                    \norm{w}_2 + \norm{\beta}_2
                }
            }
        $, and
        \item $
            \Exp\insquare{
                h_\omega(O;w) h_\omega(O;w)^\top
            }
        \preceq O\inparen{
            \frac{
                \sigma^4 (\tau^2 + \norm{\beta}_2^2 + \norm{w}_2^2)
            }{
                q_{\min}^2
            }
        }\, I_d$.
    \end{enumerate}
\end{lemma}

\subsection{Projected Stochastic Gradient Descent} \label{subsec:psgd}
\Cref{lem:regressionScores} shows how to obtain gradient estimates with bounded bias under MCAR missingness only. As we discussed, we cannot directly use those estimates, due to the presence of an MNAR component in the masking kernel. 
Instead, \cref{alg:regression} uses the robust mean estimation algorithm of \cref{fact:robustCovariance} to correct these gradients and ensure their bias remains bounded, even under the full masking kernel.
Below, we analyze the guarantees of our robust PSGD procedure and prove the correctness of our algorithm.
We denote by $\eps_0$ the small positive constant of \cref{fact:robustCovariance}, and let $\Pi_B$ denote the projection operator on the origin-centered ball of radius $B$, \ie, $\Pi_B(v) = v$ if $\norm{v}_2 \leq B$ and $\Pi_B(v) = B v / \norm{v}_2$ otherwise.

\begin{proof}[Proof of \cref{thm:regressionUB}]
    Projection ensures that the algorithm's output always has error at most $O(B)$.
    If $\eps \geq \eps_0$, \ie, $\eps$ is at least a constant, or if $q_{\min} \leq 8 \sqrt{\eps}$, then $B \leq O(\sqrt\eps\,(\tau + B)/q_{\min})$ holds trivially, so the algorithm's output always satisfies the claimed error bound.
    Hence, we assume that $\eps \leq \eps_0$ and $q_{\min} \geq 8 \sqrt{\eps}$ throughout.
    By \cref{lem:frequencyEstimation}, with probability at least $1 - \delta/2$, the frequency estimates computed during the first phase of the algorithm satisfy
    \[
        \abs{\hq_j - q_j} \leq \eps + \sqrt\eps \leq 2\sqrt\eps
    \]
    for all $j \in [d]$. On this event, since $q_{\min} \geq 8 \sqrt{\eps}$,
    \[
        \frac{3}{4}q_{\min}
        \leq \hq_{\min}
        \leq \frac{5}{4}q_{\min} \;, \qquadand
        \abs{\frac{\hq_j}{q_j} - 1}
        \leq \frac{2\sqrt\eps}{q_{\min}}
        \leq \frac{1}{4}
        \quad\text{for all $j \in [d]$} \;.
    \]

    Condition on this event. Fix some iteration $k$ of the algorithm's PSGD procedure, and condition on all previous iterations. 
    Projection ensures $\norm{\beta^{(k)}}_2 \leq B$.
    Further, by \cref{lem:huber}, the estimates $h_\omega(O^{(i)}; \beta^{(k)})$ are drawn from an $\eps$-contaminated mixture, whose clean component is the distribution of $h_\omega(O; \beta^{(k)})$ under the MCAR masking only.
    Hence, \cref{fact:robustCovariance} guarantees that, with probability $1 - \delta / (2T)$, the output $\hat g_k$ is at most $O(s \sqrt{\eps})$ far from the expectation $\Exp h_\omega(O; \beta^{(k)})$ under the MCAR law; indeed, \cref{lem:regressionScores}(ii) and our conditioning event guarantee that $\cov(h_\omega(O; \beta^{(k)})) \preceq s^2 I_d$ for $s$ as in \cref{alg:regression}, so the guarantee of \cref{fact:robustCovariance} applies since $\eps \leq \eps_0$.
    Combining with \cref{lem:regressionScores}(i), we finally obtain the following bound on the bias of our gradient estimates
    \begin{equation} \label{eq:regressionGradientBias}
        \norm{\hat g_k - \Sigma(\beta^{(k)} - \beta)}_2
        \lesssim \frac{
            \sqrt\eps\, \sigma^2 B
        }{
            q_{\min}
        } 
        + s \sqrt\eps
        \lesssim \frac{
            \sqrt\eps\, \sigma^2(\tau + B)
        }{
            q_{\min}
        } \;.
    \end{equation}
    By a union bound, all the above events hold simultaneously with probability $1 - \delta$, so we condition on this event. 
    
    All that remains is to analyze the convergence of our PSGD procedure. For this, since Euclidean projection onto a convex set never increases the distance from any point within that set,
    \begin{align*}
        \norm{
            \beta^{(k+1)} - \beta
        }_2
        &= \norm{
            \Pi_B\inparen{
                \beta^{(k)} - \frac{1}{\sigma^2} \hat g_k
            } 
            - \beta
        }_2
        \leq \norm{
            \inparen{
                \beta^{(k)} - \beta
            }
            - \frac{1}{\sigma^2} \hat g_k
        }_2 \\
        &\leq \norm{
            \inparen{
                I_d - \frac{1}{\sigma^2} \Sigma
            } \inparen{
                \beta^{(k)} - \beta
            }
        }_2
        + \frac{1}{\sigma^2} \norm{
            \hat g_k
            - \Sigma \inparen{
                \beta^{(k)} - \beta
            }
        }_2 \\
        &\leq \inparen{
            1 - \frac{\lambda}{\sigma^2}
        } \norm{
            \beta^{(k)} - \beta
        }_2
        + O\inparen{
            \frac{
                \sqrt\eps\, (\tau + B)
            }{
                q_{\min}
            }
        } \;,
    \end{align*}
    where the last line is by $\lambda \, I_d \preceq \Sigma \preceq \sigma^2 \, I_d$ and \cref{eq:regressionGradientBias}. Iterating this inequality and using $\norm{\beta^{(0)} - \beta}_2 \leq B$ yields
    \[
        \norm{
            \beta^{(T)} - \beta
        }_2
        \leq \inparen{
            1 - \frac{\lambda}{\sigma^2}
        }^T B 
        + O\inparen{
            \frac{
                \sqrt\eps\, (\tau + B)
            }{
                q_{\min}
            } 
        }
        \sum_{t=0}^{T-1} \inparen{
            1 - \frac{\lambda}{\sigma^2}
        }^t
        \lesssim \frac{
            \sqrt\eps\, \sigma^2 (\tau + B)
        }{
            \lambda\, q_{\min}
        } \;,
    \]
    since $(1 - \lambda / \sigma^2)^T \leq e^{-T\lambda/\sigma^2} \leq \sqrt\eps$ by our choice of $T = O(\nfrac{\sigma^2}{\lambda} \log \nfrac{1}{\eps})$, and the geometric sum is bounded by the geometric series equal to $1 / (1 - (1 - \lambda / \sigma^2)) = \sigma^2 / \lambda$.

    Finally, the first batch uses $O(\nfrac{1}{\eps} \log \nfrac{d}{\delta})$ samples, and each of the $T$ iterations uses $\wt O(\nfrac{d}{\eps} \log\nfrac{T}{\delta})$ samples, giving the claimed sample bound.
\end{proof}

\section{Polynomial-Sample Upper Bound Above the Contamination Scale} \label{sec:polySampleRegressionUB}
Lastly, we establish that it is possible to match our $\Omega(\tau \eps)$ accuracy lower bound from \cref{sec:regressionLB} up to logarithmic factors (viewing all other parameters as constants), using only polynomially many samples. We retain the same notation and assumptions as in the preceding \cref{sec:regressionLB,sec:regressionUB}. Our main result in this section is the following.

\begin{theorem} \label{thm:polySampleRegressionUB} 
    There exists an algorithm (\cref{alg:polySampleRegression}) that takes as input $\delta \in (0, 1/2]$ and the parameters $\sigma, \lambda, \tau, B, \eps$ of our masked regression model, draws
    \[
        n = O\inparen{\frac{d + \log(1/\delta)}{\eps^2}}
    \]
    independent masked samples, and outputs $\wh\beta \in \R^d$ satisfying
    \[
        \norm{\wh\beta - \beta}_2
        \leq O\inparen{
            \frac{\sigma^2(\tau + B)}{\lambda q_{\min}^2}
            \eps\log\frac{e}{\eps}
        }
    \]
    with probability at least $1 - \delta$.
\end{theorem}

As discussed in \cref{sec:overview}, our approach will be to obtain estimates $\hSigma \approx \Sigma$ and $\hb \approx \Sigma \beta$, and compute $\hbeta = \hSigma^{-1} \hb$ to approximate $\beta$.
For this, as in \cref{sec:regressionUB}, we will begin by computing approximations $\hq_j$ of the coordinate-wise revelation probabilities, setting $\omega_j = 1 / \hq_j$, and then estimating $A_\omega(O)$ and $b_\omega(O)$ in \cref{eq:unbiasedEstimators} from samples.
Then, we will construct an (exponential-size) net $\cU$ over the unit sphere, and using a one-dimensional clipped-mean estimator, we will compute robust corrections of our initial estimates $A_\omega(O)$ and $b_\omega(O)$ on each direction $u \in \cU$ of the net.
This will yield, for each direction $u \in \cU$, the estimates $\hSigma_u$ and $\hb_u$ of the desired $\Sigma$ and $\Sigma \beta$ projected on this direction, each with error $O(\eps \log\nfrac{e}{\eps})$.
We can then compute a single matrix $\hSigma$ and vector $\hb$ that (approximately) fit all these estimates simultaneously, and use these to compute our final output $\hbeta = \hSigma^{-1} \hb$.

\begin{algorithm}[h]
    \caption{Regression with polynomially many samples} \label{alg:polySampleRegression}
    \DontPrintSemicolon
    \SetCommentSty{emph}
    \KwIn{Contamination bound $\eps \in (0, 1]$, bounds $B, \tau > 0$, $\sigma \geq 1$, $\lambda \in (0, 1]$, failure probability $\delta \in (0, 1/2]$, and \iid\ sample access to $O = (M, M\odot X, Y)$}
    \KwOut{Estimate $\wh\beta \in \R^d$}
    \BlankLine
    \tcp{Phase 1: Frequency Estimation}
    Draw $n_1 \coloneq \ceil{\frac{1}{2\eps^2}\log\frac{4d}{\delta}}$ independent samples, and set $\hq_j \coloneq \frac{1}{n_1}\sum_{i = 1}^{n_1} M_j^{(i)}$ for $j \in [d]$\;
    Set $\hq_{\min} \coloneq \min_{j \in [d]}\hq_j$ and $\omega_j \coloneq 1/\hq_j$ for $j \in [d]$ \;
    \BlankLine
    \tcp{Phase 2: Clipped Averages}
    Construct a $1/4$-net $\cU$ of the unit sphere with $\abs{\cU} \leq 9^d$ \;
    Set $
        \gamma_\Sigma \coloneq O(
            \frac{\sigma^2}{\hq_{\min}^2} 
            \log \frac{e}{\eps}
    )$ and $
        \gamma_b \coloneq O(
            \frac{\sigma^2 (B + \tau)}{\hq_{\min}} 
            \log \frac{e}{\eps}
    )$, and let $\chi_\gamma(\cdot)$ be as in \cref{eq:clippingFunction} \;
    Draw $n_2 \coloneq O\inparen{\frac{(d \log 9 + \log \nfrac{8}{\delta})}{\eps^2}}$ \iid\ samples $\inbrace{O^{(i)}}_{i \in [n_2]}$ \;
    \For{each $u \in \cU$}{
        Using \cref{eq:unbiasedEstimators}, compute 
        \[
            \hSigma_u \coloneq 
            \frac{1}{n_2} \sum_{i \in [n_2]} 
                \chi_{\gamma_\Sigma} \inparen{
                    \inangle{A_\omega(O^{(i)})u, u}
                }
            \;, \qquadand
            \hb_u \coloneq 
            \frac{1}{n_2} \sum_{i \in [n_2]} 
                \chi_{\gamma_b} \inparen{
                    \inangle{b_\omega(O^{(i)}), u}
                } \;.
        \]
    }
    \tcp{Phase 3: Recovering the Regression Parameter}
    Set $r_\Sigma \coloneq O(\eps \gamma_\Sigma)$ and $r_b \coloneq O(\eps \gamma_b)$ \;
    Find $\hSigma \in \R^{d \times d}_{\mathrm{sym}}$ and $\hb \in \R^d$ satisfying $\abs{u^\top \hSigma u - \hSigma_u} \leq r_\Sigma$ and $\abs{\inangle{u, \hb} - \hb_u} \leq r_b$ for every $u \in \cU$\;
    \Return $\hbeta \coloneq \Pi_B(\hSigma^{-1}\hb)$ if $\hSigma$ is invertible, else return $0$\;
\end{algorithm}

\subsection{Robust Estimation on Each Direction}
We begin by showing that we can indeed robustly correct $A_\omega(O)$ and $b_\omega(O)$ on any direction $u \in \R^d$ to obtain estimates of $\Sigma$ and $\Sigma \beta$ on this direction with error $O(\eps \log\nfrac{e}{\eps})$, using a clipped-mean estimator. First, we establish the robustness of this estimator in the following simple lemma.

\begin{lemma}[Clipped Mean] \label{lem:clippedMean}
    Let $\cD$ be an $s$-sub-exponential distribution on $\R$ with mean $\mu$. There is an algorithm that, given $s$ and parameters $\eps \in (0, 1]$, $\delta \in (0, 1)$, uses
    \[
        m = O\inparen{
            \frac{
                \log(2/\delta)
            }{
                \eps^2
            }
        }
    \]
    independent samples from $(1 - \eps)\cD + \eps H$, for any distribution $H$ on $\R$, and outputs $\hmu$ satisfying
    \[
        \abs{\hmu - \mu} \leq O\inparen{
            s \eps \log\frac{e}{\eps}
        }
    \]
    with probability at least $1 - \delta$.
\end{lemma}
\begin{proof}
    The estimator draws $m \geq \nfrac{2}{\eps^2} \log(2/\delta)$ samples $\inbrace{X^{(i)}}_{i \in [m]}$, sets $\gamma \coloneq O(s \log(e / \eps))$, and clips the samples to the interval $[-\gamma, \gamma]$ before averaging them. That is,
    \[
        \hmu \coloneq \frac{1}{m} \sum_{i=1}^m \chi_\gamma(X^{(i)}) \;,
    \]
    where we define the clipping function
    \begin{equation} \label{eq:clippingFunction}
        \chi_\gamma(x) \coloneq \begin{dcases}
            -\gamma \;, & x \leq -\gamma \\
            x \;, & -\gamma < x < \gamma \\
            \gamma \;, & x \geq \gamma
        \end{dcases} \;.
    \end{equation}
    Clipping changes the clean mean by at most
    \[
        \abs{
            \Exp_{\cD}\chi_\gamma(X) - \mu
        }
        \leq \Exp_{\cD}\insquare{
            (\abs{X} - \gamma)_+
        }
        = \int_\gamma^\infty 
            \Pr_{\cD}\inparen{\abs{X} > t}\odif{t}
        \leq \frac{2s}{c} e^{-c\gamma/s}
        \leq s \eps \;,
    \]
    where $c > 0$ is the absolute constant in \cref{fact:subExponentialBounds}. Also, since $\chi_\gamma(\cdot) \in [-\gamma, \gamma]$, contamination changes its expectation by at most
    \[
        \abs{
            \Exp_{(1 - \eps)\cD + \eps H} \chi_\gamma(X) 
            - \Exp_{\cD} \chi_\gamma(X)
        }
        = \eps\abs{
            \Exp_H \chi_\gamma(X) 
            - \Exp_{\cD} \chi_\gamma(X)
        }
        \leq 2 \gamma \eps \;.
    \]
    Finally, Hoeffding's inequality (\cref{fact:hoeffding}) gives that, with probability at least $1 - \delta$,
    \[
        \abs{
            \hmu - \Exp_{(1 - \eps)\cD + \eps H} \chi_\gamma(X)
        }
        \leq \gamma \sqrt{
            \frac{2\log(2/\delta)}{m}
        }
        \leq \gamma \eps \;.
    \]
    Combining the three bounds and using $\gamma \geq s$ yields
    \begin{equation*}
        \abs{\hmu - \mu}
        \leq s\eps + 3\gamma\eps
        \lesssim s\eps\log\frac{e}{\eps} \;.
    \end{equation*}
\end{proof}

To use \cref{lem:clippedMean}, we need to ensure that our initial estimates $A_\omega(O)$ and $b_\omega(O)$ have sub-exponential tails on each direction $u$. This is a consequence of the fact that products of sub-Gaussian random variables are sub-exponential (\cref{fact:subGaussianProduct}), as we establish below.

\begin{lemma}[Tails of the Corrected Moments] \label{lem:regressionTails}
    Suppose that $\hq \in (0, 1]^d$ satisfies $\abs{\hq_j/q_j - 1} \leq 1/4$ for all $j \in [d]$, and let $\omega_j \coloneq 1/\hq_j$. 
    Under the MCAR masking, for every unit vector $u$,
    \[
        \norm{
            \inangle{A_\omega(O) u, u}
        }_{\psi_1} 
        \leq O\inparen{
            \frac{\sigma^2}{q_{\min}^2}
        } \;, \qquadand
        \norm{
            \inangle{b_\omega(O), u}
        }_{\psi_1}
        \leq O\inparen{
            \frac{\sigma^2 (B + \tau)}{q_{\min}}
        } \;.
    \]
\end{lemma}
\begin{proof}
    Fix a unit vector $u$ and condition on $M$; we will show that the desired bounds hold for any such conditioning, hence they hold without conditioning as well. Recall that, under the MCAR masking, $M$ is independent of $(X, Z)$. By \cref{eq:unbiasedEstimators}, we have
    \[
        \inangle{A_\omega(O) u, u}
        = \inparen{
            \sum_{j \in [d]} u_j \omega_j M_j X_j
        }^2
        - \sum_j u_j^2(\omega_j^2 - \omega_j) M_j X_j^2 \;.
    \]
    The first term can be written as $\inangle{v, X}^2$ for $v \coloneq u \odot \omega \odot M$. Since $1 \leq \omega_j \leq 2/q_{\min}$, we have $\norm{v}_2 \leq 2/q_{\min}$, hence $\norm{\inangle{v, X}^2}_{\psi_1} \leq \norm{\inangle{v, X}}_{\psi_2}^2 \lesssim \nfrac{\sigma^2}{q_{\min}^2}$ by \cref{fact:subGaussianProduct}.
    For the second term, since $\omega_j^2 \leq 4 / q_{\min}^2$, the triangle inequality gives
    \[
        \norm{
            \sum_j u_j^2(\omega_j^2 - \omega_j) M_j X_j^2
        }_{\psi_1}
        \leq \frac{4}{q_{\min}^2} \sum_j u_j^2 \norm{X_j^2}_{\psi_1}
        \leq \frac{4 \sigma^2}{q_{\min}^2} \;,
    \]
    where we again used \cref{fact:subGaussianProduct} and $\norm{u}_2 = 1$. Combining the above gives the first claim.
    For the second claim, note that $\norm{Y}_{\psi_2} = \norm{\inangle{\beta, X} + Z}_{\psi_2} \lesssim \sigma B + \tau$ by our model assumptions and the triangle inequality. Also, by \cref{eq:unbiasedEstimators}
    \[
        \inangle{b_\omega(O), u}
        = \sum_j u_j \omega_j M_j Y X_j 
        = Y \inangle{v, X} \;,
    \]
    with $v = u \odot \omega \odot M$ as before, so that $\norm{\inangle{v, X}}_{\psi_2}\lesssim \nfrac{\sigma}{q_{\min}}$. The second claim now follows by combining the above bounds with \cref{fact:subGaussianProduct}.
\end{proof}

We are now ready to combine \cref{lem:clippedMean,lem:regressionTails} and show that applying the clipped-mean correction to our initial estimates $A_\omega(O)$ and $b_\omega(O)$ on any direction $u \in \R^d$ gives an $O(\eps \log\nfrac{e}{\eps})$-robust estimate of $\Sigma$ and $\Sigma \beta$ along that direction.

\begin{corollary} \label{cor:directionalEstimates}
    Suppose that $\hq \in (0, 1]^d$ satisfies $\abs{\hq_j/q_j - 1} \leq \eta \leq 2\eps / q_{\min} \leq 1/4$ for all $j \in [d]$, and let $\omega_j \coloneq 1/\hq_j$. 
    Let $u \in \R^d$ be a unit vector, and let $\delta \in (0, 1/2]$.
    There exists an algorithm that takes as input $\omega, u, \sigma, B, \tau$ and $m$ \iid\ masked samples for 
    \[
        m = O \inparen{
            \frac{\log(4 / \delta)}{\eps^2}
        } \;,
    \]
    and outputs estimates $\hSigma_u, \hb_u \in \R$ such that, with probability at least $1 - \delta$,
    \[
        \abs{
            \hSigma_u - \inangle{\Sigma u, u}
        } \leq O\inparen{
            \frac{
                \sigma^2
            }{
                q_{\min}^2
            }
            \eps \log \frac{e}{\eps}
        } \qquadand
        \abs{
            \hb_u - \inangle{\Sigma \beta, u}
        } \leq O\inparen{
            \frac{
                \sigma^2 (B + \tau)
            }{
                q_{\min}
            }
            \eps \log \frac{e}{\eps}
        } \;.
    \]
\end{corollary}
\begin{proof}
    The algorithm draws $m$ \iid\ masked samples $\inbrace{O^{(i)}}_{i \in [m]}$ and runs the clipped-mean estimator of \cref{lem:clippedMean} on inputs $\inbrace{\inangle{A_\omega(O^{(i)}) u, u}}_{i \in [m]}$ and $\inbrace{\inangle{b_\omega(O^{(i)}), u}}_{i \in [m]}$, with failure probability $\delta/2$ each time, to obtain $\hSigma_u$ and $\hb_u$ respectively. We now prove this estimator's guarantees.
    
    Under the MCAR component only, similarly to the proof of \cref{lem:regressionScores}(i), we have that $\Exp A_\omega(O) = R \Sigma R + \Delta$ and $\Exp b_\omega(O) = R \Sigma \beta$, where $r_j \coloneq q_j / \hq_j$, $R \coloneq \diag(r)$ and $\Delta \coloneq \diag\inparen{(r_j - r_j^2) \Sigma_{jj}}$. Under the assumption on $\hq_j$, again as in \cref{lem:regressionScores}, we have that $\norm{R - I_d}_\op = O(\eta)$, $\norm{R}_\op = O(1)$, $\norm{R \Sigma R - \Sigma}_\op = O(\eta \sigma^2)$ and $\norm{\Delta}_\op = O(\eta \sigma^2)$.
    Hence, $\norm{\Exp A_\omega(O) - \Sigma}_\op = O(\eta \sigma^2)$ and $\norm{\Exp b_\omega(O) - \Sigma \beta}_2 = O(\eta \sigma^2 B)$, which implies that, under the MCAR component,
    \begin{equation*} 
        \abs{
            \Exp \inangle{A_\omega(O) u, u}
            - \inangle{\Sigma u, u}
        } \leq O(\eta \sigma^2) \;, \qquadand
        \abs{
            \Exp \inangle{b_\omega(O), u}
            - \inangle{\Sigma \beta, u}
        } \leq O(\eta \sigma^2 B) \;,
    \end{equation*}
    since $\norm{u}_2 = 1$. By \cref{lem:regressionTails}, under MCAR masking, both $\inangle{A_\omega(O) u, u}$ and $\inangle{b_\omega(O), u}$ have sub-exponential tails. Also, by \cref{lem:huber}, the observed distributions of both are Huber mixtures with $\eps$-contamination, whose clean components correspond exactly to MCAR masking. Hence, by the guarantee of \cref{lem:clippedMean} and a union bound, with probability at least $1 - \delta$,
    \begin{equation} \label{eq:directionalErrorMCAR}
        \abs{
            \hSigma_u - \Exp \inangle{A_\omega(O) u, u}
        } \leq O\inparen{
            \frac{
                \sigma^2
            }{
                q_{\min}^2
            }
            \eps \log \frac{e}{\eps}
        } \;, \qquadand
        \abs{
            \hb_u - \Exp \inangle{b_\omega(O), u}
        } \leq O\inparen{
            \frac{
                \sigma^2 (B + \tau)
            }{
                q_{\min}
            }
            \eps \log \frac{e}{\eps}
        } \;,
    \end{equation}
    where the expectations are again under the MCAR masking only. The claim now follows by combining the above displays.
\end{proof}

\subsection{Recovering the Regression Parameter}
As discussed, our algorithm constructs a sufficiently fine net of the unit sphere and estimates the desired $\Sigma$ and $\Sigma \beta$ along all directions of the net, using the clipped-mean estimator of the previous section. Then, to obtain a final estimate $\hSigma$ and $\hb$, we fit a single matrix and a single vector to all these directional estimates. The following elementary lemma shows that controlling the estimation error on all directions of an appropriately fine net is indeed sufficient to bound the overall error.

\begin{definition}[$\alpha$-net]
    For any set $A \subset \R^d$ and any $\alpha \geq 0$, a subset $B \subseteq A$ is called an $\alpha$-net of $A$ if, for any $a \in A$, there is some $b \in B$ such that $\norm{a - b}_2 \leq \alpha$.
\end{definition}

\begin{lemma} \label{lem:net}
    There exists a $1/4$-net $\cU$ of the unit sphere in $\R^d$, such that:
    \begin{enumerate}[label = (\alph*)]
        \item $\abs{\cU} \leq 9^d$,
        \item for any $v \in \R^d$, if $\max_{u \in \cU} \abs{\inangle{u, v}} \leq r$, then $\norm{v}_2 \leq 4r/3$, and
        \item for any $H \in \R^{d \times d}_{\mathrm{sym}}$, if $\max_{u \in \cU} \abs{u^\top H u} \leq r$, then $\norm{H}_{\op} \leq 2r$.
    \end{enumerate}
\end{lemma}
\begin{proof}
    The covering number bound in (a) is standard, see \eg\ Corollary 4.2.11 of \cite{vershynin2026high}.
    For (b), let $u \in \cU$ be such that $u + b = \frac{v}{\norm{v}}$ for some $\norm{b}_2 \leq 1/4$, assuming $v \neq 0$. Then $\inangle{u, v} = \norm{v}_2 - \inangle{b, v} \geq \frac{3 \norm{v}_2}{4}$ by Cauchy--Schwarz.
    For (c), let $x$ be a unit vector with $\abs{x^\top H x} = \norm{H}_{\op}$, and let $u \in \cU$ such that $\norm{x - u}_2 \leq 1/4$. Since $H$ is symmetric,
    \[
        \abs{x^\top H x - u^\top H u}
        = \abs{(x - u)^\top H(x + u)}
        \leq \frac{1}{2}\norm{H}_{\op} \;,
    \]
    which implies $\abs{u^\top H u} \geq \norm{H}_{\op}/2$ by the triangle inequality.
\end{proof}

Therefore, we have established all intermediate results required to prove the correctness of \cref{alg:polySampleRegression}, and it remains to combine them.

\begin{proof}[Proof of \cref{thm:polySampleRegressionUB}]
    The projection at the algorithm's final step ensures that the algorithm's output always has error at most $O(B)$.
    If $q_{\min} \leq 8 \eps$, then $B \leq O(\eps\,(\tau + B)/q_{\min})$ holds trivially, so the algorithm's output always satisfies the claimed error bound.
    Hence, we assume that $q_{\min} \geq 8 \eps$.
    By \cref{lem:frequencyEstimation}, with probability at least $1 - \delta/2$, the frequency estimates computed during the first phase of the algorithm satisfy
    \[
        \abs{\hq_j - q_j} \leq 2\eps
        \quad\text{for all $j \in [d]$} \;.
    \]
    On this event,
    \[
        \frac{3}{4}q_{\min}
        \leq \hq_{\min}
        \leq \frac{5}{4}q_{\min} \;, \qquadand
        \abs{\frac{\hq_j}{q_j} - 1}
        \leq \frac{2\eps}{q_{\min}}
        \leq \frac{1}{4}
        \quad\text{for all $j \in [d]$} \;.
    \]
    On this event, by the guarantee of \cref{cor:directionalEstimates} and the sample size $n_2 \gtrsim \frac{1}{\eps^2} \log \frac{8 \abs{\cU}}{\delta}$, each iteration of the algorithm's second phase computes $\hSigma_u, \hb_u$ such that, with probability at least $1 - \frac{\delta}{4 \abs{\cU}}$,
    \[
        \abs{
            \hSigma_u - \inangle{\Sigma u, u}
        } \leq O\inparen{
            \frac{
                \sigma^2
            }{
                q_{\min}^2
            }
            \eps \log \frac{e}{\eps}
        } \eqcolon r_\Sigma \qquadand
        \abs{
            \hb_u - \inangle{\Sigma \beta, u}
        } \leq O\inparen{
            \frac{
                \sigma^2 (B + \tau)
            }{
                q_{\min}
            }
            \eps \log \frac{e}{\eps}
        } \eqcolon r_b \;.
    \]
    Therefore, by a union bound, with probability at least $1 - \delta$, our previous bounds on $\hq_j$ hold for all $j \in [d]$, and simultaneously the above holds for all $u \in \cU$. Condition on this event. 
    Then, the systems of linear inequalities in the algorithm's third phase are feasible, since they are satisfied by $\Exp A_\omega(O)$ and $\Exp b_\omega(O)$ under the MCAR component, due to \cref{eq:directionalErrorMCAR}. 
    Further, by \cref{lem:net}, the final estimates computed by the algorithm satisfy
    \[
        \norm{\hSigma - \Sigma}_{\op} \lesssim r_\Sigma \;, \qquadand
        \norm{\hb - \Sigma \beta}_2 \lesssim r_b \;.
    \]
    If $\lambda_{\min}(\hSigma) < \lambda / 2$, since $\Sigma \succeq \lambda I_d$, this implies $\norm{\hSigma - \Sigma}_\op \geq \lambda / 2$, and since $\norm{\hSigma - \Sigma}_{\op} \lesssim r_\Sigma$, this gives $\frac{\sigma^2}{\lambda q_{\min}^2} \eps\log\frac{e}{\eps} \geq \Omega(1)$. Hence, the theorem's claimed error bound is at least $\Omega(\tau + B)$, and the algorithm's output always satisfies this.
    Otherwise, if $\lambda_{\min}(\hSigma) \geq \lambda / 2$, then $\norm{\hSigma^{-1}}_\op \leq 2 / \lambda$. Then, since the final projection cannot increase the distance to $\beta$, the algorithm's output satisfies
    \begin{align*}
        \norm{\wh\beta - \beta}_2
        & \leq \norm{\hSigma^{-1}\inparen{\hb - \hSigma\beta}}_2 \\
        & \leq \frac{2}{\lambda}\inparen{
            \norm{\hb - \Sigma\beta}_2
            + \norm{\hSigma - \Sigma}_{\op} \norm{\beta}_2
        } \\
        & \leq O\inparen{
            \frac{\sigma^2(\tau + B)}{\lambda q_{\min}^2}
            \eps\log\frac{e}{\eps}
        } \;,
    \end{align*}
    as desired. The total sample size is $n_1 + n_2 = O((d + \log(1/\delta))/\eps^2)$.
\end{proof}

\section*{Acknowledgements}
Alexandros Kouridakis was supported by a scholarship from the Onassis Foundation.

\printbibliography

\appendix
\crefalias{section}{appendix}
\crefalias{subsection}{appendix}

\section{Deferred Proofs}

\subsection{\texorpdfstring{Proofs from \cref{sec:meanEstimationLB} (Mean Estimation Lower Bounds)}{Proofs for the Mean Estimation Lower Bounds}} \label{subsec:meanEstimationLBProofs}

In this section, we prove \cref{lem:kernelLowerBound}, which establishes that the masking kernel we construct in \cref{sec:meanEstimationLB} is indeed $\eps$-admissible. We adopt the notation of that section throughout.
Recall that our objective is to lower bound the mass $L_t(S \mid X)$ for all $S \subseteq [d]$ and $X \in B_\theta$. Towards this, we fix some $S \subseteq [d]$ and $X \in B_\theta$, and define
\[
    f(t) \coloneq \log L_t(S \mid X) \;.
\]
To lower bound $f(h)$, we will bound the curvature of $f$ and then derive a lower bound via Taylor's theorem. Concretely, we have the following lemma.

\begin{lemma} \label{lem:curvatureBound}
    With the prevailing notation, for all $S \subseteq [d]$ and $X \in B_\theta$, $f$ is smooth (\ie, infinitely continuously differentiable) over $[-h,h]$, and furthermore, for all $t \in [-h, h]$,
    \[
        p_{t, i}(X) < \frac{2}{3}
        \qquadand
        f''(t) \geq -13 \ell^2 \;,
    \]
    for all $i \in [d]$.
\end{lemma}
\begin{proof}
    To bound the revelation probability $p_{t, i}(X)$, from \cref{eq:revelationProbability} we have
    \[
        p_{t,i}(X) 
        \leq \frac{1}{2} \cdot \frac{
            \phi(X_i - \frac{t}{\sqrt{d}})
        }{
            \phi(X_i - \frac{\theta}{\sqrt{d}})
        }
        =\frac{1}{2} \exp\inparen{
            \frac{
                (t - \theta) (X_i - \frac{\theta}{\sqrt{d}})
            }{
                \sqrt{d}
            }
            - \frac{(t - \theta)^2}{2d}
        }
        \leq \frac{1}{2} \exp\inparen{
            \frac{
                \abs{t - \theta} \abs{
                    X_i - \frac{\theta}{\sqrt{d}}
                }
            }{
                \sqrt{d}
            }
        } \;.
    \]
    Since 
    $
        \abs{t - \theta} 
        \leq h + r 
        \leq \frac{3 r}{\sqrt{\eps}}
    $ and
    $
        \abs{X_i - \frac{\theta}{\sqrt{d}}} 
        \leq \norm{X - \theta v_d}_2 
        \leq \ell \sqrt{d} 
        = \frac{\eps}{16 r} \sqrt{d}
    $, it follows that
    $
        p_{t,i}(X)
        \leq \frac{1}{2} e^{3 \sqrt{\eps} / 16}
        \leq \frac{1}{2} e^{3 / 16}
        < \frac{2}{3}
    $, as desired.
    Hence, for $t \in [-h, h]$ and any $X \in B_\theta$, the minimum in \cref{eq:revelationProbability} never clips the likelihood ratio, so by \cref{eq:revelationProbability,eq:componentKernel}, $L_t(S \mid X)$ is a smooth function of $t$ in $[-h,h]$, and by extension so is $f$. 

    It remains to compute $f''(t)$ and bound it. We denote $p(t) \coloneq p_{t,i}(X)$ for brevity, and let
    \[
        \beta(t) \coloneq \frac{
            (t - \theta) (X_i - \frac{\theta}{\sqrt{d}})
        }{
            \sqrt{d}
        }
        - \frac{(t - \theta)^2}{2d} \;.
    \]
    By our previous calculations, it holds that $p(t) = \frac{1}{2} e^{\beta(t)}$ for $t \in [-h, h]$. Further, by \cref{eq:revelationProbability,eq:componentKernel} we can write
    \begin{equation} \label{eq:fExpression}
        f(t) = \sum_{i \in S} \log (p(t))
        + \sum_{i \in [d] \setminus S} \log (1 - p(t)) \;.
    \end{equation}
    For the first term above, we have
    \[
        \odv*[2]{\log (p(t))}{t}
        = \beta''(t)
        = - \frac{1}{d} \;.
    \]
    For the second term, writing $p \coloneq p(t)$ and $\beta \coloneq \beta(t)$ for brevity, we have
    \begin{align*}
        \odv*[2]{\log (1 - p)}{t}
        &= - \inparen{
            \frac{p'}{1 - p}
        }^2
        - \frac{p''}{1 - p}
        = - \inparen{
            \frac{
                \beta' p
            }{
                1 - p
            }
        }^2
        - \frac{
            \inparen{
                \beta'' + (\beta')^2
            } p
        }{
            1 - p
        } \\
        &= \frac{p}{d (1 - p)}
        - \frac{p}{(1-p)^2} (\beta')^2 
        = \frac{p}{d (1 - p)}
        - \frac{p}{(1-p)^2} \inparen{
            \frac{
                X_i - \frac{\theta}{\sqrt{d}}
            }{
                \sqrt{d}
            }
            - \frac{
                t - \theta
            }{
                d
            }
        }^2 \;.
    \end{align*}
    By $p < 2/3$ and \cref{eq:dist}, we have
    \[
        \odv*[2]{\log (1 - p)}{t}
        \geq -6 \inparen{
            \frac{
                X_i - \frac{\theta}{\sqrt{d}}
            }{
                \sqrt{d}
            }
            - \frac{
                t - \theta
            }{
                d
            }
        }^2
        \geq -12 \inparen{
            \frac{
                X_i - \frac{\theta}{\sqrt{d}}
            }{
                \sqrt{d}
            }
        }^2
        - 12 \inparen{
            \frac{
                t - \theta
            }{
                d
            }
        }^2
        \geq - \frac{12}{d} \inparen{
            X_i - \frac{\theta}{\sqrt{d}}
        }^2
        - \frac{27}{256 d^2} \;.
    \]
    Plugging the above into \cref{eq:fExpression} gives
    \begin{equation*}
        f''(t)
        \geq - \frac{\abs{S}}{d}
        - \frac{27 (d - \abs{S})}{256 d^2}
        - \frac{12}{d} \sum_{i \in [d] \setminus S} \inparen{
            X_i - \frac{\theta}{\sqrt{d}}
        }^2
        \geq -1 - \frac{12}{d} \norm{
            X - \theta v_d
        }_2^2
        \geq -1 - 12 \ell^2
        \geq -13 \ell^2 \;,
    \end{equation*}
    since $\ell \geq 2$.
\end{proof}
We are now ready to prove our desired lower bound on $K(S \mid X)$ via standard analytical tools.
\begin{proof}[Proof of \cref{lem:kernelLowerBound}]
    For any $t \in [-h, h]$, Taylor's theorem and \cref{lem:curvatureBound} give
    \begin{align*}
        f(t) 
        &= f(\theta) + f'(\theta) (t - \theta) + \int_{\theta}^t (t - \tau) f''(\tau) \odif{\tau} \\
        &\geq f(\theta) + f'(\theta) (t - \theta) - \frac{13 \ell^2}{2} (t - \theta)^2
    \end{align*}
    From \cref{eq:fExpression}, it follows that $f(\theta) = - d \log 2$, and since $\abs{t - \theta} \leq h + r \leq 2h$,
    \[
        f(h) \geq 
        - d \log 2 
        + f'(\theta) (h - \theta) 
        - 26 h^2 \ell^2 \;.
    \]
    Recall that, for $X \in B_\theta$, we have $f(t) = \log L_t(S \mid X)$ and $K(S \mid X) = \frac{1}{2} L_h(S \mid X) + \frac{1}{2} L_{-h}(S \mid X)$. Therefore,
    \begin{equation} \label{eq:kernelLowerBound}
        \frac{
            K(S \mid X)
        }{
            2^{-d}
        }
        \geq e^{
            - 26 h^2 \ell^2
        }
        e^{- \theta f'(\theta)}
        \cosh(h f'(\theta)) \;.
    \end{equation}
    To proceed, we use the following relations, which hold for $\abs{\beta} \leq 1/2$ and follow by elementary minimization
    \begin{equation} \label{eq:auxRelations}
        \inf_y \inbrace{
            \log \cosh y
            - \beta y
        }
        = - \beta \arctanh \beta
        - \frac{1}{2} \log(1 - \beta^2)
        \geq -\beta^2 \;.
    \end{equation}
    We will formally show these relations at the end of the proof. Using the above for $\beta = \theta / h \in [-\sqrt{\eps}/2, \sqrt{\eps}/2] \subseteq [-1/2, 1/2]$, we have
    \[
        \frac{
            K(S \mid X)
        }{
            2^{-d}
        }
        \geq e^{
            - 26 h^2 \ell^2
            - \eps / 4
        } \;.
    \]
    Finally, since $\ell = \frac{\eps}{16 r}$ and $h = \frac{2 r}{\sqrt{\eps}}$, it follows that $26 h^2 \ell^2 + \eps / 4 \leq \eps/2 + \eps/4 = 3 \eps / 4$, giving the lemma.

    It remains to show \cref{eq:auxRelations}. For the equality, let $g(y) \coloneq \log \cosh y - \beta y$. Then $g'(y) = \tanh y - \beta$ and $g''(y) = (\cosh^2 y)^{-1} > 0$, so $g$ is convex and minimized at $y^* = \arctanh \beta$. Using $\cosh(\arctanh y) = (1 - y^2)^{-1/2}$, we indeed obtain $g(y^*) = - \frac{1}{2} \log(1 - \beta^2) - \beta \arctanh \beta$.
    To show the inequality, define
    \[
        \psi(\beta) \coloneq - \frac{1}{2} \log(1 - \beta^2) - \beta \arctanh \beta + \beta^2 \;.
    \]
    Since $\psi$ is even, it suffices to show $\psi(\beta) \geq 0$ for $\beta \in [0, 1/2]$. Using $(\arctanh \beta)' = (1 - \beta^2)^{-1}$ we have $\psi'(\beta) = 2 \beta - \arctanh \beta$ and $\psi''(\beta) = 2 - (1 - \beta^2)^{-1} > 0$ for $\beta \in [0, 1/2]$, so $\psi'$ is non-decreasing in that interval, and since $\psi'(0) = 0$, it follows that $\psi'(\beta) \geq 0$ for $\beta \in [0, 1/2]$. Hence, $\psi$ is non-decreasing and minimized at $0$, so $\psi(\beta) \geq \psi(0) = 0$ for $\beta \in [0, 1/2]$.
\end{proof}

\subsection{\texorpdfstring{Proofs from \cref{sec:regressionUB} (Polynomial-Time Upper Bound for Regression)}{Proofs for the Polynomial-Time Upper Bound for Regression}} \label{subsec:regressionUBproofs}

Here, we establish the bias and second moment bounds of \cref{lem:regressionScores} for the gradient estimator used in our upper bound. Throughout the proof, recall that we are working under the MCAR component only.

\begin{proof}[Proof of \cref{lem:regressionScores}]
    \textbf{(i).} Set $r_j \coloneq q_j/\hq_j$ and $R \coloneq \diag(r)$.
    The assumption on $\hq$ gives
    \[
        \abs{r_j - 1} \leq \frac{\eta}{1 - \eta} \leq \frac{4 \eta}{3}\;, \qquad
        r_j \leq \frac{1}{1 - \eta} \leq \frac{4}{3}\;, \qquad
        q_j\omega_j^2 = \frac{r_j^2}{q_j} \leq \frac{2}{q_{\min}} \;.
    \]
    Therefore, $\norm{R - I_d}_\op = O(\eta)$ and $\norm{R}_\op = O(1)$.
    Further, \cref{eq:unbiasedEstimators,eq:correctedMoments} directly give
    \[
        \Exp A_\omega(O) = R\Sigma R + \Delta\;, \qquad
        \Exp b_\omega(O) = R\Sigma\beta \;, \qquad
        \Delta \coloneq \diag\inparen{(r_j - r_j^2)\Sigma_{jj}} \;,
    \]
    and thus
    \[
        \Exp h_\omega(O;w)-\Sigma(w - \beta)
        = (R\Sigma R - \Sigma + \Delta)w-(R - I_d)\Sigma\beta \;,
    \]
    To bound the norm of the above, by sub-Gaussianity of $X$ and \cref{fact:subGaussianBounds}, we have that $\norm{\Sigma}_{\op} \lesssim \sigma^2$, hence $\norm{\Delta}_{\op} = O(\eta \sigma^2)$ and
    \[
        \norm{R\Sigma R - \Sigma}_{\op}
        = \norm{(R - I_d) \Sigma R + \Sigma (R - I_d)}
        \leq \norm{R - I_d}_{\op}\norm{\Sigma}_{\op}\inparen{\norm{R}_{\op} + 1}
        = O(\eta \sigma^2) \;.
    \]
    Combining the above and using the triangle inequality yields the first claim.

    \textbf{(ii).} Fix a unit vector $u \in \R^d$. It suffices to bound $\Exp \inangle{u, h_\omega(O;w)}^2$. We have
    \[
        \inangle{u, h_\omega(O;w)}
        = \inangle{u, A_\omega(O) w}
        - \inangle{u, b_\omega(O)} \;.
    \]
    Let $D$ be the term in the above expression corresponding to the diagonal part of $A_\omega(O)$, $F$  the term corresponding to the off-diagonal part of $A_\omega(O)$, and $B$ the term corresponding to $b_\omega(O)$, \ie,
    \[
        D \coloneq \sum_j u_j (\omega_j V_j^2) w_j \;, \qquad
        F \coloneq \sum_{j \neq k} u_j (\omega_j \omega_k V_j V_k) w_k \;, \qquad
        B \coloneq Y\sum_j u_j \omega_j V_j \;,
    \]
    so that $\inangle{u, h_\omega(O;w)} = D + F - B$. We will bound each of those terms separately. 
    
    For the off-diagonal term, let $J \subseteq [d]$ include each coordinate independently with probability $1/2$. Each ordered pair $(j, k)$ with $j \neq k$ belongs to $J\times J^c$ with probability $1/4$, so we can write
    \[
        F = 4 \Exp_J \insquare{
            \inparen{
                \sum_{j \in J}
                    \omega_j u_j M_j X_j
            }
            \inparen{
                \sum_{k\notin J}
                    \omega_k w_k M_k X_k
            }
        }
    \]
    where we substituted $V_j = M_j X_j$. Further, sub-Gaussianity of $X$ (see \cref{fact:subGaussianBounds}) and Cauchy--Schwarz imply $\Exp \inangle{a, X}^2 \inangle{b, X}^2 \leq O(\sigma^4 \norm{a}_2^2 \norm{b}_2^2)$ for all $a, b \in \R^d$. Applying Jensen's inequality and the latter bound to the above expression gives
    \[
        \Exp F^2
        \lesssim \Exp \insquare{
            \inparen{
                \sum_{j \in J}
                    \omega_j u_j M_j X_j
            }^2
            \inparen{
                \sum_{k\notin J}
                    \omega_k w_k M_k X_k
            }^2
        }
        \lesssim \sigma^4 \Exp \insquare{
            \inparen{
                \sum_{j \in J}
                    \omega_j^2 u_j^2 M_j
            }
            \inparen{
                \sum_{k \notin J}
                    \omega_k^2 w_k^2 M_k
            }
        } \;.
    \]
    Finally, taking expectations and using the fact that the coordinates of $M$ are independent, we have
    \[
        \Exp F^2 \lesssim \sigma^4 \Exp_J \insquare{
            \inparen{
                \sum_{j \in J}
                    \omega_j^2 u_j^2 q_j
            }
            \inparen{
                \sum_{k \notin J}
                    \omega_k^2 w_k^2 q_k
            }
        }
        \lesssim \frac{
            \sigma^4 \norm{w}_2^2
        }{
            q_{\min}^2
        } \;,
    \]
    where we used the fact that $q_j \omega_j^2 \lesssim 1 / q_{\min}$ and $u$ is a unit vector. For the diagonal term, Cauchy--Schwarz gives
    \[
        \Exp D^2 \leq
        \Exp \inparen{
            \sum_j \omega_j M_j X_j^2 u_j^2
        }
        \inparen{
            \sum_k \omega_k M_k X_k^2 w_k^2
        }
        = \sum_{j,k} u_j^2 w_k^2 \omega_j \omega_k \Exp\insquare{M_j M_k} \Exp\insquare{X_j^2 X_k^2} \;,
    \]
    where we used independence of $M$ and $X$ under the MCAR component. To bound the latter, we have that $\omega_j \omega_k \Exp[M_j M_k] = (\omega_j q_j) (\omega_k q_k) = r_j r_k = O(1)$ when $j \neq k$, and $\omega_j^2 \Exp[M_j^2] = \omega_j^2 q_j = O(1 / q_{\min})$. Also, by sub-Gaussianity and Cauchy--Schwarz, $\Exp[X_j^2 X_k^2] = O(\sigma^4)$. Hence, we obtain
    \[
        \Exp D^2 \lesssim \frac{
            \sigma^4 \norm{w}_2^2
        }{
            q_{\min}
        } \;.
    \]
    Lastly, since
    $
        \Exp[Y^2 \inangle{a, X}^2] 
        = \Exp \inangle{\beta, X}^2\inangle{a, X}^2 
        + \Exp Z^2 \Exp \inangle{a, X}^2 
        \lesssim \sigma^4 (\tau^2 + \norm{\beta}_2^2) \norm{a}_2^2
    $ 
    for all $a \in \R^d$ by Cauchy--Schwarz and sub-Gaussianity of $X$ and $Z$, we have
    \[
        \Exp B^2
        = \Exp \inparen{
            Y\sum_j u_j \omega_j M_j X_j
        }^2
        \lesssim \sigma^4 (\tau^2 + \norm{\beta}_2^2)
            \sum_j q_j\omega_j^2u_j^2
        \lesssim \frac{
            \sigma^4 (\tau^2 + \norm{\beta}_2^2)
        }{
            q_{\min}
        } \;.
    \]
    Combining these estimates yields the desired upper bound on $\Exp \inangle{u, h_\omega(O;w)}^2$ and proves the second claim.
\end{proof}

\section{Deferred Results}
\subsection{Lower Bound for Gaussian Linear Regression}
The feature distribution in the proof of \cref{thm:regressionLB} is sub-Gaussian but not Gaussian: its first coordinate is uniformly distributed on a bounded interval, and this boundedness is needed in order to invoke \cref{lem:tvDistanceBound}.
Here, we show that a weaker, but still super-polynomial, lower bound holds even when the features are Gaussian, with a covariance matrix that is not known to the learner.

\begin{lemma} \label{lem:gaussianRegressionLB}
    Let $d, n \in \N^*$, $\eps \in (0, 1]$ and $\tau > 0$, and suppose that $d \geq 1 / \eps$.
    For any estimator $\wh{\beta} \colon (\R_\star^d \times \R)^n \to \R^d$, there exists a regression model defined by
    some Gaussian distribution $\cN(0, \Sigma)$ over $X \in \R^d$ with $I_d \preceq \Sigma \preceq 3 I_d$,
    some noise distribution over $Z \in \R$ satisfying \cref{eq:responseDistributionAssumptions},
    some $\eps$-admissible kernel $K(\cdot \mid X, Y)$ and
    some parameter vector $\beta \in \R^d$ with $\norm{\beta}_2^2 \in [\tau^2 / 18, \tau^2 / 8]$, such that,
    if $\cR$ is the distribution over $\R_\star^d \times \R$ obtained by applying $K(\cdot \mid X, Y)$ to a sample $(X, Y)$ from the regression model, then
    \[
        \Pr_{\cR^{\otimes n}} \inparen{
            \norm{\wh{\beta} - \beta}_2
            \geq c \tau \min\inbrace{
                \eps,
                \frac{d}{\log^2(40 d n)}
            }
        }
        \geq \frac{3}{8} \;,
    \]
    where $c > 0$ is some universal constant. Moreover, the MCAR component of $K(\cdot \mid X, Y)$ is uniform masking.
\end{lemma}

In particular, for a sufficiently small universal constant $c' > 0$, any estimator achieving accuracy $\alpha < c' \tau \eps$ requires at least $e^{\Omega(\sqrt{d \tau / \alpha})}$ samples, even when the features are Gaussian.
This is super-polynomial in $d$, but weaker than the $e^{\Omega(d \tau^2 \eps^2 / \alpha^2)}$ samples required by \cref{thm:regressionLB}; we do not know whether the latter bound also holds for Gaussian features.

\begin{proof}[Proof of \cref{lem:gaussianRegressionLB}]
    We follow the proof of \cref{thm:regressionLB}, using a different pair of regression models and a different masking kernel.
    Throughout, we write $v \coloneq v_d$ and $a \coloneq \tau / (2 \sqrt{2})$, and we fix
    \begin{equation} \label{eq:gaussianRadius}
        r \coloneq \frac{9}{1024} \min\inbrace{
            \eps,
            \frac{d}{\log^2(40 d n)}
        } \;,
    \end{equation}
    so that, in particular, $0 < r \leq \eps / 26$.

    \paragraph{The construction.}
    We consider the following two regression models, in which the noise $Z$ is independent of the features $X$:
    \begin{align*}
        \text{Model 1:} \qquad
        & X \sim \cN\inparen{0, I_d + v v^\top} \;, &
        & \beta^{(1)} \coloneq a v \;, &
        & Z \sim \cN\inparen{0, \frac{\tau^2}{4}} \;, \\
        \text{Model 2:} \qquad
        & X \sim \cN\inparen{0, I_d + (1 + r) v v^\top} \;, &
        & \beta^{(2)} \coloneq \frac{2 a}{2 + r} v \;, &
        & Z \sim \cN\inparen{0, \frac{\tau^2}{2} \cdot \frac{1 + r}{2 + r}} \;.
    \end{align*}
    In both models, the covariance of $X$ lies between $I_d$ and $3 I_d$, we have $\norm{\beta^{(j)}}_2^2 \in [\tau^2 / 18, \tau^2 / 8]$, and the noise is a centered Gaussian with variance in $[\tau^2 / 4, \tau^2 / 3]$, so that $\norm{Z}_{\psi_2} \leq \tau$.
    Hence, both models are of the form required by the lemma.
    Moreover, a direct computation shows that, in both models,
    \[
        \cov(X, Y) = 2 a v = \frac{\tau}{\sqrt{2}} v
        \qquadand
        \var(Y) = \frac{\tau^2}{2} \;.
    \]
    As in \cref{eq:Wdefinition}, we define $W \coloneq X - (\sqrt{2} Y / \tau) v$.
    By the above, $\cov(W, Y) = 0$ and $\cov(W) = \cov(X) - v v^\top$, and since $(W, Y)$ is jointly Gaussian, it follows that, in both models, $W$ is independent of $Y \sim \cN(0, \tau^2 / 2)$, with
    \begin{equation} \label{eq:gaussianW}
        W \sim \cN(0, I_d) \quad \text{in Model 1}
        \qquadand
        W \sim \cN\inparen{0, I_d + r v v^\top} \quad \text{in Model 2} \;.
    \end{equation}

    \paragraph{The masking kernel.}
    In Model 2, we apply uniform masking.
    In Model 1, we mask $X$ in the same way that a kernel $K(\cdot \mid W)$, which we now define, would mask $W$; that is, we use the kernel $K_1(S \mid X, Y) \coloneq K(S \mid W)$.
    To define $K$, we use the notation of \cref{sec:meanEstimationLB} for $\theta = 0$: for $t \in \R$, we let $L_t(\cdot \mid x)$ be the kernel of \cref{eq:componentKernel}, which reveals each coordinate $i \in [d]$ independently with probability $p_{t, i}(x) = \min\inbrace{1, \frac{1}{2} \phi(x_i - \nfrac{t}{\sqrt{d}}) / \phi(x_i)}$.
    We also set
    \[
        \ell \coloneq \sqrt{\frac{\eps}{6.5 \, r}} \geq 2 \;, \qquad
        T \coloneq \frac{\sqrt{3}}{4} (d r)^{1/4} \leq \frac{\sqrt{d}}{2} \;, \qquad
        \kappa \coloneq \frac{\sqrt{3}}{4} \inparen{\frac{d}{r}}^{1/4} \;,
    \]
    and we let $\rho$ be the distribution of $t \sim \cN(0, r)$ conditioned on $\abs{t} \leq T$, which is symmetric around zero and satisfies $\int t^2 \odif{\rho(t)} \leq r$.
    Then, with $\tK(S \mid x) \coloneq \int L_t(S \mid x) \odif{\rho(t)}$, we define
    \[
        K(S \mid x) \coloneq \begin{dcases}
            \tK(S \mid x), & x \in B \\
            2^{-d}, & x \not\in B
        \end{dcases}
        \qquad \text{where} \qquad
        B \coloneq \inbrace{
            x \colon
            \norm{x}_2 \leq \ell \sqrt{d} \,,\;
            \norm{x}_\infty \leq \kappa
        } \;.
    \]

    \paragraph{Admissibility.}
    By \cref{lem:floor}, it suffices to show that $K(S \mid x) \geq (1 - \eps) 2^{-d}$ for all $S \subseteq [d]$ and $x \in B$.
    This is shown as in the proofs of \cref{lem:curvatureBound,lem:kernelLowerBound}, so we only point out the differences.
    Fix such $S$ and $x$, and let $f(t) \coloneq \log L_t(S \mid x)$.
    For all $\abs{t} \leq T$ and $i \in [d]$, we have $\abs{t x_i} / \sqrt{d} \leq T \kappa / \sqrt{d} = 3/16$, and therefore $p_{t, i}(x) \leq \frac{1}{2} e^{3/16} < 2/3$; this is the reason for the constraint $\norm{x}_\infty \leq \kappa$ in the definition of $B$.
    Since also $t^2 \leq d / 4$ and $\norm{x}_2 \leq \ell \sqrt{d}$, the computation in the proof of \cref{lem:curvatureBound} (for $\theta = 0$) gives $f''(t) \geq - 12 \ell^2 - 3 \geq - 13 \ell^2$ for all $\abs{t} \leq T$.
    Finally, in place of the two-point average in the proof of \cref{lem:kernelLowerBound}, we use Taylor's theorem around $t = 0$, where $f(0) = - d \log 2$, together with Jensen's inequality and the symmetry of $\rho$, to obtain
    \[
        \frac{K(S \mid x)}{2^{-d}}
        \geq \int \exp\inparen{
            f'(0) \, t - \frac{13}{2} \ell^2 t^2
        } \odif{\rho(t)}
        \geq \exp\inparen{
            - \frac{13}{2} \ell^2 \int t^2 \odif{\rho(t)}
        }
        \geq e^{- 6.5 \, \ell^2 r}
        = e^{-\eps}
        \geq 1 - \eps \;.
    \]
    Thus, $K(\cdot \mid W)$ is $\eps$-admissible and we can take its MCAR component to be uniform masking, and the same holds for $K_1(\cdot \mid X, Y)$.

    \paragraph{Bounding the TV distance.}
    Let $\cR_0$ be the distribution over $\R_\star^d$ obtained by applying $K$ to $\cN(0, I_d)$, and let $\cR_r$ be the one obtained by applying uniform masking to $\cN(0, I_d + r v v^\top)$.
    We bound $\tv(\cR_0, \cR_r)$ in three steps.
    First, let $\wt\cR_0$ be the distribution obtained by applying $\tK$ to $\cN(0, I_d)$.
    As in the proof of \cref{lem:tvDistanceBoundAux}, coupling $\cR_0$ and $\wt\cR_0$ through the same $X \sim \cN(0, I_d)$, and the same revealed coordinates whenever $X \in B$, gives
    \begin{align*}
        \tv\inparen{\cR_0, \wt\cR_0}
        &\leq \Pr\inparen{\norm{X}_2 > \ell \sqrt{d}}
        + \Pr\inparen{\norm{X}_\infty > \kappa}
        \leq e^{- (\ell - 1)^2 d / 2}
        + 2 d \, e^{- \kappa^2 / 2} \\
        &\leq \exp\inparen{- \frac{\eps d}{52 \, r}}
        + 2 d \exp\inparen{- \frac{3}{32} \sqrt{\frac{d}{r}}} \;,
    \end{align*}
    where the second inequality is by Gaussian concentration for the $1$-Lipschitz function $x \mapsto \norm{x}_2$, whose expectation is at most $\sqrt{d}$ (see \eg\ {\cite[Theorem~5.6]{boucheron2013concentration}}), and by standard Gaussian tail bounds, and the third is by the definitions of $\ell$ and $\kappa$, since $(\ell - 1)^2 \geq \ell^2 / 4$ for $\ell \geq 2$.
    Second, for $t \in \R$, let $\cQ_t$ be the distribution obtained by applying $L_t$ to $\cN(0, I_d)$ and let $\cU_t$ be the distribution obtained by applying uniform masking to $\cN(t v, I_d)$, so that $\wt\cR_0 = \int \cQ_t \odif{\rho(t)}$.
    For $0 < \abs{t} \leq T$ we have $\abs{t} / \sqrt{d} \leq 1/2$, so applying \cref{lem:oneCoordinateTV} to each coordinate and tensorizing (\cref{fact:tv}(iii)) gives $\tv(\cQ_t, \cU_t) \leq \frac{d}{2} e^{- d / (8 t^2)}$, while $\cQ_0 = \cU_0$.
    By convexity of the TV distance (\cref{fact:tv}(ii)),
    \[
        \tv\inparen{
            \wt\cR_0,
            \int \cU_t \odif{\rho(t)}
        }
        \leq \frac{d}{2} \exp\inparen{- \frac{d}{8 \, T^2}}
        = \frac{d}{2} \exp\inparen{- \frac{2}{3} \sqrt{\frac{d}{r}}} \;.
    \]
    Third, since $\cN(0, I_d + r v v^\top)$ is the mixture of the Gaussians $\cN(t v, I_d)$ over $t \sim \cN(0, r)$, the distribution $\cR_r$ is the corresponding mixture of the distributions $\cU_t$, so the data processing inequality (\cref{fact:tv}(i)) gives
    \[
        \tv\inparen{
            \int \cU_t \odif{\rho(t)},
            \cR_r
        }
        \leq \tv\inparen{\rho, \cN(0, r)}
        = \Pr_{t \sim \cN(0, r)}\inparen{\abs{t} > T}
        \leq 2 \exp\inparen{- \frac{T^2}{2 r}}
        = 2 \exp\inparen{- \frac{3}{32} \sqrt{\frac{d}{r}}} \;.
    \]
    Combining the three bounds via the triangle inequality, we obtain
    \begin{equation} \label{eq:gaussianTV}
        \tv\inparen{\cR_0, \cR_r}
        \leq \exp\inparen{- \frac{\eps d}{52 \, r}}
        + (3 d + 2) \exp\inparen{- \frac{3}{32} \sqrt{\frac{d}{r}}} \;.
    \end{equation}
    We now show that each of the two terms above is at most $1 / (8 n)$.
    For the second term, \cref{eq:gaussianRadius} gives $\frac{3}{32} \sqrt{d / r} \geq \log(40 d n)$, so the term is at most $(3 d + 2) / (40 d n) \leq 1 / (8 n)$.
    For the first term, we need to show that $\eps d / (52 r) \geq \log(8 n)$.
    If $\log(8 n) \leq 2 d$, this holds because $r \leq 9 \eps / 1024$ gives $\eps d / (52 r) \geq 2 d$.
    Otherwise, $\log(40 d n) \geq \log(8 n) > 2 d \geq 2 / \eps$, and since $r \leq 9 d / (1024 \log^2(40 d n))$, we get $\eps d / (52 r) \geq 2 \eps \log^2(40 d n) \geq 4 \log(8 n)$.
    Hence, $\tv(\cR_0, \cR_r) \leq 1 / (4 n)$.

    \paragraph{Concluding the proof.}
    For $j \in \inbrace{1, 2}$, let $\cR^{(j)}$ be the distribution over $\R_\star^d \times \R$ of the masked sample in Model $j$.
    Given $Y$, the masked features and the masked version of $W$ determine each other, since they are masked on the same coordinates and differ by $(\sqrt{2} Y / \tau) v$ on the revealed ones.
    Moreover, in both models, $Y \sim \cN(0, \tau^2 / 2)$ is independent of $W$ and of the coordinates of $W$ that are revealed.
    Therefore, by \cref{eq:gaussianW}, we have $\tv(\cR^{(1)}, \cR^{(2)}) = \tv(\cR_0, \cR_r) \leq 1 / (4 n)$.
    Finally, since $\norm{\beta^{(1)} - \beta^{(2)}}_2 = a r / (2 + r) \geq \tau r / (6 \sqrt{2})$, by \cref{fact:tv}(iii) and \cref{cor:estTest} we have
    \enlargethispage{\baselineskip}
    \begin{equation*}
        \max_{j \in \inbrace{1, 2}} \Pr_{(\cR^{(j)})^{\otimes n}} \inparen{
            \norm{\wh{\beta} - \beta^{(j)}}_2 \geq \frac{\tau r}{12 \sqrt{2}}
        }
        \geq \frac{
            1 - n \, \tv\inparen{\cR^{(1)}, \cR^{(2)}}
        }{
            2
        }
        \geq \frac{3}{8} \;,
    \end{equation*}
    which, by the choice of $r$ in \cref{eq:gaussianRadius}, yields the desired bound for $c = 9 / (12288 \sqrt{2})$.
\end{proof}

\end{document}